\documentclass{article}
\usepackage{graphicx} 
\usepackage{hyperref}
\usepackage{stmaryrd}
\usepackage{framed}
\usepackage{mathtools}
\usepackage{physics}
\usepackage{pgf}
\usepackage[parfill]{parskip}
\usepackage[]{comment}
\usepackage[]{todonotes}
\usepackage[normalem]{ulem}

\usepackage{caption}
\usepackage{tikz}
\usepackage{subcaption}
\usetikzlibrary{arrows.meta, positioning}
\usetikzlibrary{calc}
\usetikzlibrary{patterns,arrows,decorations.pathreplacing,math,decorations.markings,angles}

\usepackage{amsmath} 
\usepackage{amssymb, bm}
\usepackage{bbm}
\usepackage{authblk}
\usepackage{amsthm}
\usepackage{amstext}
\usepackage{array}
\usepackage{amsfonts}
\usepackage{algorithm}
\usepackage{algpseudocode}
\usepackage{physics}
\usepackage[
backend=biber,
style=numeric,
sorting=none
]{biblatex}
\newtheorem{theorem1}{Theorem}[section]
\newtheorem{theorem2}{Theorem}[section]

\newtheorem{lemma}[theorem1]{Lemma}
\newtheorem{remark}[theorem2]{Remark}

\newcommand{\MachCone}[1]{\texttt{MachCone}\ensuremath{#1}}
\newcommand{\OVM}{\texttt{OVM}}
\newcommand{\ROVM}{\texttt{ROVM}}
\newcommand{\DRM}{\texttt{DRM}}
\newcommand{\GAMachCone}[1]{\texttt{GAMachCone}\ensuremath{#1}}
\newcommand{\MachConeR}[1]{\MachCone{#1}\texttt{R}}
\newcommand{\GAMachConeR}[1]{\GAMachCone{#1}\texttt{R}}
\newcommand{\CMachCone}[1]{\texttt{CMachCone}\ensuremath{#1}}
\newcommand{\GACMachCone}[1]{\texttt{GACMachCone}\ensuremath{#1}}
\newcommand{\CMachConeR}[1]{\CMachCone{#1}\texttt{R}}
\newcommand{\GACMachConeR}[1]{\GACMachCone{#1}\texttt{R}}

\usepackage{geometry}
\title{Discrete Kinetic Active Flux (dKAF): Discrete kinetic evolution operators for multidimensional Active Flux methods}

\author[1]{Klaas Willems\thanks{Corresponding author: klaas.willems@kuleuven.be}}
\author[2]{Wasilij Barsukow\thanks{wasilij.barsukow@math.u-bordeaux.fr}}

\affil[1]{Department of Computer Science, KU Leuven, Leuven, Belgium}
\affil[2]{Bordeaux Institute of Mathematics, Bordeaux University and CNRS/UMR5251, Talence, 33405 France}
\date{}

\begin{document}
	
\maketitle
\begin{abstract}
	We develop a framework for constructing evolution operators for Active Flux methods for nonlinear hyperbolic systems of PDEs in multiple space dimensions. The evolution operators are obtained from semi-Lagrangian discretisations of discrete kinetic schemes using diagonally implicit Runge-Kutta methods (DIRK) in Shu-Osher form. The limit of the relaxation time to zero yields explicit update formulas for macroscopic point values. A two-stage, second-order DIRK method provides an evolution operator for a third-order Active Flux method. For fourth-order Active Flux in one dimension, we construct a four-stage, third-order asymptotically accurate DIRK method with repeated stage evaluations. The resulting evolution operators can be visualized as tree structures that propagate information along linear characteristics (the discrete kinetic velocities) using a nonlinear intermediate state map. In one space dimension, a symmetric and asymmetric two-velocity relaxation models recover the LLF and HLL intermediate states, respectively. This notion extends to 2D, where the evolution operators recover discrete Mach cone constructions. We investigate wave-speed selection, stencil extent, computational cost, and linear stability, and combine the schemes with a posteriori multi-dimensional optimal order detection limiting (MOOD). Numerical experiments for scalar conservation laws and the Euler equations on Cartesian grids assess accuracy, robustness, and efficiency.
\end{abstract}

\textbf{Acronyms:} PDE (partial differential equation), IVP (initial-value problem), DIRK (diagonally implicit Runge-Kutta), LLF (local Lax--Friedrichs), AA (asymptotically accurate), HLL (Harten-Lax-van Leer), MOOD (multi-dimensional optimal order detection)


 
\section{Introduction}
\label{section:introduction}
\subsection{Active Flux for hyperbolic equations}
\label{section:introAF}

The Active Flux method \cite{vanleerUltimateConservativeDifference1977,eymann2011} evolves cell averages and point values at cell interfaces. The cell averages are evolved conservatively using fluxes evaluated at the point values. The point values are evolved using a so-called \emph{evolution operator}. This provides a sufficiently accurate solution of the initial value problem (IVP) defined by the PDE and a (piecewise polynomial) reconstruction of the degrees of freedom as initial data. Exact solutions are usually available for linear problems.

For nonlinear problems, an evolution operator can be obtained by linearizing the problem locally, but this approach limits the resulting Active Flux method to second-order accuracy. Third- and higher-order accuracy requires additional effort. For scalar PDEs (such as Burgers' equation), an iterative procedure allows the characteristic to be determined to any order of accuracy in time, as shown in \cite{barsukow2021}. In the same work, an approximate evolution operator for general one-dimensional hyperbolic systems has been presented that is sufficiently accurate for third-order Active Flux.

For multi-dimensional nonlinear problems, the level of generality of existing evolution operators is much lower. Since the pioneering works of \cite{eymann2011,eymannMultidimensionalActiveFlux2013,fan15}, the evolution operators for the Euler equations of ideal compressible hydrodynamics have been constructed from those of the locally linearized problem (acoustics and advection), corrected in various ways to enhance the accuracy \cite{chudzik2024,barsukowActiveFluxMethod2025}. On the one hand, this allows the different natures of acoustics (truly multi-dimensional) and advection (one characteristic only) to be taken into account. On the other hand, each new nonlinear system of PDEs might first require finding a solution to its linearization. The aim of this work is to present a general procedure for deriving high-order evolution operators for multi-dimensional systems of nonlinear PDEs, without first having to obtain an evolution operator for the linearized problem. We achieve this by making use of kinetic reformulations of the problem.

Kinetic reformulations have long been used to construct numerical schemes for hyperbolic conservation laws. Early gas-kinetic methods, such as those of Deshpande \cite{deshpande1986} and Perthame \cite{perthameBoltzmannTypeSchemes1990}, obtain approximations of the Euler equations by transporting a distribution function in molecular-velocity space and relaxing it towards equilibrium. A related approach is provided by the relaxation schemes of Jin and Xin \cite{jinRelaxationSchemesSystems1995a}, which replace the nonlinear conservation law with a larger system involving linear transport and nonlinear relaxation. Aregba-Driollet and Natalini \cite{aregba-driolletDiscreteKineticSchemes2000} developed a general framework for discrete kinetic approximations of multidimensional systems of conservation laws. These models use finitely many transport velocities and equilibria satisfying compatibility relations with the original conservation law. The resulting schemes avoid solving local Riemann problems and provide a general approach to multidimensional nonlinear systems.

Particularly relevant to the present work is the characteristic-based discrete kinetic scheme of Arun and Lukáčová-Medviďová \cite{arun2013}. Their method follows the linear kinetic characteristics backwards in time and evaluates the distributions at the characteristic feet. Second-order accuracy in time is obtained by introducing antidiffusive corrections derived from a Taylor expansion. This construction already provides approximate evolution operators based on discrete kinetic models. In the present work, we develop higher-order pointwise evolution through DIRK discretisations of the semi-Lagrangian relaxation equations. We use the resulting operators within Active Flux, where conservation is enforced through the separate cell-average update using shared interface fluxes.

The main contributions of this work are as follows. 
\begin{itemize}
    \item We derive explicit evolution operators for nonlinear hyperbolic conservation laws from semi-Lagrangian DIRK discretisations of discrete kinetic relaxation models in the zero-relaxation limit. Examples are presented for third-order Active Flux methods in one and two space dimensions and a fourth-order method in one space dimension.
    \item Using the additional order condition derived in \cite{ding2023}, we construct four-stage, third-order asymptotically accurate DIRK schemes with increasing, equidistant stage times. Increasing stage times within the time step prevent recursive characteristic tracing from enlarging the kinetic characteristic footprint. The resulting evolution operators require fewer reconstruction evaluations compared to existing DIRK schemes.
    \item In two space dimensions, we propose discrete kinetic models with velocities arranged on a Mach cone centered at a representative fluid velocity. We additionally introduce a central population that transports the entropy-mode variable of the linearized Euler equations and extend this construction to the nonlinear Euler equations in conservative variables. For the grid-aligned model, adding this population enlarges the observed stability region for the linearized Euler equations.
    \item We perform a detailed numerical linear stability analysis for scalar advection, linear acoustics, and the linearized Euler equations. We examine how the choice and orientation of the discrete kinetic velocities, including the addition of a central population, affect the stability regions of the resulting Active Flux methods.
    \item We adapt a posteriori MOOD limiting to the point values, cell averages, and additional moment of fourth-order Active Flux. For the two-dimensional corner fallback based on the rotated orthogonal velocity model, we prove a scalar maximum property and positivity of density and pressure for the Euler equations under suitable wave-speed bounds.
\end{itemize}
The remainder of the manuscript is organised as follows. In Section \ref{section:introEqs}, we introduce the governing equations and the notation used throughout the manuscript. Then, in Section \ref{section:AF}, we review the Active Flux method in one and two space dimensions. In Section \ref{section:DiscreteKineticRelaxation}, we introduce the multidimensional discrete kinetic relaxation framework developed in \cite{natalini1998}. In addition, we give the specific discrete velocity models, including the `Mach cone' models with and without a central velocity. In Section \ref{section:dKAF}, we derive the evolution operators from a DIRK discretisation of the discrete kinetic schemes in semi-Lagrangian form. We perform a stability analysis of the complete Active Flux schemes in Section \ref{section:stabilityGeneral}, and discuss the limiting strategy in Section \ref{section:limiting}. Section \ref{section:numerics} presents several numerical test cases, followed by concluding remarks in Section \ref{section:conclusion}.

\subsection{Governing equations and notation}
\label{section:introEqs}
We consider nonlinear hyperbolic equations, written here in two-dimensional Cartesian form,
\begin{equation}
    \begin{cases}
        \partial_t \mathbf{u}+\partial_x \mathbf{f}_x(\mathbf{u})+\partial_y \mathbf{f}_y(\mathbf{u})=0,
        \quad \mathbf{u}:\mathbb{R}_0^+\times\Omega\rightarrow\mathbb{R}^m, \\
        \mathbf{u}(0,\mathbf{x})=\mathbf{u}_0(\mathbf{x}),\quad \mathbf{x}\in\Omega\subset\mathbb{R}^2.
    \end{cases}
    \label{eq:hypeq}
\end{equation}
We use boldface to denote vectors, and write \(\mathbf{f}(\mathbf{u})\) and \(\mathbf{f}(\mathbf{u})=(\mathbf{f}_x(\mathbf{u}),\mathbf{f}_y(\mathbf{u}))\) to refer to the physical flux in one and two space dimensions. A prime denotes the Jacobian with respect to \(\mathbf{u}\), for example \(\mathbf{f}_x' = \mathbf{f}_x'(\mathbf{u})\).
For a unit vector \(\mathbf{n}=(n_x,n_y)^\top\), the directional flux Jacobian is \(J(\mathbf{n})=n_x\mathbf{f}_x'+n_y\mathbf{f}_y'\).

In particular, for the Euler equations for gas dynamics,
\begin{align}
    \mathbf{u}&=\begin{pmatrix}
        \rho\\\rho v_x\\\rho v_y\\E
    \end{pmatrix}, &
    \mathbf{f}_x(\mathbf{u})&=\begin{pmatrix}
        \rho v_x\\\rho v_x^2+p\\\rho v_xv_y\\(E+p)v_x
    \end{pmatrix}, &
    \mathbf{f}_y(\mathbf{u})&=\begin{pmatrix}
        \rho v_y\\\rho v_xv_y\\\rho v_y^2+p\\(E+p)v_y
    \end{pmatrix}.
    \label{eq:EulerFluxes}
\end{align}
Here $\rho$ is the density, $\mathbf{v}=(v_x,v_y)^\top$ the fluid velocity, and $E$ the total energy density. For an ideal gas, the pressure and sound speed are
\begin{align}
    p &= (\gamma_{\mathrm{gas}}-1)\left(E-\frac{\rho}{2}\|\mathbf{v}\|^2\right), &
    c &= \sqrt{\frac{\gamma_{\mathrm{gas}}p}{\rho}},
    \label{eq:EulerThermodynamics}
\end{align} where $\gamma_{\mathrm{gas}}>1$ is the ratio of specific heats. 

For the design of the relaxation models, as well as for the stability analysis, we additionally use the linearized Euler equations. For convenience, we define them here as well: \begin{align}
    \mathbf{f}_x(\mathbf{u}) &=\begin{pmatrix}
        v_{x,0} & \rho_0 & 0 & 0 \\
        0 & v_{x,0} & 0 & 1/\rho_0 \\
        0 & 0 & v_{x,0} & 0 \\
        0 & \rho_0 c^2 & 0 & v_{x,0}
    \end{pmatrix}\mathbf{u},
    \qquad
    \mathbf{f}_y(\mathbf{u}) =\begin{pmatrix}
        v_{y,0} & 0 & \rho_0 & 0 \\
        0 & v_{y,0} & 0 & 0 \\
        0 & 0 & v_{y,0} & 1/\rho_0 \\
        0 & 0 & \rho_0 c^2 & v_{y,0}
    \end{pmatrix}\mathbf{u}.
    \label{eq:linearizedEulerFluxes}
\end{align}
Here $\mathbf{u}=(\rho',v_x',v_y',p')^\top$ contains the density, velocity, and pressure perturbations about a uniform background state with density $\rho_0>0$,
velocity $\mathbf{v}_0=(v_{x,0},v_{y,0})^\top$, and pressure $p_0>0$.
The constant sound speed is $c=\sqrt{\gamma_{\mathrm{gas}}p_0/\rho_0}$, where $\gamma_{\mathrm{gas}}>1$ is the ratio of specific heats.

\section{The Active Flux method}
\label{section:AF}
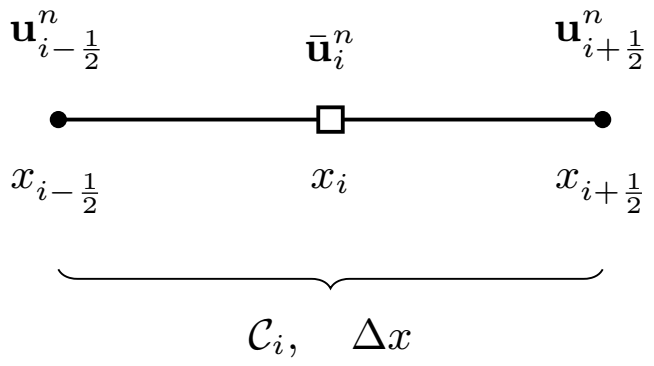
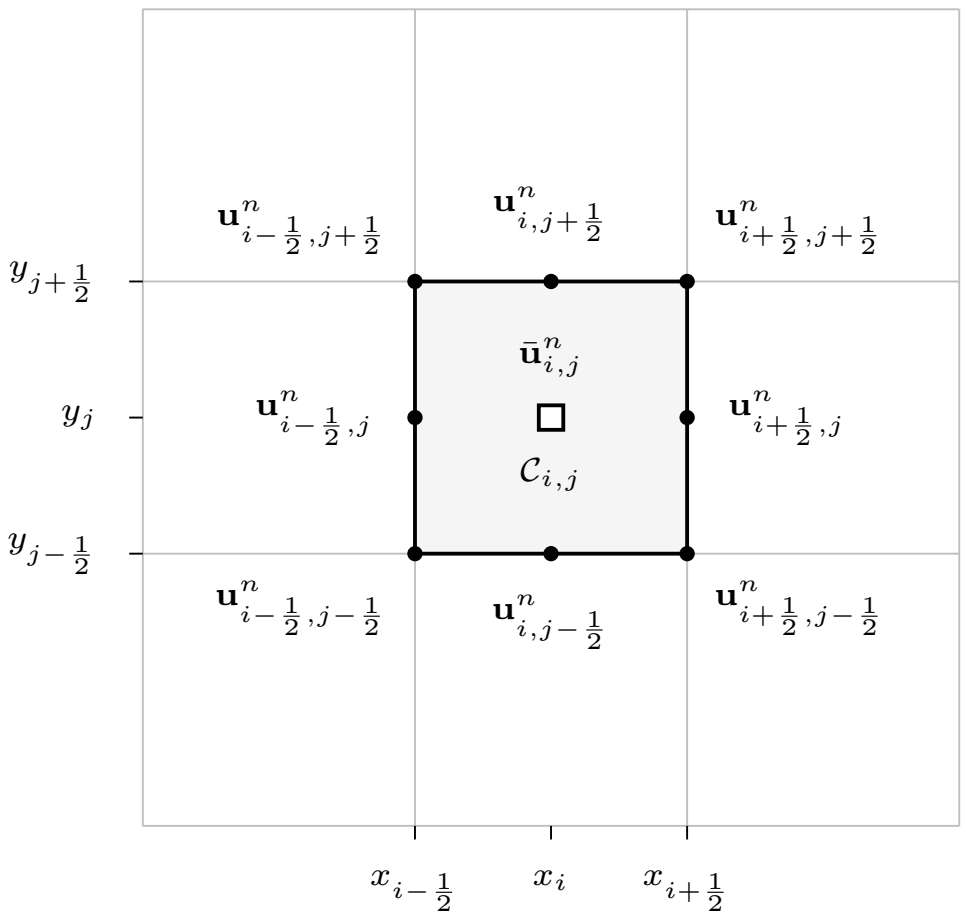
\begin{figure}[tbp]
\centering
\resizebox{0.9\textwidth}{!}{%
\begin{minipage}{\textwidth}
\centering
\begin{subfigure}[b]{0.40\textwidth}
\centering
\begin{tikzpicture}[x=2cm, y=2cm, font=\small]
    \path[use as bounding box] (-1.4,-1.9) rectangle (1.4,1.9);
    \draw[thick] (-1,0) -- (1,0);
    \fill (-1,0) circle (1.8pt) node[above=7pt] {$\mathbf{u}_{i-\frac12}^n$} node[below=7pt] {$x_{i-\frac12}$};
    \fill (1,0) circle (1.8pt) node[above=7pt] {$\mathbf{u}_{i+\frac12}^n$} node[below=7pt] {$x_{i+\frac12}$};
    \draw[thick, fill=white] (-0.045,-0.045) rectangle (0.045,0.045);
    \node[above=7pt] at (0,0) {$\bar{\mathbf{u}}_i^n$};
    \node[below=7pt] at (0,0) {$x_i$};
    \draw[decorate, decoration={brace, mirror, amplitude=4pt}] (-1,-0.55) -- (1,-0.55) node[midway, below=7pt] {$\mathcal{C}_i,\quad \Delta x$};
\end{tikzpicture}
\caption{One space dimension.}
\label{fig:AFDOF1D}
\end{subfigure}\hfill
\begin{subfigure}[b]{0.57\textwidth}
\centering
\begin{tikzpicture}[x=2cm, y=2cm, font=\scriptsize]
    \path[use as bounding box] (-2.1,-1.9) rectangle (1.9,1.9);
    \fill[gray!8] (-0.5,-0.5) rectangle (0.5,0.5);
    \foreach \s in {-1.5,-0.5,0.5,1.5} {
        \draw[gray!50] (\s,-1.5) -- (\s,1.5);
        \draw[gray!50] (-1.5,\s) -- (1.5,\s);
    }
    \draw[thick] (-0.5,-0.5) rectangle (0.5,0.5);
    \foreach \x/\y in {-0.5/-0.5,0/-0.5,0.5/-0.5,-0.5/0,0.5/0,-0.5/0.5,0/0.5,0.5/0.5} {\fill (\x,\y) circle (1.6pt);}
    \draw[thick, fill=white] (-0.045,-0.045) rectangle (0.045,0.045);
    \node[above=5pt] at (0,0) {$\bar{\mathbf{u}}_{i,j}^n$};
    \node[below=5pt] at (0,0) {$\mathcal{C}_{i,j}$};
    \node[above left=3pt] at (-0.5,0.5) {$\mathbf{u}_{i-\frac12,j+\frac12}^n$};
    \node[above=5pt] at (0,0.5) {$\mathbf{u}_{i,j+\frac12}^n$};
    \node[above right=3pt] at (0.5,0.5) {$\mathbf{u}_{i+\frac12,j+\frac12}^n$};
    \node[left=5pt] at (-0.5,0) {$\mathbf{u}_{i-\frac12,j}^n$};
    \node[right=5pt] at (0.5,0) {$\mathbf{u}_{i+\frac12,j}^n$};
    \node[below left=3pt] at (-0.5,-0.5) {$\mathbf{u}_{i-\frac12,j-\frac12}^n$};
    \node[below=5pt] at (0,-0.5) {$\mathbf{u}_{i,j-\frac12}^n$};
    \node[below right=3pt] at (0.5,-0.5) {$\mathbf{u}_{i+\frac12,j-\frac12}^n$};
    \foreach \x/\index in {-0.5/{i-\frac12},0/i,0.5/{i+\frac12}} {
        \draw (\x,-1.5) -- (\x,-1.55) node[below=3pt] {$x_{\index}$};
    }
    \foreach \y/\index in {-0.5/{j-\frac12},0/j,0.5/{j+\frac12}} {
        \draw (-1.5,\y) -- (-1.55,\y) node[left=3pt] {$y_{\index}$};
    }
\end{tikzpicture}
\caption{Two space dimensions.}
\label{fig:AFDOF2D}
\end{subfigure}
\end{minipage}%
}
\caption{Active Flux degrees of freedom at time $t^n$. Filled circles denote point values; open squares denote cell averages, displayed at cell centers.
The central cell in the $3\times3$ patch has eight boundary point values and one cell average.}
\label{fig:AFDOF}
\end{figure}

Active Flux is a numerical method whose defining feature is the use of two types of degrees of freedom: a cell-average, reminiscent of Finite Volume methods, and point values located at cell boundaries. They are shared between adjacent cells, which enables a globally continuous reconstruction. In the following sections, we detail the Active Flux method in one and two space dimensions. For simplicity, we use Cartesian grids in both cases, although the evolution operators are applicable to other types of grids. In one dimension, consider a uniform grid, with cells $\mathcal{C}_i = [x_{i-\frac{1}{2}}, x_{i+\frac{1}{2}}], i \in \mathbb{Z}$, cell centers $x_i$ and grid spacing $\Delta x$. In two space dimensions, we define the cells $\mathcal{C}_{i,j} = [x_{i-\frac{1}{2}}, x_{i+\frac{1}{2}}] \times [y_{j-\frac{1}{2}}, y_{j+\frac{1}{2}}], \quad (i, j) \in \mathbb{Z}^2$. Their centers are \(\mathbf{x}_{i,j}=(x_i,y_j)^\top\), and the grid spacings are \(\Delta x,\Delta y\). See Figure \ref{fig:AFDOF} for a visual representation of the Active Flux cells and stencils. The same position convention applies to boundary points, for example \(\mathbf{x}_{i+\frac12,j}=(x_{i+\frac12},y_j)^\top\). We use superscripts to denote time levels, e.g. $t^n$. We write $\Delta t=t^{n+1}-t^n$ for the current time step, suppressing its dependence on $n$.

\subsection{Evolution operators for the point value update} 
\label{section:evooperators}

The point values of Active Flux are updated using an evolution operator. This is a standalone prescription that takes some continuous initial data and returns an exact or approximate solution of the corresponding IVP at a given position after some time increment. This section is devoted to an overview of this concept, while its place amidst the Active Flux algorithm is explained in the sections that follow.

For certain simple equations, exact evolution operators exist. For example, for the linear advection
equation,
\begin{align}
 \partial_t u + a_x \partial_x u &= 0
\end{align}
the solution is transported along characteristics of constant speed. The evolution operator thus consists of tracing back a characteristic to the previous time level \(t^n\), i.e.
\(u(t^{n+1}, x) = u(t^{n}, x - a_x \Delta t)\), where \(a_x\) is the advection velocity. For the linear acoustics equations, there also exists an exact evolution
operator, which has been used in the context of Finite Volume schemes and Active Flux, see \cite{eymannMultidimensionalActiveFlux2013,barsukow2022,barsukowActiveFluxMethod2025}.
However, for the majority of equations, no exact evolution operator is available and one must resort to approximate evolution operators. 

For nonlinear PDEs, the speed of the characteristic depends on the solution, and therefore iterative procedures are natural. For scalar PDEs (such as Burgers' equation), such an iteration was constructed in \cite{barsukow2021}. For systems of PDEs, the speed of one characteristic variable in general still depends on both variables, which makes the characteristics curve. It was observed in \cite{barsukow2021} that an approximate evolution operator for systems cannot be an iteration on each of the characteristics individually, but that the wave speeds start mixing. For a nonlinear $2\times 2$-system, the initial data need to be evaluated at the feet of the two characteristics (corresponding to characteristics traveling with wave speeds $\lambda_1$ and $\lambda_2$), and also at an intermediate location that corresponds to an average wave speed $\frac{\lambda_1 + \lambda_2}{2}$. One can understand this as information traveling at speed $\lambda_1$ for one half of the time, and with $\lambda_2$ for the other half, with a tree-like structure arising visually when the corresponding characteristics are drawn. All these speeds are then used to evaluate the initial data again in order to obtain more accurate (final) estimates of the wave speeds.

A higher-order version of this operator has so far not appeared in the literature. One can first observe that there are two ways of obtaining higher-order accuracy in time: either by a Cauchy-Kowalevskaya/Lax-Wendroff procedure, which converts higher-order time derivatives into space derivatives through the usage of the PDE, or by a Runge-Kutta approach which generates the correct terms of the Taylor series through repeated evaluations of the data. With the exception of \cite{kerkmann18}, evolution operators belong to the latter class because the initial data of Active Flux are continuous but generally not differentiable at cell boundaries, preventing the direct use of higher-order spatial derivatives. In the algorithm described above, the initial data were first sampled at a number of points in order to compute locations where they were sampled again to obtain a high-order solution. This algorithm, however, cannot be linked to an existing Runge-Kutta method directly.

Clearer links between evolution operators and classical Runge-Kutta methods appear in \cite{barsukow19activefluxsource}, where linear hyperbolic systems are augmented by (nonlinear) source terms. The exact solution reduces to an ODE along the characteristic, which is solved by classical explicit Runge-Kutta methods. Every time step of the entire scheme thus contains one time step of a Runge-Kutta method to update the point values. Consider, for instance, 
\begin{align}
 \partial_t u + a_x \partial_x u &= S(u) \label{eq:tmpadvectionsource}
\end{align}
The evolution operator proposed in \cite{barsukow19activefluxsource} and originating from a Runge-Kutta method with the Butcher tableau given in Table \ref{tab:rk2} reads
\begin{align}
 \tilde u^{(1)}(\alpha t, x) &:=  \tilde u_{0}(\xi) + \alpha t S(\tilde u_{0}(\xi)) \\
 \tilde u(t, x) &:= \tilde u_{0}(\xi) 
 + t\left( 1 - \frac{1}{2\alpha} \right ) S( \tilde u_{0}(\xi))  + \frac{t}{2\alpha} S\Big( \tilde u^{(1)}(\alpha t, x)  \Big)
\end{align}
where $\tilde u_{0}$ denotes the initial data and \(\xi := x - a_x t\) is the foot of the characteristic. $\tilde u(t, x)$ approximates a smooth exact solution of \eqref{eq:tmpadvectionsource} up to terms $\mathcal O(t^3)$.

\begin{table}[h]
	\centering
	\renewcommand{\arraystretch}{1.2}
	\[
	\begin{array}{c|cc}
		0 & 0 & 0 \\
		\alpha & \alpha & 0 \\
		\hline
		& 1-\frac{1}{2\alpha} & \frac{1}{2\alpha}
	\end{array}
	\]
	\caption{Butcher tableau of a generic explicit RK2 method ($\alpha \neq 0$). }
	\label{tab:rk2}
\end{table}

In this work, we derive such approximate evolution operators by using discrete kinetic schemes, see Section \ref{section:dKAF}. They can be seen as one step of an implicit Runge-Kutta method applied to the kinetic relaxation model of the PDE under consideration. We obtain several such operators by varying the number and kind of discrete velocities that make up the kinetic model. Just as in \cite{barsukow19activefluxsource}, the transport part is linear and the problem reduces to a system of ODEs. However, we use one time step of an \emph{implicit} Runge-Kutta method because we are interested in the stiff relaxation limit of the kinetic model.

Observe that the Runge-Kutta method is used to endow the evolution operator with the correct order of accuracy, and that the entire Active Flux method remains explicit, fully discrete and single-stage. There are no matrix inversions either: the implicit nature of the integrator is lost in the relaxation limit and it reverts to an explicit update. The stages of the Runge-Kutta step are the generalization of the iterations needed to compute the characteristic for Burgers' equation, for example. Contrary to the method-of-lines approach of semi-discrete Active Flux (e.g. \cite{abgrallSemidiscreteActiveFlux2025}), these stages do not enlarge the method's stencil.

\subsection{Active Flux in one space dimension}
\label{section:AF1D}

\subsubsection{Classic third-order Active Flux}
\label{section:AF1DClassic}

We denote the exact solution by \(\mathbf{u}(t,x)\) and its numerical approximation by \(\widetilde{\mathbf{u}}(t,x)\).
In one space dimension, the Active Flux method stores pointwise approximations at the cell boundaries $\{\mathbf{u}_{i+\frac{1}{2}}^n\}_{i \in \mathbb{Z}}$,
and average value approximations in each cell $\{\bar{\mathbf{u}}_i^n\}_{i \in \mathbb{Z}}$, \begin{align}
        \mathbf{u}_{i+\frac{1}{2}}^n = \widetilde{\mathbf{u}}(t^n, x_{i+\frac{1}{2}}), \quad \bar{\mathbf{u}}_i^n = \frac{1}{\Delta x} \int_{\mathcal{C}_i}
	\widetilde{\mathbf{u}}(t^n, x) \, dx,
\end{align} see also Figure \ref{fig:AFDOF1D}. Because every cell has three degrees of freedom available, $\mathbf{u}_{i-\frac{1}{2}}^n$, $\bar{\mathbf{u}}_i^n$ and
$\mathbf{u}_{i+\frac{1}{2}}^n$,
these values determine a globally continuous piecewise quadratic reconstruction \(\mathbf{u}_{\mathrm{recon}}:\Omega\rightarrow\mathbb{R}^m\).
Its dependence on the current time level \(t^n\) is omitted. In the dimensionless coordinate \(\xi=(x-x_i)/\Delta x\), the reconstruction in a cell \(\mathcal{C}_i\) is 
\begin{align}
    \mathbf{u}_{\mathrm{recon}}(x)
    &=\frac{6\bar{\mathbf{u}}_i^n-\mathbf{u}_{i-\frac12}^n-\mathbf{u}_{i+\frac12}^n}{4}
    +\left(\mathbf{u}_{i+\frac12}^n-\mathbf{u}_{i-\frac12}^n\right)\xi \notag\\
    &\quad+3\left(\mathbf{u}_{i-\frac12}^n+\mathbf{u}_{i+\frac12}^n-2\bar{\mathbf{u}}_i^n\right)\xi^2,
    \quad x\in\mathcal{C}_i.
\end{align}
At the start of each time step, \(\widetilde{\mathbf{u}}(t^n,x)=\mathbf{u}_{\mathrm{recon}}(x)\).
For smooth solutions and exact input degrees of freedom, this quadratic reconstruction approximates the solution with an error of order $\mathcal{O}(\Delta x^3)$. By sharing
boundary point values between adjacent cells, Active Flux supports third-order spatial accuracy with only two independent degrees of freedom per component per cell, compared with
three for a quadratic discontinuous Galerkin discretization.

The point values at the cell boundaries are propagated through time using an evolution operator, where the reconstructed field at time \(t^n\) serves as initial datum.
The average values are evolved forward in time using the usual discrete weak formulation of the PDE \begin{align}
	\bar{\mathbf{u}}_i^{n+1} = \bar{\mathbf{u}}_i^n - \frac{\Delta t}{\Delta x}\left[ \mathbf{F}_{x,i+\frac{1}{2}} - \mathbf{F}_{x,i-\frac{1}{2}} \right] \label{eq:averageUpdate} \\
	\mathbf{F}_{x,i+\frac{1}{2}} = \frac{1}{\Delta t} \int_{t^n}^{t^{n+1}} \mathbf{f}(\widetilde{\mathbf{u}}(t, x_{i+\frac{1}{2}})) dt \label{eq:timeAveragedFlux}
\end{align} with \(\mathbf{F}_{x,i+\frac{1}{2}}\) the time-averaged flux at the boundary \(x_{i+\frac{1}{2}}\). In a Godunov-type finite volume scheme, the time-averaged flux is
obtained from an approximate or exact Riemann solver. In the Active Flux method, the time-averaged flux is approximated using a quadrature rule. Simpson's rule provides sufficiently
accurate quadrature for the third-order spatial reconstruction, \begin{align}
	\mathbf{F}_{x,i+\frac{1}{2}} \approx \frac{1}{6} \left[ \mathbf{f}(\mathbf{u}^n_{i+\frac{1}{2}})
	+ 4 \mathbf{f}(\mathbf{u}^{n+\frac{1}{2}}_{i+\frac{1}{2}}) + \mathbf{f}(\mathbf{u}^{n+1}_{i+\frac{1}{2}}) \right]
\end{align} The numerical time-averaged flux is thus a convex combination of the physical flux at evolved, shared interface values. It requires the pointwise solutions at the cell boundary at time \(t^{n+\frac{1}{2}}\) and \(t^{n+1}\), both of which are computed independently using the evolution operator and the reconstructed field at time \(t^n\). 

\subsubsection{Fourth-order Active Flux using a higher-order moment}
\label{section:AF1DFourthOrder}
In Section \ref{section:dKAF4}, we derive an evolution operator for fourth-order Active Flux. To enable testing of a fully fourth-order Active Flux method, we briefly summarize a fourth-order Active Flux method from \cite{abgrall2023}. Fourth-order accuracy in space is obtained by incorporating an additional higher-order moment defined as \begin{align}
	\Bar{\Bar{\mathbf{u}}}_i^n = \frac{4}{\Delta x^2} \int_{\mathcal{C}_i} (x-x_i) \widetilde{\mathbf{u}}(t^n, x) \, dx. \label{eq:higherMoment}
\end{align} The availability of an additional quantity in each cell now enables the use of cubic reconstructions in every cell. The reconstructed polynomial interpolates the two
edge points and matches both the cell average and the first-order moment \eqref{eq:higherMoment}. In this variant, \(\mathbf{u}_{\mathrm{recon}}\) denotes the resulting globally
continuous piecewise cubic reconstruction. The weak formulation obtained by multiplying \eqref{eq:hypeq} by \(x-x_i\) and
integrating over \(\mathcal{C}_i \times [t^n,t^{n+1}]\) gives the numerical moment update
\begin{align}
	\Bar{\Bar{\mathbf{u}}}_i^{n+1} &= \Bar{\Bar{\mathbf{u}}}_i^n - \frac{2\Delta t}{\Delta x}\left[\mathbf{F}_{x,i+\frac12}+\mathbf{F}_{x,i-\frac12}\right]
	+ \frac{4}{\Delta x^2}\int_{t^n}^{t^{n+1}}\int_{\mathcal{C}_i} \mathbf{f}(\widetilde{\mathbf{u}}(t,x)) \, dx \, dt. \label{eq:higherOrderMomentUpdate}
\end{align}
The boundary fluxes are approximated using Simpson's rule in time, and the volume integral using two-point Gauss--Legendre quadrature in each variable. On the reference interval \([0,1]\), the nodes and weights are
\begin{align*}
	\mathbf{c}^{\mathrm{L}} &= \left(0,\frac{1}{2},1\right),
	& \mathbf{w}^{\mathrm{L}} &= \frac{1}{6}(1,4,1), \\
	\mathbf{c}^{\mathrm{G}} &= \left(\frac{1-1/\sqrt{3}}{2},\frac{1+1/\sqrt{3}}{2}\right),
	& \mathbf{w}^{\mathrm{G}} &= \frac{1}{2}(1,1).
\end{align*}
Writing \(\widetilde{\mathbf{u}}(t,x)\) for the pointwise approximation obtained from the reconstruction at \(t^n\) using the evolution operator, the quadrature formulas read
\begin{align}
        \mathbf{F}_{x,i+\frac12} &\approx \sum_{r=1}^{3} w_r^{\mathrm{L}} \mathbf{f}\!\left(\widetilde{\mathbf{u}}(t^n+c_r^{\mathrm{L}}\Delta t,x_{i+\frac12})\right),
	\label{eq:AF4BoundaryQuadrature} \\
	\int_{t^n}^{t^{n+1}}\int_{\mathcal{C}_i} \mathbf{f}(\widetilde{\mathbf{u}}(t,x)) \, dx \, dt
	&\approx \frac{\Delta x\Delta t}{4}\sum_{r,s=1}^{2}
	\mathbf{f}\!\left(\widetilde{\mathbf{u}}(t^n+c_s^{\mathrm{G}}\Delta t,x_{i-\frac12}+c_r^{\mathrm{G}}\Delta x)\right). \label{eq:AF4VolumeQuadrature}
\end{align} 
These quadrature approximations introduce two unknown states along a cell edge, and four unknown states in each cell. All six are approximated independently using the evolution operators. 

\subsection{Third-order Active Flux in two space dimensions}
\label{section:AF2D}
We next describe the standard third-order two-dimensional Active Flux method on Cartesian grids. For simplicity, we limit ourselves to third order, and refer the reader to \cite{barsukow2025} for arbitrarily high-order Active Flux methods in two space dimensions on Cartesian grids. As in one space dimension, the method relies on two types of degrees of freedom: shared point values on the boundary and average values in cells, see Figure \ref{fig:AFDOF2D}. A cell stores four independent degrees of freedom per conserved component, however, accounting for the shared point values at the boundaries, a cell has access to nine degrees of freedom per component. These nine constraints uniquely determine a biquadratic polynomial in each cell that interpolates the point values at the boundaries and preserves the cell average. This cellwise polynomial is defined using the normalized coordinates \(\xi=(x-x_i)/\Delta x\) and \(\eta=(y-y_j)/\Delta y\). Together, the cellwise polynomials define the global reconstruction \(\mathbf{u}_{\mathrm{recon}}(\mathbf{x})\), with \(\widetilde{\mathbf{u}}(t^n,\mathbf{x})=\mathbf{u}_{\mathrm{recon}}(\mathbf{x})\). We refer to \cite{barsukow2019} for more details on the reconstruction.

Writing \(\mathbf{f}(\mathbf{u})=(\mathbf{f}_x(\mathbf{u}),\mathbf{f}_y(\mathbf{u}))\) for the physical flux, the cell averages are evolved forward in time using
\begin{align}
        \bar{\mathbf{u}}_{i,j}^{n+1} &= \bar{\mathbf{u}}_{i,j}^n - \frac{\Delta t}{\Delta x}\left[\mathbf{F}_{x,i+\frac12,j}-\mathbf{F}_{x,i-\frac12,j}\right] - \frac{\Delta
        t}{\Delta
    y}\left[\mathbf{F}_{y,i,j+\frac12}-\mathbf{F}_{y,i,j-\frac12}\right], \label{eq:averageUpdate2D}
\end{align}
where the fluxes are averaged over time and along the corresponding cell face:
\begin{align}
        \mathbf{F}_{x,i+\frac12,j} &= \frac{1}{\Delta t\Delta y}\int_{t^n}^{t^{n+1}}\int_{y_{j-\frac12}}^{y_{j+\frac12}}
        \mathbf{f}_x(\widetilde{\mathbf{u}}(t,(x_{i+\frac12},y)^\top)) \, dy \, dt,
    \label{eq:timeAveragedFluxX2D} \\
        \mathbf{F}_{y,i,j+\frac12} &= \frac{1}{\Delta t\Delta x}\int_{t^n}^{t^{n+1}}\int_{x_{i-\frac12}}^{x_{i+\frac12}}
        \mathbf{f}_y(\widetilde{\mathbf{u}}(t,(x,y_{j+\frac12})^\top)) \, dx \, dt.
    \label{eq:timeAveragedFluxY2D}
\end{align}
Applying Simpson's rule in both time and space gives the compact tensor-product formulas \cite{barsukow2019}
\begin{align}
        \mathbf{F}_{x,i+\frac12,j} &\approx \sum_{r,s=0}^{2} w_r w_s \mathbf{f}_x\!\left(\mathbf{u}_{i+\frac12,j+\frac{r-1}{2}}^{n+\frac{s}{2}}\right), \quad
        \mathbf{F}_{y,i,j+\frac12} \approx \sum_{r,s=0}^{2} w_r
    w_s \mathbf{f}_y\!\left(\mathbf{u}_{i+\frac{r-1}{2},j+\frac12}^{n+\frac{s}{2}}\right), \label{eq:SimpsonFlux2D}
\end{align}
with \((w_0,w_1,w_2)=\frac16(1,4,1)\).
Each face flux thus uses its two corner values and its midpoint value at times \(t^n\), \(t^{n+\frac12}\), and \(t^{n+1}\).
The point values at the latter two times are computed independently using the evolution operator and the reconstruction at \(t^n\). In the next section, we review the discrete kinetic relaxation framework that is used to derive the evolution operators.

\section{Discrete kinetic relaxation models}
\label{section:DiscreteKineticRelaxation}
In this section, we introduce discrete kinetic relaxation models. In Section \ref{section:dKAF} we use these models to derive approximate evolution operators. 

\subsection{General remarks}

Discrete kinetic models approximate nonlinear hyperbolic equations \eqref{eq:hypeq} by a family of semilinear relaxation systems \cite{aregba-driolletDiscreteKineticSchemes2000}:
\begin{equation}
    \begin{cases}
        \displaystyle \partial_t \mathbf{f}_k^\varepsilon+\lambda_{k,x}\partial_x\mathbf{f}_k^\varepsilon+\lambda_{k,y}\partial_y\mathbf{f}_k^\varepsilon
        = \frac{1}{\varepsilon}\left(\mathbf{M}_k(\mathbf{u}^\varepsilon)-\mathbf{f}_k^\varepsilon\right), \quad 1\leq k\leq N, \\[4pt]
        \mathbf{f}_k^\varepsilon(0,\mathbf{x})=\mathbf{M}_k(\mathbf{u}_0(\mathbf{x})),\quad\mathbf{x}\in\Omega.
    \end{cases}
    \label{eq:discreteKineticRelaxation}
\end{equation}
The macroscopic state is defined by \(\mathbf{u}^\varepsilon=\sum_{k=1}^{N}\mathbf{f}_k^\varepsilon\).
In one dimension, the \(y\)-terms are omitted and \(\lambda_k\) denotes the scalar discrete velocity.
Here \(\mathbf{f}_k^\varepsilon\in\mathbb{R}^m\) are the kinetic populations, \(\mathbf{M}_k(\mathbf{u}^\varepsilon)\in\mathbb{R}^m\) their equilibria, \(\mathbf{\bm{\lambda}}_k=(\lambda_{k,x},\lambda_{k,y})^\top\in\mathbb{R}^2\) the discrete velocities, and \(\varepsilon>0\) the relaxation time. The kinetic populations are initialized at equilibrium. Formally, under the following compatibility relations,
\begin{equation}
    \left\{\begin{aligned}
        \mathbf{u} &= \sum_{k=1}^{N} \mathbf{M}_k(\mathbf{u}), \\
        \mathbf{f}_\ell(\mathbf{u}) &= \sum_{k=1}^{N} \lambda_{k,\ell}\mathbf{M}_k(\mathbf{u}), \quad \ell\in\{x,y\},
    \end{aligned}\right.
    \label{eq:compatibilityRelations}
\end{equation}
as \(\varepsilon\) tends to zero, the populations approach equilibrium and summing their distributions yields the conservation law. Thus, at equilibrium, the zeroth and first-order moments of the discrete distribution recover the macroscopic state and the fluxes. As in rarefied gas dynamics \cite{cercignaniBoltzmannEquationIts1988,bhatnagarModelCollisionProcesses1954},
the system \eqref{eq:discreteKineticRelaxation} is a BGK approximation of \eqref{eq:hypeq}.
In Section \ref{section:dKAF}, we derive evolution operators from the discrete kinetic relaxation model in exactly this limit.

It is well known that \eqref{eq:discreteKineticRelaxation} requires a stability condition in order to produce the correct results in the limit. One such stability condition can be obtained by performing a Chapman-Enskog expansion \cite{aregba-driolletDiscreteKineticSchemes2000}, which up to second order in \(\varepsilon\) reads \begin{align}
    \partial_t \mathbf{u}^\varepsilon + \sum_{\ell\in\{x,y\}}\partial_\ell\mathbf{f}_\ell(\mathbf{u}^\varepsilon)
    &= \varepsilon\sum_{\ell\in\{x,y\}}\partial_\ell\left(\sum_{j\in\{x,y\}}B_{\ell j}(\mathbf{u}^\varepsilon)\partial_j\mathbf{u}^\varepsilon\right) +
    \mathcal{O}\left(\varepsilon^2\right), \label{eq:ChapmanEnskog}
\end{align} with \begin{align}
    B_{\ell j}(\mathbf{u}) &= \sum_{k=1}^{N}\lambda_{k,\ell}\lambda_{k,j}\mathbf{M}_k'(\mathbf{u})-\mathbf{f}_\ell'(\mathbf{u})\mathbf{f}_j'(\mathbf{u}), \quad \ell,j\in\{x,y\}.
\end{align} A sufficient condition for diffusivity is to require that \eqref{eq:ChapmanEnskog} is a first-order (in \(\varepsilon\)) dissipative approximation of \eqref{eq:hypeq}, i.e., \begin{align}
    \sum_{\ell,j\in\{x,y\}}\left\langle B_{\ell j}(\mathbf{u})\mathbf{z}_j,\mathbf{z}_\ell\right\rangle &\geq 0, \quad \forall\,\mathbf{z}_x,\mathbf{z}_y\in\mathbb{R}^m.
    \label{eq:diffusivity}
\end{align} Under the slightly more restrictive condition that the Maxwellian equilibria are nondecreasing, convergence of the solution in the scalar case was proven in \cite{natalini1998}. A related family of BGK models was studied in \cite{bouchut1999}. The key assumption is that the Jacobians of the Maxwellian equilibria have nonnegative spectra, i.e., \begin{align}
    \sigma \left(\mathbf{M}_k'\right) \subset [0, \infty), \quad \forall k, \label{eq:Bouchut}
\end{align} Under this condition, each entropy of \eqref{eq:hypeq} admits a corresponding kinetic entropy.
In the limit \(\varepsilon\to0\), the associated kinetic entropy inequality yields the corresponding Lax entropy inequality. We note that the conditions \eqref{eq:Bouchut} and \eqref{eq:diffusivity} refer to the continuous kinetic model. In Section \ref{section:stabilityAnalysis}, we investigate the numerical stability of the full Active Flux scheme. In the following subsections, we provide the discrete kinetic models used in the one-dimensional and two-dimensional test cases. We use Bouchut’s condition \eqref{eq:Bouchut} to determine the wave speeds of the discrete kinetic models.

\subsection{One-dimensional models: two-velocity symmetric and asymmetric cases}
\label{section:DKM1D}
We restrict ourselves to two discrete kinetic models with two velocities (\(N=2\)).
For discrete velocity models with a third (central) velocity see \cite{coulette2020} and references therein.
The first model uses symmetric velocities \(\lambda_1 = s_c > 0\) and \(\lambda_2 = -s_c\).
Then, solving the compatibility relations \eqref{eq:compatibilityRelations} for the equilibria yields, \begin{align}
    \mathbf{M}_1(\mathbf{u}) = \frac{1}{2} \left[ \mathbf{u} + \frac{\mathbf{f}(\mathbf{u})}{s_c} \right], \quad \mathbf{M}_2(\mathbf{u}) = \frac{1}{2} \left[ \mathbf{u} -
    \frac{\mathbf{f}(\mathbf{u})}{s_c} \right].
\end{align} This model is equivalent to Jin-Xin relaxation \cite{jinRelaxationSchemesSystems1995a}. The condition in equation \eqref{eq:Bouchut} then simplifies to the well-known
subcharacteristic condition \(  \rho(\mathbf{f}') \leq s_c \), with \( \rho(\mathbf{f}'(\mathbf{u})) \) the spectral radius of the Jacobian of the flux function. Alternatively, the
two velocities can be chosen asymmetrically, \(\lambda_1 = s_L < s_R\) and \(\lambda_2 = s_R\). The equilibria become \begin{align}
     \mathbf{M}_1(\mathbf{u}) = \frac{s_R \mathbf{u} - \mathbf{f}(\mathbf{u})}{s_R - s_L},\quad \mathbf{M}_2(\mathbf{u}) = \frac{\mathbf{f}(\mathbf{u}) - s_L \mathbf{u}}{s_R -
     s_L}.
\end{align} Then, the stability condition becomes \(s_R \geq \max \sigma(\mathbf{f}'(\mathbf{u}))\) and \(s_L \leq \min \sigma(\mathbf{f}'(\mathbf{u}))\), for every state under
consideration.
For scalar equations, the nonnegative-spectrum condition \eqref{eq:Bouchut} and the dissipativity condition \eqref{eq:diffusivity} are equivalent for both two-velocity models.

In the numerical experiments, the velocities are chosen in the following way. Define the minimum and maximum sampled wave speeds in a cell as \begin{align}
s_{\min,i}^n
&=\min_{q=-2,\ldots,2}\min\sigma\left(\mathbf{f}'\left(\mathbf{u}_{\mathrm{recon}}\left(x_i+\frac{q\Delta x}{4}\right)\right)\right),\\
s_{\max,i}^n
&=\max_{q=-2,\ldots,2}\max\sigma\left(\mathbf{f}'\left(\mathbf{u}_{\mathrm{recon}}\left(x_i+\frac{q\Delta x}{4}\right)\right)\right).
\end{align} 
For the symmetric model, the velocity \(s_c\) is then given by \begin{align}
    s_c = \max_{j \in \mathcal{I}} \max \left( \abs{s_{\min,j}^n}, \abs{s_{\max,j}^n} \right). \label{eq:symmetricwavespeedestimate}
\end{align} In the asymmetric case we use 
\begin{align}
    s_L = \min \left( 0, \min_{j \in \mathcal{I}} s_{\min,j}^n \right), \quad s_R = \max \left( 0, \max_{j \in \mathcal{I}} s_{\max,j}^n \right), \label{eq:asymmetricwavespeedestimate}
\end{align} where the positive and negative wave speeds are clipped to zero. For point-value approximations at a cell boundary \(x_{i+\frac12}\), we use the two adjacent cells, \(\mathcal{I}_{i+\frac12}=\{i,i+1\}\) in \eqref{eq:symmetricwavespeedestimate}/\eqref{eq:asymmetricwavespeedestimate}. For approximations at interior quadrature points in \(\mathcal{C}_i\), required by the fourth-order scheme in Section \ref{section:AF1DFourthOrder},
we include the cell and its two neighbors, \(\mathcal{I}_i=\{i-1,i,i+1\}\).

\subsection{Two-dimensional models}
\label{section:DKM2D}
We consider several discrete velocity models in two space dimensions. In this section, we give the velocities and equilibria, and detail how the discrete velocities are chosen to satisfy the stability condition \eqref{eq:Bouchut}. 

\underline{Model 1:} The diagonal relaxation method (\DRM{}) \cite{aregba-driolletDiscreteKineticSchemes2000}. \\
We consider the minimal case of three velocities \(N=3\), which are chosen as \begin{align}
	\mathbf{\bm{\lambda}}_1 = (-\lambda, 0)^\top, \; \mathbf{\bm{\lambda}}_2 = (0, -\lambda)^\top, \; \mathbf{\bm{\lambda}}_3 = (\lambda, \lambda)^\top.
\end{align} Then, the compatibility relations \eqref{eq:compatibilityRelations} provide three equations for three unknowns from which the following vector-valued Maxwellian functions can be obtained \begin{align}
	\mathbf{M}_1 = \frac{1}{3} \left[ \mathbf{u} - \frac{2}{\lambda} \mathbf{f}_x(\mathbf{u}) + \frac{1}{\lambda} \mathbf{f}_y(\mathbf{u}) \right],\;
	\mathbf{M}_2 = \frac{1}{3} \left[ \mathbf{u} + \frac{1}{\lambda} \mathbf{f}_x(\mathbf{u}) - \frac{2}{\lambda} \mathbf{f}_y(\mathbf{u}) \right],\;
	\mathbf{M}_3 = \frac{1}{3} \left[ \mathbf{u} + \frac{1}{\lambda} \mathbf{f}_x(\mathbf{u}) + \frac{1}{\lambda} \mathbf{f}_y(\mathbf{u}) \right].
\end{align} For \(\lambda>0\), the stability condition \eqref{eq:Bouchut} can be written as \begin{align}
   \lambda \geq \max \left[\max\sigma(-\mathbf{f}_x'-\mathbf{f}_y'), \max\sigma(2\mathbf{f}_x'-\mathbf{f}_y'), \max\sigma(-\mathbf{f}_x'+2\mathbf{f}_y')\right],
   \label{eq:BouchutDRM}
\end{align} which for scalar equations is equivalent to \eqref{eq:diffusivity}.

\underline{Model 2:} The (rotated) orthogonal velocity method (\ROVM{}/\OVM{}). \\
We consider a four-velocity model (\(N=4\)) in which the velocities point along the four diagonals, \begin{align}
    \mathbf{\bm{\lambda}}_1 = \frac{1}{\sqrt{2}}(\lambda, \lambda)^\top, \; \mathbf{\bm{\lambda}}_2 = \frac{1}{\sqrt{2}}(-\lambda, \lambda)^\top, \; \mathbf{\bm{\lambda}}_3 =
    \frac{1}{\sqrt{2}}(-\lambda, -\lambda)^\top, \; \; \mathbf{\bm{\lambda}}_4 = \frac{1}{\sqrt{2}}(\lambda, -\lambda)^\top. \label{eq:ROVMVelocities}
\end{align} These are the velocities used, up to a scaling, in \cite{arun2013}. The associated equilibria become \begin{align}
	\mathbf{M}_1(\mathbf{u})&=\frac{1}{4}\left[\mathbf{u}+\frac{\sqrt{2}}{\lambda}\left(\mathbf{f}_x(\mathbf{u})+\mathbf{f}_y(\mathbf{u})\right)\right], &
	\mathbf{M}_2(\mathbf{u})&=\frac{1}{4}\left[\mathbf{u}+\frac{\sqrt{2}}{\lambda}\left(-\mathbf{f}_x(\mathbf{u})+\mathbf{f}_y(\mathbf{u})\right)\right], \notag\\
	\mathbf{M}_3(\mathbf{u})&=\frac{1}{4}\left[\mathbf{u}-\frac{\sqrt{2}}{\lambda}\left(\mathbf{f}_x(\mathbf{u})+\mathbf{f}_y(\mathbf{u})\right)\right], &
	\mathbf{M}_4(\mathbf{u})&=\frac{1}{4}\left[\mathbf{u}+\frac{\sqrt{2}}{\lambda}\left(\mathbf{f}_x(\mathbf{u})-\mathbf{f}_y(\mathbf{u})\right)\right],
\end{align} and the stability condition becomes \begin{align}
    \lambda \geq 2\max\left(
	\rho\left(\frac{\mathbf{f}_x'(\mathbf{u})+\mathbf{f}_y'(\mathbf{u})}{\sqrt{2}}\right),
	\rho\left(\frac{-\mathbf{f}_x'(\mathbf{u})+\mathbf{f}_y'(\mathbf{u})}{\sqrt{2}}\right).
	\right) \label{eq:BouchutROVM}
\end{align} We refer to the model with the velocities \eqref{eq:ROVMVelocities} rotated by \(\pi/4\) as the Orthogonal Velocity Method (\OVM{}), i.e., \begin{align}
    \mathbf{\bm{\lambda}}_1 &= (\lambda,0)^\top, \quad \mathbf{\bm{\lambda}}_2 = (0,\lambda)^\top, \quad
    \mathbf{\bm{\lambda}}_3 = (-\lambda,0)^\top, \quad \mathbf{\bm{\lambda}}_4 = (0,-\lambda)^\top.
\end{align} 
This is a special case of the orthogonal velocity method from \cite{aregba-driolletDiscreteKineticSchemes2000} with four velocities and one amplitude, see the reference for more information.

Whereas the \DRM{} and \OVM{} methods generate evolution operators intended for general hyperbolic equations, the following two Mach cone-type models are intended specifically for the (linearized) Euler equations and are meant to take into account the multi-dimensional acoustic waves. 

\underline{Model 3:} The Mach cone models \\
Motivated by the local propagation geometry of the Euler equations and the idea to split evolution in acoustic and advective subsystems
\cite{eymannMultidimensionalActiveFlux2013}, we consider a Mach cone-like discrete velocity method. Consider a frozen representative fluid velocity \(\mathbf{a} = \left[a_x, a_y\right]^\top\), defined later. 
Let \(\theta_k=\theta_a+(k-1)2\pi/N+\theta\) and \(\mathbf{n}_k=(\cos\theta_k,\sin\theta_k)^\top\), where \(\theta_a=\operatorname{atan2}(a_y,a_x)\) for \(\mathbf{a}\ne0\), and \(\theta_a=0\) when \(\mathbf{a}=0\). We choose \(N \geq 3\) discrete velocities evenly spaced on a circle centered at \(\mathbf{a}\) with radius \(R\),
\begin{align}
	\mathbf{\bm{\lambda}}_k=\mathbf{a}+R\mathbf{n}_k,
	\qquad k=1,\ldots, N,\qquad R>0. \label{eq:shiftedVelocities}
\end{align} Geometrically, these velocities form an \(N\)-ray approximation of the boundary of a (linear) acoustic domain of dependence, centered at the representative velocity \(\mathbf{a}\). The prescribed rotation angle \(\theta\) aligns the first ray with a grid axis when \(\theta=-\theta_a\), or with the fluid flow when \(\theta=0\). The compatibility relations \eqref{eq:compatibilityRelations} are satisfied by the following equilibria
\begin{align}
        \mathbf{M}_k(\mathbf{u})=\frac{1}{N}\left[\mathbf{u}+\frac{2}{R}\mathbf{n}_k\cdot\left(\mathbf{f}(\mathbf{u})-\mathbf{a}\mathbf{u}\right)\right].
	\label{eq:ThreeVelocityMachConeMaxwellian}
\end{align}
We use \(\mathbf{a}\mathbf{u}\) as shorthand for \((a_x\mathbf{u},a_y\mathbf{u})\). The parameters \(\mathbf{a}\), \(R\), and \(\mathbf{n}_k\) are held fixed when differentiating
the equilibria with respect to \(\mathbf{u}\).
The stability condition \eqref{eq:Bouchut} becomes
\begin{align}
	\sigma\left(\frac{1}{N}\left[I+\frac{2}{R}\left(J(\mathbf{n}_k)-(\mathbf{a}\cdot\mathbf{n}_k)I\right)\right]\right)\subset[0,\infty),
	\qquad k=1,\ldots,N
\end{align}
For a hyperbolic system, let \(\mu_k^-(\mathbf{u})=\min\sigma(J(\mathbf{n}_k))\) denote the smallest directional characteristic speed. Since \(R>0\), the $N$ spectral conditions
are equivalent to
\begin{align}
	R\geq 2\max_{1\leq k\leq N}\left[\mathbf{a}\cdot\mathbf{n}_k-\mu_k^-(\mathbf{u})\right]. \label{eq:ThreeVelocityMachConeGeneralBouchut}
\end{align}
This condition is imposed together with \(R>0\); if the right-hand side is nonpositive, every positive radius satisfies it. For the Euler equations, setting
\(\mathbf{v}=(v_x,v_y)^\top\) and with \(c\) the sound speed, the smallest eigenvalue yields the equivalent restriction
\begin{align}
	R\geq2\left(c-\min_{1\leq k\leq N}(\mathbf{v}-\mathbf{a})\cdot\mathbf{n}_k\right). \label{eq:NVelocityMachConeRadiusRestriction2D}
\end{align} In particular, choosing the frozen center from the local fluid velocity, \(\mathbf{a}=\mathbf{v}\), reduces the condition to \(R\geq2c\).
The numerical velocity circle then has at least twice the radius of the physical acoustic circle. We use the following naming convention for the Mach cone models. \MachCone{N} refers to an $N$-velocity model where the first direction \(\mathbf{n}_1\) is aligned with the representative fluid velocity (\(\theta = 0\)). Equivalently, \GAMachCone{N}, or grid aligned \MachCone{N}, aligns the first direction \(\mathbf{n}_1\) with the positive x-axis (\(\theta = -\theta_a\)). \MachConeR{N} and \GAMachConeR{N} apply an additional \(\pi/N\) rotation with respect to \MachCone{N} and \GAMachCone{N}. 

\underline{Model 4:} The central Mach cone models \\
As discussed in Section \ref{section:stability2DLinearizedEuler} below, the Mach cone models suffer from instabilities that may limit the time step.
We found that including an additional central characteristic to the Mach cone model improves the observed stability. Thus, we now take \(N \geq 4\), ensuring at least three radial velocities, and set
\begin{align}
    \mathbf{\bm{\lambda}}_1&=\mathbf{a}, &
    \mathbf{\bm{\lambda}}_{k}&=\mathbf{a}+R\mathbf{n}_{k-1}, \quad k=2,\ldots,N,
\end{align}
where the representative velocity $\mathbf{a}$ and radial vectors $\mathbf{n}_k$ are defined as before using \(N-1\) radial velocities. We assign the following equilibria to the kinetic populations,
\begin{align}
    \mathbf{M}_1(\mathbf{u})&=\mathbf{C}(\mathbf{u}),\\
    \mathbf{M}_{k}(\mathbf{u})
    &=\frac{1}{N-1}\left[\mathbf{u}-\mathbf{C}(\mathbf{u})
    +\frac{2}{R}\mathbf{n}_{k-1}\cdot\left(\mathbf{f}(\mathbf{u})-\mathbf{a}\mathbf{u}\right)\right], \quad k=2,\ldots,N.
\end{align} It is straightforward to show that these equilibria satisfy the compatibility relations \eqref{eq:compatibilityRelations}. Here $\mathbf{C}(\mathbf{u})$ is the central population, which is chosen based on a physically relevant quantity. 

Consider the linearized Euler equations \eqref{eq:linearizedEulerFluxes}. By performing a change of variables \(s' = \rho' - p' /c^2\), we find an evolution equation for the
entropy-mode variable \(s'\), \begin{align}
    \partial_t s' + v_{x,0}\partial_x s' + v_{y,0}\partial_y s' = 0. \label{eq:pureadvection}
\end{align} The entropy-mode variable is constant along straight characteristics with velocity $\mathbf{v}_0=(v_{x,0},v_{y,0})^\top$. Thus, for the linearized
Euler equations, we choose to transport this entropy-mode variable along the central characteristic \(\mathbf{a} = \mathbf{v}_0\) with \begin{align}
    \mathbf{C}(\mathbf{u})=\begin{pmatrix}\rho'-p'/c^2\\0\\0\\0\end{pmatrix}.
\end{align} Then, the radial velocities \(k=2,\ldots,N\) carry the remaining acoustic and vortical modes. For the (nonlinear) Euler equations, we extend this construction in
conservative variables. We choose a positive, frozen reference sound speed \(c_0\). The density contribution $\rho-p/c_0^2$ is assigned the momentum and kinetic energy associated with transport at the representative velocity $\mathbf a$,
\begin{align}
    \mathbf{C}(\mathbf{u})
    &=\left(\rho-\frac{p}{c_0^2}\right)
    \begin{pmatrix}1\\a_x\\a_y\\\frac12\|\mathbf{a}\|^2\end{pmatrix}.
\end{align} For all other equations, such as the linear advection equation, Burgers' equation and the linear acoustics equations, we set the central population to the zero vector such that the model reduces to the Mach cone model without central population.

Due to the additional central population, the stability condition \eqref{eq:Bouchut} is different from that of the Mach cone model without the central velocity. In the numerical experiments, we nevertheless use the radius prescription \eqref{eq:NVelocityMachConeRadiusRestriction2D}, and observe that the presence of a central population improves stability. We use a naming convention analogous to that of the previous Mach cone models. \CMachCone{M} denotes a model with $M=N-1$ radial velocities and $N$ total velocities. `GA' aligns the first radial velocity with the positive \(x\)-axis. 
Alignment of the radial velocities with the grid, and an additional rotation are denoted with `GA' and `R' as before. 

Figure \ref{fig:discreteVelocityModels} illustrates the four discrete velocity constructions.

\begin{figure}[htbp]
\centering
\tikzset{
    velocity axes/.style={->,gray!60,line width=0.35pt},
    kinetic velocity/.style={-{Stealth[length=2mm]},line width=0.7pt},
    velocity circle/.style={gray!65,dashed,line width=0.4pt},
    velocity construction/.style={gray!65,densely dotted,line width=0.4pt}
}
\newcommand{\machConeVelocityDiagram}[1]{%
\begin{tikzpicture}[x=1.05cm,y=1.05cm,font=\scriptsize]
    \path[use as bounding box] (-1.45,-1.45) rectangle (1.95,1.65);
    \coordinate (O) at (0,0);
    \coordinate (A) at (45:0.65);
    \draw[velocity axes] (-1.35,0) -- (1.65,0) node[right] {$x$};
    \draw[velocity axes] (0,-1.3) -- (0,1.45) node[above] {$y$};
    \draw[velocity circle] (A) circle (0.95);
    \foreach \k/\angle/\anchor in {1/0/west,2/90/south west,3/180/south east,4/270/north west} {
        \coordinate (P\k) at ($(A)+(\angle:0.95)$);
        \pgfmathtruncatemacro{\velocityindex}{\k+#1}
        \draw[velocity construction] (A) -- (P\k);
        \draw[kinetic velocity] (O) -- (P\k) node[anchor=\anchor,inner sep=1.5pt] {$\mathbf{\bm{\lambda}}_{\velocityindex}$};
    }
    \node[anchor=west,fill=white,inner sep=1pt] at ($(A)+(90:0.53)$) {$R$};
    \ifnum#1=0
        \draw[kinetic velocity,blue!70!black,dashed] (O) -- (A) node[pos=0.65,above left,inner sep=1pt] {$\mathbf{a}$};
        \draw[gray!65] (0.3,0) arc[start angle=0,end angle=45,radius=0.3];
        \node at (30:0.6) {$\theta_a$};
        \draw[velocity construction] (A) -- ($(A)+(45:0.6)$);
        \draw[gray!65,->] ($(A)+(45:0.35)$) arc[start angle=45,end angle=0,radius=0.35];
        \node at ($(A)+(20:0.53)$) {$\theta$};
    \else
        \draw[kinetic velocity,blue!70!black] (O) -- (A);
        \node[anchor=west,blue!70!black,inner sep=1pt] at ($(A)+(0.1,0.1)$) {$\mathbf{\bm{\lambda}}_1=\mathbf{a}$};
    \fi
    \fill[blue!70!black] (A) circle (1.3pt);
    \fill (O) circle (1pt) node[below left,inner sep=1pt] {$\mathbf{0}$};
\end{tikzpicture}%
}
\begin{subfigure}[b]{0.24\textwidth}
\centering
\begin{tikzpicture}[x=1.05cm,y=1.05cm,font=\scriptsize]
    \path[use as bounding box] (-1.45,-1.45) rectangle (1.95,1.65);
    \coordinate (O) at (0,0);
    \draw[velocity axes] (-1.35,0) -- (1.65,0) node[right] {$x$};
    \draw[velocity axes] (0,-1.3) -- (0,1.45) node[above] {$y$};
    \draw[kinetic velocity] (O) -- (-1.05,0) node[above,inner sep=2pt] {$\mathbf{\bm{\lambda}}_1$};
    \draw[kinetic velocity] (O) -- (0,-1.05) node[right,inner sep=2pt] {$\mathbf{\bm{\lambda}}_2$};
    \draw[kinetic velocity] (O) -- (1.05,1.05) node[right,inner sep=2pt] {$\mathbf{\bm{\lambda}}_3$};
    \fill (O) circle (1pt) node[below left,inner sep=1pt] {$\mathbf{0}$};
\end{tikzpicture}
\caption{\DRM{}.}
\end{subfigure}\hfill
\begin{subfigure}[b]{0.24\textwidth}
\centering
\begin{tikzpicture}[x=1.05cm,y=1.05cm,font=\scriptsize]
    \path[use as bounding box] (-1.45,-1.45) rectangle (1.95,1.65);
    \coordinate (O) at (0,0);
    \draw[velocity axes] (-1.35,0) -- (1.65,0) node[right] {$x$};
    \draw[velocity axes] (0,-1.3) -- (0,1.45) node[above] {$y$};
    \draw[velocity circle] (O) circle (1.05);
    \draw[velocity construction] (O) -- (1.05,0) node[midway,below,inner sep=2pt] {$\lambda$};
    \foreach \k/\angle/\anchor in {1/45/south west,2/135/south east,3/225/north east,4/315/north west} {
        \draw[kinetic velocity] (O) -- (\angle:1.05) node[anchor=\anchor,inner sep=1.5pt] {$\mathbf{\bm{\lambda}}_\k$};
    }
    \fill (O) circle (1pt) node[below left,xshift=-5pt,inner sep=1pt] {$\mathbf{0}$};
\end{tikzpicture}
\caption{\ROVM{}.}
\end{subfigure}\hfill
\begin{subfigure}[b]{0.24\textwidth}
\centering
\machConeVelocityDiagram{0}
\caption{\GAMachCone{4}.}
\end{subfigure}\hfill
\begin{subfigure}[b]{0.24\textwidth}
\centering
\machConeVelocityDiagram{1}
\caption{\GACMachCone{4}.}
\end{subfigure}
\caption{Discrete velocities of \DRM{}, \ROVM{}, \GAMachCone{4}, and \GACMachCone{4} in velocity space.
Solid arrows denote discrete velocities, and dashed circles mark the velocity circles.
The Mach cone models each have four radial velocities on a circle of radius $R$ centered at $\mathbf{a}$, giving $N=4$ in (c) and $N=5$ in (d).
The blue arrow marks $\mathbf{a}$, which is an additional discrete velocity only in (d).
In (c), $\theta_a$ is the angle of $\mathbf{a}$ to the positive $x$-axis and $\theta=-\theta_a$ aligns the first radial direction with that axis;
(d) uses the same geometry.}
\label{fig:discreteVelocityModels}
\end{figure}

\underline{Practical choices:} \\

The first two models set the wave speed \(\lambda\) using bounds on the eigenvalues of the flux Jacobians. The Mach cone models use a representative fluid velocity
\(\mathbf{a}\) and radius \(R\), chosen based on the fluid velocity and sound speed. Here, we describe how these quantities are chosen numerically.
All quantities are obtained from the available data at time \(t^n\).

For the diagonal relaxation method, in every cell, we store the minimal and maximal eigenvalues of \(\mathbf{f}_x'\) and \(\mathbf{f}_y'\) computed over eight boundary point
values,
the cell average, and four interior reconstruction evaluations at normalized coordinates \((\xi,\eta)\in\{-1/4,1/4\}^2\).
For boundary point-value approximations, these eigenvalue bounds are first combined over all cells sharing the evaluation point: two cells at an edge midpoint and four at a vertex.
Writing the combined bounds as \(s_x^\pm\) and \(s_y^\pm\), we use
\begin{align}
    \lambda=\max\left(-s_x^- -s_y^-, 2s_x^+-s_y^-, -s_x^-+2s_y^+\right).
\end{align} For scalar equations and symmetrisable systems such as Euler and linear acoustics, this provides an upper bound for the required wave speed over the sampled states.
The rotated orthogonal velocity method uses the same sampled states. In each cell, we store the maximum of the right-hand side of \eqref{eq:BouchutROVM},
and take the maximum over all cells sharing the evaluation point.

For the Mach cone models, we store the minimum and maximum of each advective velocity component together with the maximum sound speed in every cell, using the same sampled states.
For linear advection, the advective velocity is the prescribed advection velocity; for the Euler equations, it is the local momentum divided by the density.
For linear acoustics, the background advective velocity is zero. We take the sound speed to be zero for linear advection, the prescribed acoustic wave speed for linear acoustics,
and the local sound speed for the Euler equations. The center velocity \(\mathbf{a}\) is obtained from the stored point value at the evaluation location at time \(t^n\). For each
discrete direction, we bound the relative velocity using the stored minimum and maximum of each velocity component.
The radius \(R\) is chosen as the maximum of the resulting cell bounds from \eqref{eq:NVelocityMachConeRadiusRestriction2D} over all cells sharing the evaluation point. The center and radius are held fixed throughout the recursive evolution described in Section \ref{section:GeneraldKAF}.

For constant linear advection, these choices give \(R=0\). We treat this as a degenerate case: all discrete velocities equal the prescribed advection velocity,
and the equilibria are defined as \(\mathbf{M}_k(\mathbf{u})=\mathbf{u}/N\).

\section{Evolution operators from semi-Lagrangian relaxed schemes}
\label{section:dKAF}
In Section \ref{section:GeneraldKAF}, we derive approximate evolution operators for nonlinear hyperbolic equations \eqref{eq:hypeq} from associated discrete kinetic relaxation models \eqref{eq:discreteKineticRelaxation}. We do so by writing the relaxation model in semi-Lagrangian form and performing one step of a Diagonally Implicit Runge-Kutta (DIRK) method in Shu-Osher form, which allows systematic generalization; see also the explanation given in Section \ref{section:evooperators}. Then, in the limit of the relaxation parameter \(\varepsilon\) to zero, we obtain evolution operators for the macroscopic equation. In Section \ref{section:dKAF2}, as an example, we study the simplest case of evolution operators in one space dimension. In Section \ref{section:dKAF3}, we give an evolution operator for third-order Active Flux and show that it consists of linear combinations of approximate Riemann states. The extension to fourth-order Active Flux is not straightforward due to additional order constraints that must be satisfied by the DIRK method to maintain its order in the zero relaxation limit. In Section \ref{section:dKAF4}, we use additional order conditions derived in \cite{ding2023} to develop efficient evolution operators for fourth-order Active Flux. 
\subsection{The general case}
\label{section:GeneraldKAF}
We give the construction in two space dimensions; in one dimension, vector positions and velocities are replaced by scalar positions and velocities.
For an arbitrary endpoint \((t_\star,\mathbf{y})\), let \(\mathbf{X}_k(t;t_\star,\mathbf{y})\) denote the characteristic of population \(k\) that passes through \(\mathbf{y}\) at \(t = t_\star\). We denote the numerical kinetic populations by \(\widetilde{\mathbf{f}}_k^\varepsilon\) and their macroscopic sum by
\(\widetilde{\mathbf{u}}^\varepsilon=\sum_{k=1}^N\widetilde{\mathbf{f}}_k^\varepsilon\).
The discrete kinetic model in semi-Lagrangian form reads
\begin{align}
    \dv{\mathbf{f}_k^\varepsilon(t,\mathbf{X}_k(t;t_\star,\mathbf{y}))}{t}
    &= \frac{1}{\varepsilon}\mathcal{Q}\left(\mathbf{f}_k^\varepsilon(t,\mathbf{X}_k(t;t_\star,\mathbf{y}))\right),
    \quad 1\leq k\leq N, \label{eq:semiLagrangianForm} \\
    \dv{\mathbf{X}_k(t;t_\star,\mathbf{y})}{t} &= \mathbf{\bm{\lambda}}_k,
    \qquad \mathbf{X}_k(t_\star;t_\star,\mathbf{y})=\mathbf{y}. \label{eq:characteristicODE}
\end{align}
Here, \(\mathbf{X}_k,\mathbf{\bm{\lambda}}_k\in\mathbb{R}^2\), and the collision operator is
\begin{align*}
    \mathcal{Q}(\mathbf{f}_k^\varepsilon(t,\mathbf{x})) &= \mathbf{M}_k(\mathbf{u}^\varepsilon(t,\mathbf{x}))-\mathbf{f}_k^\varepsilon(t,\mathbf{x}),
    \qquad \mathbf{u}^\varepsilon(t,\mathbf{x})=\sum_{k=1}^N \mathbf{f}_k^\varepsilon(t,\mathbf{x}).
\end{align*}
For notational convenience, we suppress the dependence of \(\mathcal{Q}\) on the macroscopic state.
The velocities \(\mathbf{\bm{\lambda}}_k\) are chosen locally from the solution at time \(t^n\) and are fixed throughout the time step.
The characteristics are therefore straight lines,
\begin{align*}
    \mathbf{X}_k(t;t_\star,\mathbf{y}) &= \mathbf{y}+(t-t_\star)\mathbf{\bm{\lambda}}_k.
\end{align*}

Denote the Butcher tableau of an \(s\)-stage DIRK method \(\begin{array}{c|c} \mathbf{c} & A \\ \hline & \mathbf{b}^\top \end{array}\), with intermediate coefficient vector
\(\mathbf{c} = \left[c_1,\ldots,c_s\right]^\top\) and quadrature weights \(\mathbf{b} = \left[b_1, \ldots, b_s \right]^\top\). We denote the substage times as \(t^{(r)} = t^n +
c_r \Delta t\). As we are interested in the zero-relaxation limit, we only consider DIRK methods that are asymptotically preserving (AP), i.e. the schemes must become a consistent
discretisation of their macroscopic limit as \(\varepsilon \to 0\). For stiffly accurate (SA) DIRK schemes, the numerical solution at the new time level coincides with the final
stage, with \(c_s=1\) and \(A(s, :) = \mathbf{b}^\top\) \cite{dimarco2013}. The numerical solution therefore inherits the equilibrium property of the final stage in the
zero-relaxation limit. For stage \(r\), we set \(t_\star=t^{(r)}\), so that
\(\mathbf{X}_k(t^{(q)};t^{(r)},\mathbf{y})=\mathbf{y}-(c_r-c_q)\mathbf{\bm{\lambda}}_k\Delta t\).
Applying the DIRK discretisation to \eqref{eq:semiLagrangianForm} along this characteristic gives the numerical stage value \begin{align}
        \widetilde{\mathbf{f}}^{\varepsilon}_k(t^{(r)}, \mathbf{y}) = \widetilde{\mathbf{f}}^{\varepsilon}_k(t^n, \mathbf{y}-c_r \mathbf{\bm{\lambda}}_k \Delta t) + \frac{\Delta
        t}{\varepsilon} \sum_{q = 1}^{r-1}
    a_{rq} \mathcal{Q}\left(\widetilde{\mathbf{f}}^{\varepsilon}_k(t^{(q)}, \mathbf{y} - (c_r - c_q)\mathbf{\bm{\lambda}}_k \Delta t)\right) + \frac{\Delta t}{\varepsilon} a_{rr}
    \mathcal{Q}\left(
    \widetilde{\mathbf{f}}^{\varepsilon}_k(t^{(r)}, \mathbf{y}) \right). \label{eq:ClassicalDIRK}
\end{align} The formulation \eqref{eq:ClassicalDIRK} evaluates the collision operator at all previous substage times. It is convenient to rewrite \eqref{eq:ClassicalDIRK} in Shu-Osher form, \begin{align}
        \widetilde{\mathbf{f}}^{\varepsilon}_k(t^{(r)}, \mathbf{y}) = \left(1 - \sum_{q=1}^{r-1} \tilde{b}_{rq} \right) \widetilde{\mathbf{f}}^{\varepsilon}_k(t^n, \mathbf{y}-c_r
        \mathbf{\bm{\lambda}}_k \Delta t) +
    \sum_{q=1}^{r-1} \tilde{b}_{rq} \widetilde{\mathbf{f}}^{\varepsilon}_k(t^{(q)}, \mathbf{y} - (c_r - c_q)\mathbf{\bm{\lambda}}_k \Delta t) + \frac{\Delta t}{\varepsilon} a_{rr}
    \mathcal{Q}\left(
    \widetilde{\mathbf{f}}^{\varepsilon}_k(t^{(r)}, \mathbf{y}) \right), \label{eq:ShuOsherForm}
\end{align} where the coefficients \(\tilde{b}_{rq}\) are given by the recursive relation \cite[Lemma~3.1]{ding2023} assuming \(a_{qq} > 0\) \begin{align}
    \tilde{b}_{rq} = \frac{a_{rq}}{a_{qq}} - \sum_{v=q+1}^{r-1} \frac{a_{rv} \tilde{b}_{vq}}{a_{vv}}, \quad r > q \geq 1. \label{eq:ShuOsherCoefficients}
\end{align} In Shu-Osher form \eqref{eq:ShuOsherForm}, the collision term is only evaluated at the current stage. Summing over the \(N\) kinetic populations in Equation \eqref{eq:ShuOsherForm} yields \begin{align}
        \widetilde{\mathbf{u}}^\varepsilon(t^{(r)}, \mathbf{y}) = \left(1 - \sum_{q=1}^{r-1} \tilde{b}_{rq} \right) \sum_{k=1}^{N} \widetilde{\mathbf{f}}^{\varepsilon}_k(t^n,
        \mathbf{y}-c_r \mathbf{\bm{\lambda}}_k \Delta
    t) + \sum_{q=1}^{r-1} \tilde{b}_{rq} \left[ \sum_{k=1}^{N} \widetilde{\mathbf{f}}^{\varepsilon}_k(t^{(q)}, \mathbf{y} - (c_r - c_q)\mathbf{\bm{\lambda}}_k \Delta t)  \right].
    \label{eq:UUpdate1}
\end{align} Here, we have used the compatibility condition \eqref{eq:compatibilityRelations} and the definition of \(\widetilde{\mathbf{u}}^\varepsilon\), which imply \begin{align}
        \sum_{k=1}^{N} \mathcal{Q}(\widetilde{\mathbf{f}}_k^\varepsilon(t, \mathbf{y})) = \sum_{k=1}^{N} \left(
        \mathbf{M}_k(\widetilde{\mathbf{u}}^\varepsilon)-\widetilde{\mathbf{f}}_k^\varepsilon(t, \mathbf{y})
    \right) = 0.
\end{align} As in rarefied gas dynamics, the constant function $1$ is therefore a collision invariant, expressing that the collision operator preserves the macroscopic state. Observe that at this point, the solution at time $t^{(r)}$ only depends on populations at earlier times, i.e. the implicit nature of the update is lost and it has become purely explicit.

\begin{figure}[htbp]
	\centering
	\begin{subfigure}{0.32\textwidth}
		\centering
		 \includegraphics[width=\linewidth]{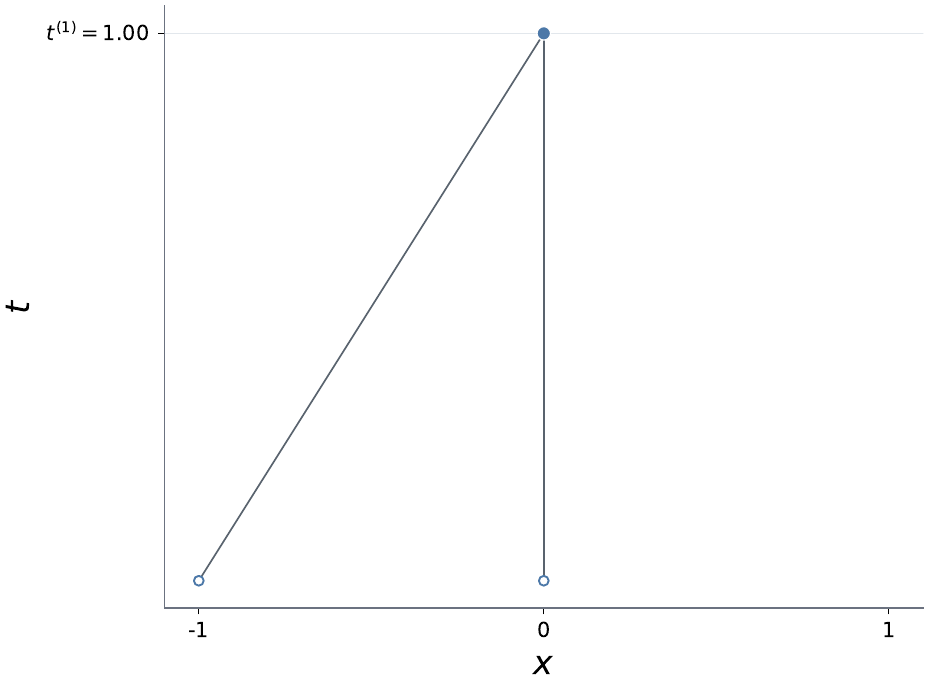}
		\caption{HLL-type with BE. }
		\label{fig:1DSecondOrderHLL}
	\end{subfigure}
	\begin{subfigure}{0.32\textwidth}
		\centering
		 \includegraphics[width=\linewidth]{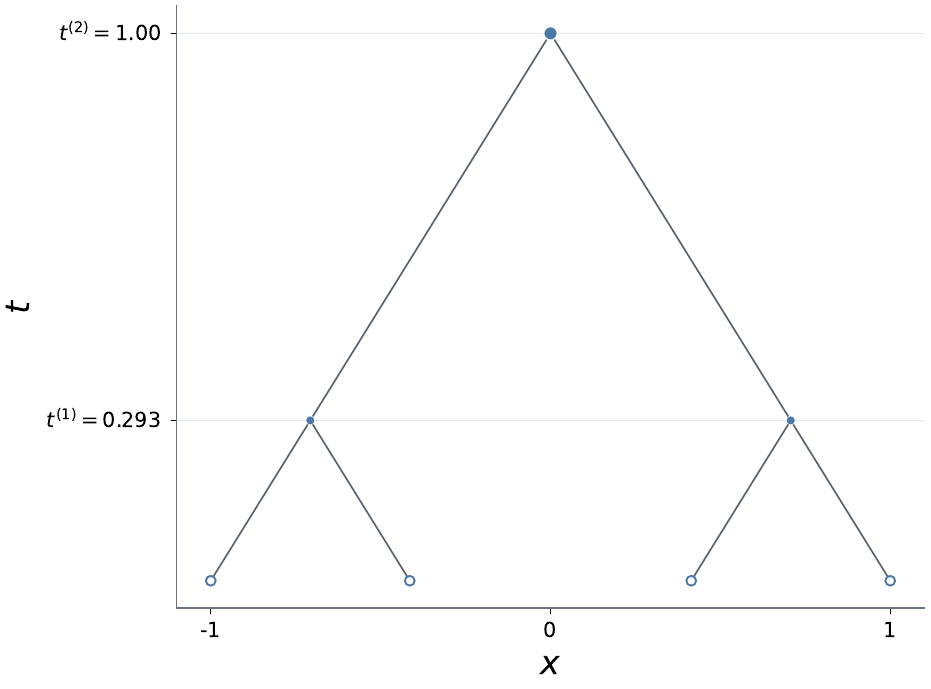}
		\caption{LLF-type with DIRK2. }
		\label{fig:1DThirdOrderRusanov}
	\end{subfigure}
    \begin{subfigure}{0.32\textwidth}
		\centering
		 \includegraphics[width=\linewidth]{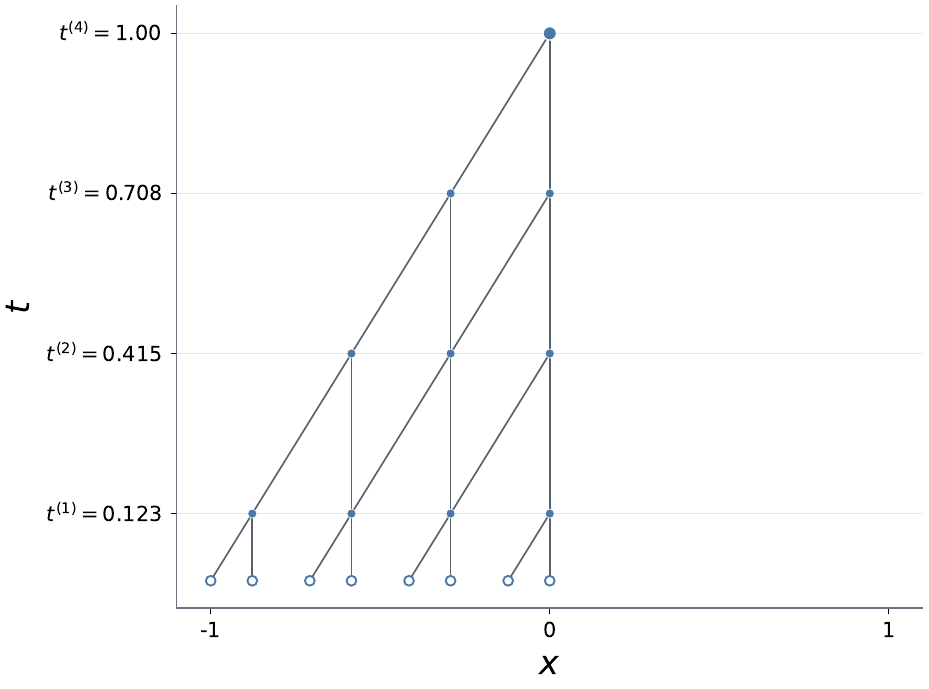}
		\caption{HLL-type with DIRK4 LC (\mbox{Table~\ref{tab:dirk4Equidistant2}}).}
		\label{fig:1DFourthOrderHLL}
	\end{subfigure}
        \caption{Diagram of several evolution operators in one space dimension evaluated at the origin. The figures were generated with \(\Delta t = 1\). For the symmetric LLF-type
	velocity model we used \(s_c=1\). For the asymmetric HLL-type model we used \(s_R=1\) and \(s_L=0\). The outer characteristics on all plots are due to Equation
	\eqref{eq:generalEvoOp} with \(r=s\). The recursive evaluation yields the `inner' characteristics. Note that nodes may overlap, allowing for reuse. The nodes at time \(t^n\)
	(hollow points) are obtained by evaluating the reconstruction at the characteristic feet. Nodes at future times (solid points) are obtained from the evolution operator and can be
	interpreted as linear combinations of intermediate states associated with approximate Riemann solvers, see Section \ref{section:dKAF2}.}
	\label{fig:1DEvoOps}
\end{figure}

By using the definition of the collision operator and Equation
\eqref{eq:ShuOsherForm}, we can show that the substages \(\widetilde{\mathbf{f}}^{\varepsilon}_k(t^{(r)}, \mathbf{y})\) collapse to equilibrium in the limit \(\varepsilon \to 0\)
\begin{align}
    \begin{aligned}
\widetilde{\mathbf{f}}_k^\varepsilon(t^{(r)}, \mathbf{y})
&=\frac{\varepsilon}{\varepsilon+a_{rr}\Delta t}
\Biggl[
\left(1-\sum_{q=1}^{r-1}\tilde{b}_{rq}\right)
\widetilde{\mathbf{f}}_k^\varepsilon(t^n, \mathbf{y}-c_r\mathbf{\bm{\lambda}}_k\Delta t)+\sum_{q=1}^{r-1}\tilde{b}_{rq}
\widetilde{\mathbf{f}}_k^\varepsilon\!\left(t^{(q)}, \mathbf{y}-(c_r-c_q)\mathbf{\bm{\lambda}}_k\Delta t\right)
\Biggr]
\\
&\quad
+\frac{a_{rr}\Delta t}{\varepsilon+a_{rr}\Delta t}
\mathbf{M}_k\!\left(\widetilde{\mathbf{u}}^\varepsilon(t^{(r)}, \mathbf{y})\right).
\end{aligned}
\end{align} For fixed \(\Delta t>0\), assume bounded stage values and denote the limit of \(\widetilde{\mathbf{u}}^\varepsilon\) by \(\widetilde{\mathbf{u}}\). Taking
\(\varepsilon\to0\) then gives
\begin{align}
    \widetilde{\mathbf{f}}_k^\varepsilon(t^{(r)}, \mathbf{y}) \xrightarrow{\varepsilon\to0} \mathbf{M}_k\!\left(\widetilde{\mathbf{u}}(t^{(r)}, \mathbf{y})\right).
\end{align} If we then additionally assume that the populations are in equilibrium at the start of the time step \(t^n\), Equation \eqref{eq:UUpdate1} becomes, with $1 \leq r \leq s$ \begin{align}
        \widetilde{\mathbf{u}}(t^{(r)}, \mathbf{y}) = \left(1 - \sum_{q=1}^{r-1} \tilde{b}_{rq} \right) \sum_{k=1}^{N} \mathbf{M}_k(\widetilde{\mathbf{u}}(t^n, \mathbf{y}-c_r
        \mathbf{\bm{\lambda}}_k \Delta t)) + \sum_{q=1}^{r-1}
    \tilde{b}_{rq} \left[ \sum_{k=1}^{N} \mathbf{M}_k(\widetilde{\mathbf{u}}(t^{(q)}, \mathbf{y} - (c_r - c_q)\mathbf{\bm{\lambda}}_k \Delta t)) \right]. \label{eq:generalEvoOp}
\end{align} Thus, at every point \((t^{(r)}, \mathbf{y})\) in space-time, \(N\) characteristics are traced back to all previous substages. At every substage, the solution
\(\widetilde{\mathbf{u}}\left(t^{(q)}, \mathbf{y}-(c_r-c_q)\mathbf{\bm{\lambda}}_k\Delta t\right)\) is required at off-grid points, for which we recursively use the formula
\eqref{eq:generalEvoOp}. The
same velocity set is used throughout the recursion. The recursion terminates at time \(t^n\), where all departure-point values are obtained from the global reconstruction,
\(\widetilde{\mathbf{u}}(t^n,\mathbf{x})=\mathbf{u}_{\mathrm{recon}}(\mathbf{x})\). Taking \(r=s\), this recursion defines the approximate evolution operator at time
\(t^n+\Delta t\) from the reconstructed field at time \(t^n\). Several evolution operators in one space dimension are visualized in Figure \ref{fig:1DEvoOps} and examples follow in the Sections below.

\subsection{Evolution operators for second-order Active Flux and the link with approximate Riemann solvers in 1D}
\label{section:dKAF2}
\begin{table}[h]
    \centering
    \renewcommand{\arraystretch}{1.2}

$$
    \begin{array}{c|c}
        1 & 1 \\
        \hline
        & 1
    \end{array}
$$

    \caption{Butcher tableau of the backward Euler method, a one-stage, first-order, stiffly accurate DIRK scheme.}
    \label{tab:backwardEuler}
\end{table}
In the simplest case, the procedure from the previous section uses the backward Euler (BE) method, the Butcher tableau of which is given in Table \ref{tab:backwardEuler}. Then, Equation \eqref{eq:generalEvoOp} evaluated at a boundary edge \(x_{i+\frac{1}{2}}\) becomes \begin{align}
    \widetilde{\mathbf{u}}(t^{n+1}, x_{i+\frac{1}{2}}) = \sum_{k=1}^N \mathbf{M}_k(\widetilde{\mathbf{u}}(t^n, x_{i+\frac{1}{2}} - \Delta t \lambda_k)). \label{eq:1DBEEvoOp}
\end{align} Thus, \(N\) evaluations of the reconstruction are required at the previous time step \(t^n\). Then, the equilibria $\mathbf{M}_k$ are to be evaluated at the interpolated quantities and summed to obtain a point-value approximation at \(x_{i+\frac{1}{2}}\). For the one-dimensional model from Section \ref{section:DKM1D} with the symmetric velocity choice, this becomes \begin{align}
    \widetilde{\mathbf{u}}(t^{n+1}, x_{i+\frac{1}{2}}) &= \mathbf{M}_1(\widetilde{\mathbf{u}}(t^n, x_{i+\frac{1}{2}} - s_c \Delta t)) + \mathbf{M}_2(\widetilde{\mathbf{u}}(t^n,
    x_{i+\frac{1}{2}} + s_c \Delta t)) \\
    &= \frac{1}{2}\left[\widetilde{\mathbf{u}}(t^n,x_{i+\frac{1}{2}}-s_c\Delta t)+\widetilde{\mathbf{u}}(t^n,x_{i+\frac{1}{2}}+s_c\Delta t)\right] \notag\\
    &\quad -\frac{1}{2s_c}\left[\mathbf{f}(\widetilde{\mathbf{u}}(t^n,x_{i+\frac{1}{2}}+s_c\Delta t))-\mathbf{f}(\widetilde{\mathbf{u}}(t^n,x_{i+\frac{1}{2}}-s_c\Delta t))\right].
    \label{eq:LLFIntermediateState}
\end{align} Equation \eqref{eq:LLFIntermediateState} is the well-known (local-)Lax-Friedrichs (LLF) intermediate state evaluated on the states $\widetilde{\mathbf{u}}(t^n,x_{i+\frac{1}{2}}\pm s_c\Delta t)$. In the context of convex limiting, where it is used for its invariant domain-preserving properties, it is known as the so-called `bar state' \cite{guermondSecondOrderInvariantDomain2018, kuzminMonolithicConvexLimiting2020}. Recall, however, that $\widetilde{\mathbf{u}}$ is continuous and does not actually exhibit a Riemann problem.

For the one-dimensional asymmetric velocity model, we obtain \begin{align}
    \widetilde{\mathbf{u}}(t^{n+1}, x_{i+\frac12})
    &= \frac{s_R\widetilde{\mathbf{u}}(t^n,x_{i+\frac12}-s_L\Delta t)-s_L\widetilde{\mathbf{u}}(t^n,x_{i+\frac12}-s_R\Delta t)}{s_R-s_L} \notag\\
    &\quad-\frac{\mathbf{f}(\widetilde{\mathbf{u}}(t^n,x_{i+\frac12}-s_L\Delta t))-\mathbf{f}(\widetilde{\mathbf{u}}(t^n,x_{i+\frac12}-s_R\Delta t))}{s_R-s_L}.
    \label{eq:HLLIntermediateState}
\end{align} which is the HLL intermediate state, with \(s_L\) and \(s_R\) interpreted as the left and right wavespeed estimates, and \(\widetilde{\mathbf{u}}(t^n, x_{i+\frac{1}{2}}
- s_R \Delta
t)\) and \(\widetilde{\mathbf{u}}(t^n, x_{i+\frac{1}{2}} - s_L \Delta t)\) the left and right interface states. We thus recover the well-known connection between discrete kinetic schemes and approximate Riemann solvers \cite[Section 2.4]{bouchut2004}. In the context of evolution operators this might seem a bit surprising, as $\widetilde{\mathbf{u}}$ does not have jumps; the evolution operator can be understood via a surrogate Riemann problem generated from values of the continuous reconstruction at two points far enough apart. With the interpretation that the sum of the equilibria \eqref{eq:1DBEEvoOp} is an intermediate state associated with an approximate Riemann solver, we observe that the higher-order scheme \eqref{eq:generalEvoOp} achieves higher-order using a linear combination of intermediate states from different intermediate times. 

For smooth solutions, a Taylor expansion shows that the LLF- and HLL-type evolution operators approximate the exact pointwise evolution with an error of order $\mathcal{O}(\Delta t^2)$ because they essentially amount to the exact solution of a locally linearized problem. This is consistent with the local truncation error of the first-order backward Euler method. Thus, coupled with Simpson integration for the fluxes and a quadratic reconstruction, see Section \ref{section:AF1DClassic}, this yields a second-order Active Flux scheme. In the next section, we construct an evolution operator using a second-order DIRK method whose pointwise approximation error is $\mathcal{O}(\Delta t^3)$. Combined with quadratic reconstruction and Simpson quadrature, this yields a formally third-order Active Flux method \cite[Theorem 1]{barsukow2021}.

\subsection{Evolution operators for third-order Active Flux}
\label{section:dKAF3}
\begin{table}[h]
	\centering
	\renewcommand{\arraystretch}{1.2}
	\[
	\begin{array}{c|cc}
		\alpha & \alpha & 0 \\
		1 & 1-\alpha & \alpha \\
		\hline
		& 1-\alpha & \alpha
	\end{array}
	\]
	\caption{Butcher tableau of the DIRK2 method. It is a two-stage, second-order DIRK scheme with \(\alpha = 1 - \frac{1}{\sqrt{2}}\). The method is asymptotically preserving (AP) and asymptotically accurate (AA). It is the implicit part of the \mbox{ARS(2, 2, 2)} scheme \cite{ascherImplicitexplicitRungeKuttaMethods1997}. }
	\label{tab:dirk2}
\end{table}
We apply the methodology from Section \ref{section:GeneraldKAF} to a two-stage second-order DIRK method of which the Butcher tableau is given in Table \ref{tab:dirk2}, \begin{align}
        \widetilde{\mathbf{u}}(t^{n+1}, x_{i+\frac{1}{2}}) &= \frac{2 \alpha - 1}{\alpha} \sum_{k = 1}^N \mathbf{M}_k(\widetilde{\mathbf{u}}(t^n, x_{i+\frac{1}{2}} - \lambda_k
        \Delta t)) + \frac{1 -
    \alpha}{\alpha} \sum_{k=1}^N \mathbf{M}_k(\widetilde{\mathbf{u}}(t^{(1)}, x_{i+\frac{1}{2}} - (1 - \alpha) \lambda_k \Delta t)). \label{eq:DIRK2A}
\end{align} In one space dimension, Equation \eqref{eq:DIRK2A} is a linear combination of intermediate states constructed from data at \(t^n\) and \(t^{(1)}\).
The first sum in \eqref{eq:DIRK2A} requires \(N\) evaluations of the reconstruction. For the second sum, the required first-stage states are obtained by evaluating
\begin{align}
    \widetilde{\mathbf{u}}(t^{(1)}, x) = \sum_{j=1}^N \mathbf{M}_j(\widetilde{\mathbf{u}}(t^n, x - \alpha \Delta t \lambda_j))
\end{align} at \(x = x_{i+\frac{1}{2}} - (1 - \alpha) \lambda_k \Delta t\).

All characteristic feet are given by \(x_{i+\frac12} -\bigl((1-\alpha)\lambda_k+\alpha\lambda_j\bigr)\Delta t\). When $j=k$, these coincide with the $N$ nodes from the first sum in Equation \eqref{eq:DIRK2A}.
Therefore, accounting for the overlapping nodes where an interpolation result can be reused, at most \(N^2\) distinct interpolations are required.

By construction, these evolution operators combined with a quadratic reconstruction and Simpson quadrature yield a third-order Active Flux method for smooth solutions.

\begin{figure}[htbp]
	\centering
	\begin{subfigure}{0.49\textwidth}
		\centering
		 \includegraphics[width=\linewidth]{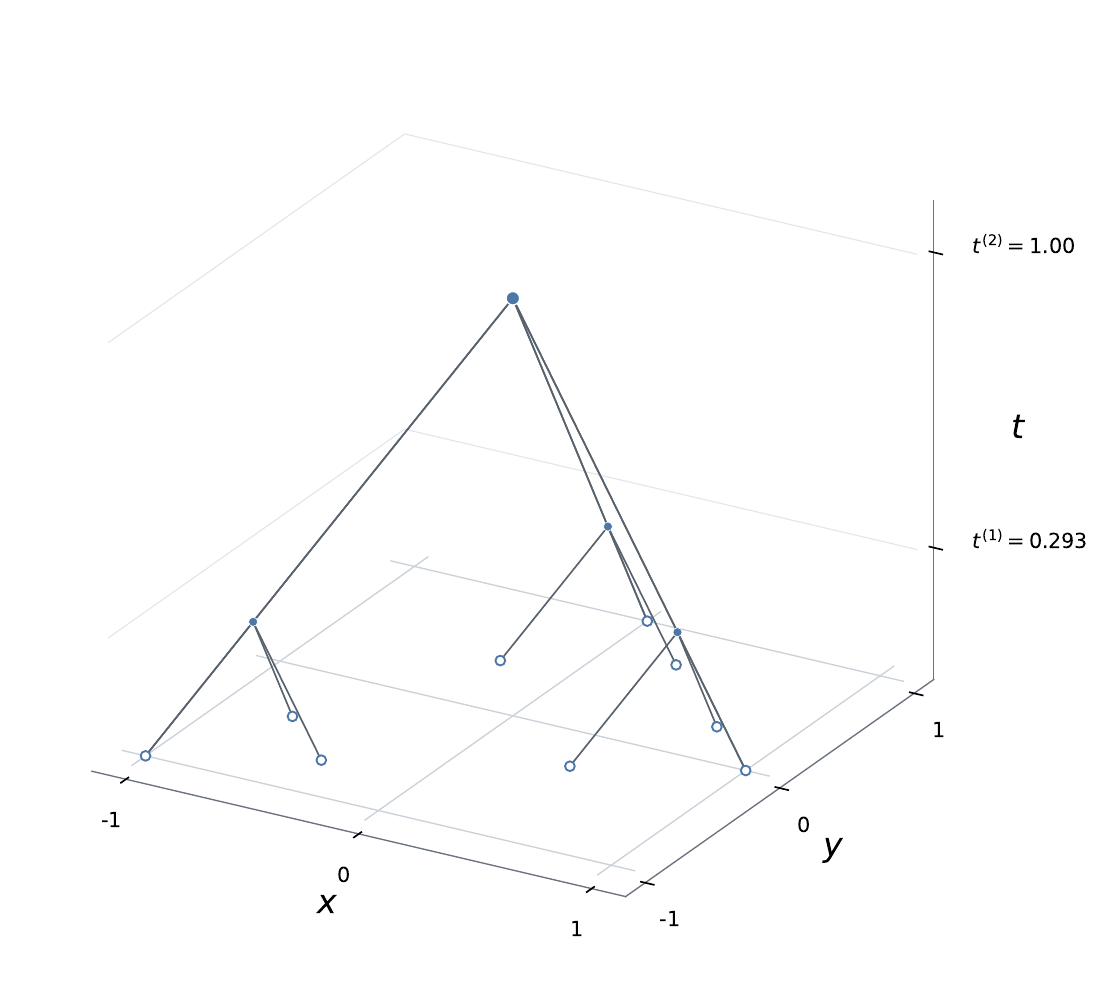}
		\caption{\DRM{} with DIRK2. }
		\label{fig:2DThirdOrderDRM}
	\end{subfigure}
	\begin{subfigure}{0.49\textwidth}
		\centering
		 \includegraphics[width=\linewidth]{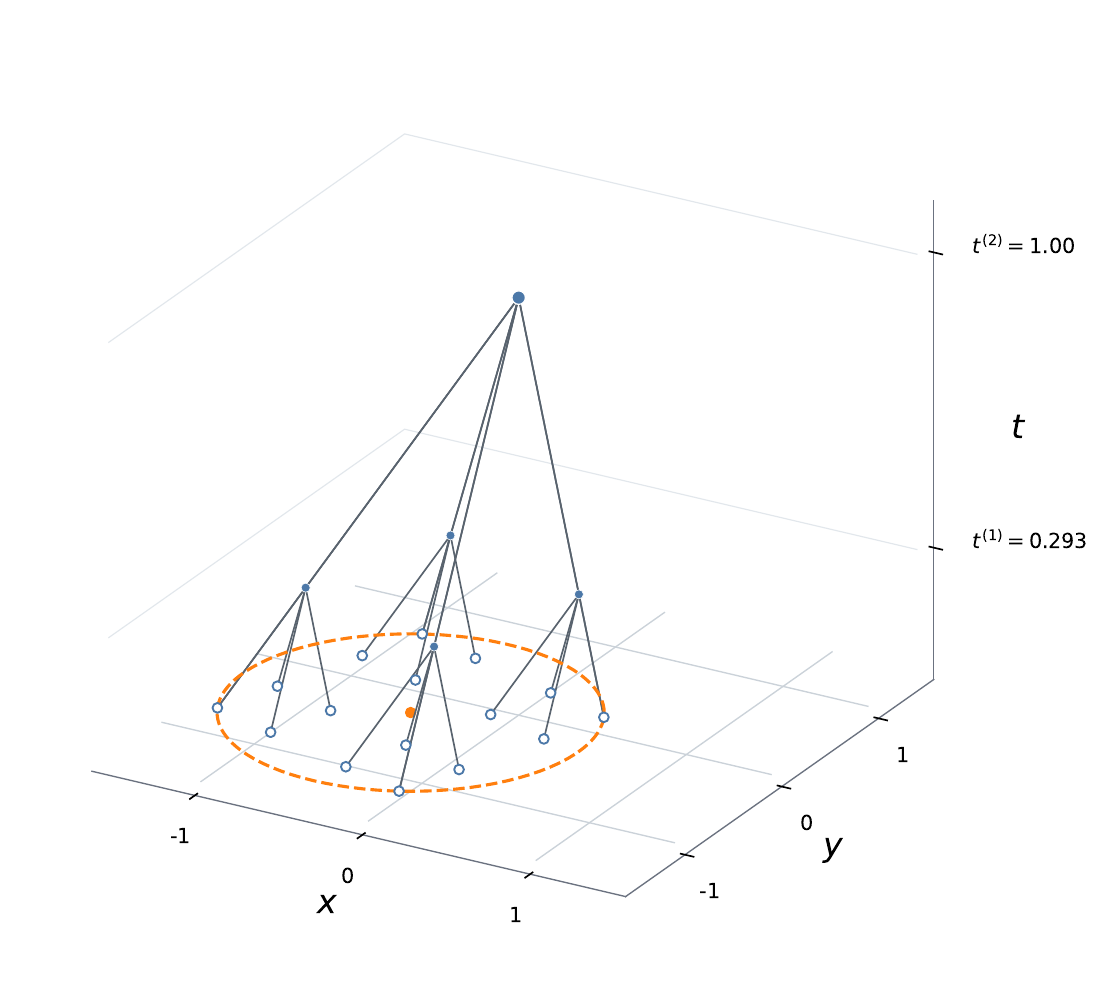}
		\caption{\MachCone{4} model with DIRK2. }
		\label{fig:2DThirdOrderMachCone4}
	\end{subfigure}
	\caption{Visualization of evolution operators based on the \DRM{} and four-velocity Mach cone models in two space dimensions, evaluated at the origin.
    Both use DIRK2 with \(\Delta t=1\). For \DRM{}, \(\lambda=1\). For the four-velocity Mach cone model, we used
    \(\mathbf{a}=\left[0.5,0.25\right]^\top\), \(R=1\), and \(\theta=0\). The orange dashed circle bounds the numerical characteristic footprint at \(t^n\). Its center is
    \(-\mathbf{a}\Delta t\) (orange dot), and its radius is \(R\Delta t\).}
	\label{fig:2DEvoOps}
\end{figure}

We refer to Figure \ref{fig:1DThirdOrderRusanov} for a visualisation of the evolution operator using a symmetric 1D discrete kinetic model.
In Figure \ref{fig:2DEvoOps}, we plot evolution operators using the \DRM{} and four-velocity Mach cone models in two space dimensions. In the DIRK scheme names, the numeral denotes the number of stages; for example, DIRK2 is a two-stage method.

\subsection{Evolution operators for fourth-order Active Flux}
\label{section:dKAF4}
To obtain a fourth-order Active Flux method with cubic reconstruction and fourth-order quadrature, we construct an evolution operator based on a third-order, asymptotically accurate (AA) DIRK method. The classical Runge-Kutta order conditions alone do not ensure that DIRK methods retain their order in the relaxation limit $\varepsilon\to0$. Such behaviour was already observed numerically in \cite{santagati2011}. In \cite{ding2023}, an additional condition was derived to preserve the intended order in this limit, and several new methods were proposed. Methods satisfying this additional condition are termed asymptotically accurate. We refer to these DIRK methods with the initials of the authors (DQS), the number of stages (4), and the name of the scheme in \cite[Appendix]{ding2023} (e.g. DQS4-B5). As outlined below, these schemes are expensive. We therefore derive new AA SDIRK methods of third order; they yield evolution operators that require a smaller number of evaluations of the reconstruction.

\begin{figure}[htbp]
	\centering
	\begin{subfigure}{0.32\textwidth}
		\centering
		 \includegraphics[width=\linewidth]{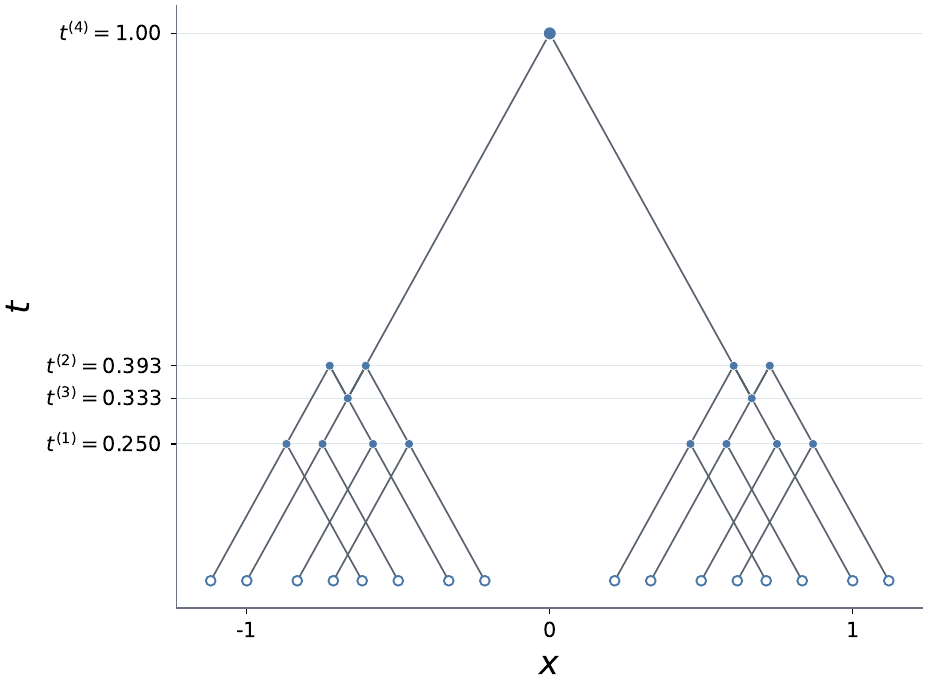}
		\caption{LLF-type with DQS4-B10. }
		\label{fig:1DDQS4-B10}
	\end{subfigure}
	\begin{subfigure}{0.32\textwidth}
		\centering
		 \includegraphics[width=\linewidth]{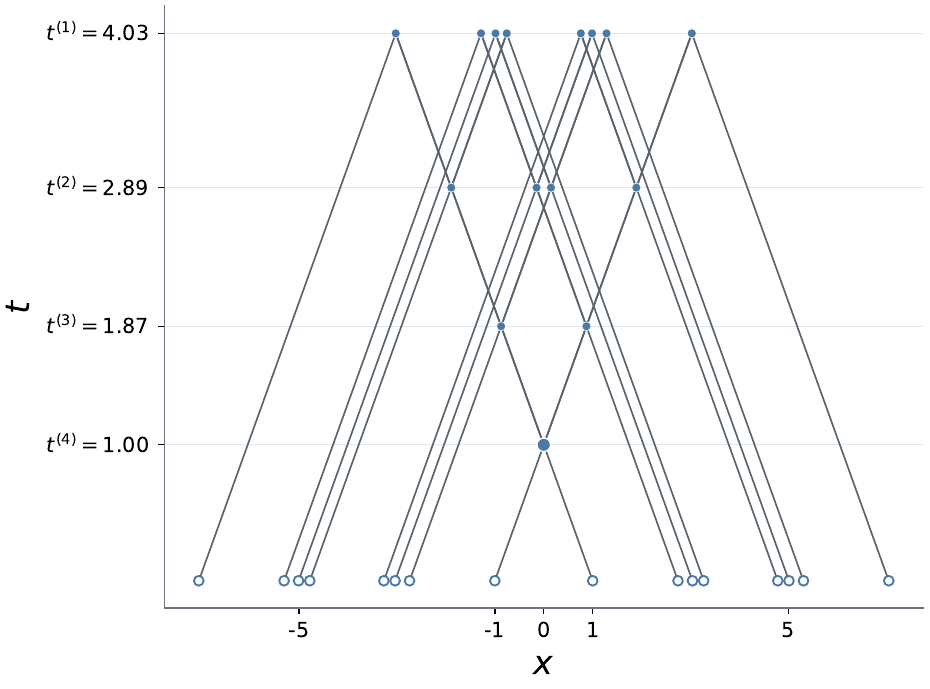}
		\caption{LLF-type with DQS4-B5.}
		\label{fig:1DDQS4-B5}
	\end{subfigure}
    \begin{subfigure}{0.32\textwidth}
		\centering
		 \includegraphics[width=\linewidth]{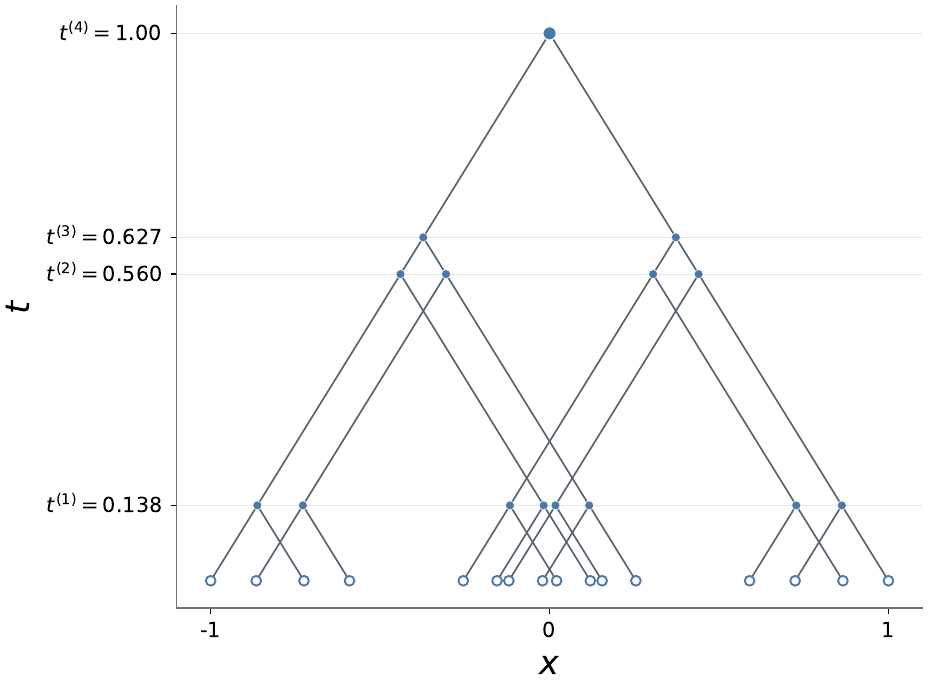}
		\caption{LLF-type with DQS4-B4.}
		\label{fig:1DDQS4}
	\end{subfigure}
        \caption{Visualization of several evolution operators using the LLF-type symmetric velocity model and three four-stage DIRK schemes from \cite{ding2023}. We use \(\Delta t
	= \Delta x = s_c = 1\).  Then, if \(x = 0\) is a cell edge, \(x=-1\) and \(x=1\) are other cell edges. Evolution operators based on DIRK schemes with non-monotonically increasing
	stage times thus have a larger stencil. }
	\label{fig:DingEvoOps}
\end{figure}

In Figure \ref{fig:DingEvoOps}, we show three evolution operators arising from the AA DIRK methods proposed in \cite{ding2023} for the symmetric discrete velocity method in one space dimension. To satisfy the additional order constraint, four stages were required, hence the additional stages in the evolution operator diagram. Consequently, the evolution operators now require \(N^4 = 16\) evaluations of the reconstruction. The stage times \(\mathbf{c}\) of the three methods are given in Table \ref{tab:DQSStageTimes}. We note that the substage times of the DQS4-B10 and DQS4-B5 schemes are not monotonically increasing in time. In such cases, because the evolution operator \eqref{eq:generalEvoOp} traces back characteristics to previous substages, it uses information from the future to update a point value. In addition, due to the recursive nature of the scheme, the characteristic footprint of the method increases. These methods thus require a smaller time step to restrict the characteristics to the cells adjacent to a cell edge. The DQS4-B4 scheme does have monotonically increasing stage times and thus does not have this restriction. 

\begin{table}[htbp]
    \centering
    \renewcommand{\arraystretch}{1.3}
    \begin{tabular}{lcccc}
        \hline
        Scheme & \(c_1\) & \(c_2\) & \(c_3\) & \(c_4\) \\
        \hline
        DQS4-B10 & \(\frac{1}{4}\) & \(\frac{11}{28}\) & \(\frac{1}{3}\) & \(1\) \\
        DQS4-B5 & \(4.02556322\) & \(2.89126308\) & \(1.87161309\) & \(1\) \\
        DQS4-B4 & \(0.13765866\) & \(0.56012865\) & \(0.62730536\) & \(1\) \\
        \hline
    \end{tabular}
    \caption{Stage abscissae \(c_r\), with \(t^{(r)}=t^n+c_r\Delta t\), for the schemes in Tables B10, B5, and B4 of \cite[Appendix]{ding2023}, respectively. Decimal values are rounded to eight decimal places.}
    \label{tab:DQSStageTimes}
\end{table}

We propose alternative DIRK schemes with monotonically increasing stage times that reduce the number of reconstruction evaluations required by the resulting evolution operators.
The parametrized Butcher tableau in Table~\ref{tab:dirk4EquidistantParametric} has an SDIRK structure and is stiffly accurate (SA), so the final stage coincides with the numerical
solution. In addition, we impose equally spaced stage times with $0<h<\frac{1}{3}$ and $\gamma=1-3h>0$, so that $0<c_1<c_2<c_3<c_4=1$. This causes characteristics in the evolution
operator diagram to intersect at the substages, allowing stage values and reconstruction evaluations to be reused. The parametrization leaves four unknowns: $h$, $a_{32}$, $b_2$
and $b_3$.

Next, we impose the four standard Runge-Kutta order conditions \cite{pareschiImplicitExplicitRunge2005}, with $s=4$,
\begin{align}
\sum_{r=1}^{s} b_r = 1, \quad \sum_{r=1}^{s} b_r c_r = \frac{1}{2}, \quad \sum_{r=1}^{s} b_r c_r^2 = \frac{1}{3}, \quad \mathbf{b}^\top A \mathbf{c} = \frac{1}{6},
\end{align} of which the first is automatically satisfied. As a final condition, we impose the additional order condition from \cite{ding2023}, $G_s=1/6$, where $G_1=0$ and \begin{align}
G_r = \sum_{q=1}^{r-1} \tilde{b}_{rq} \left(G_q + \frac{1}{2}(c_r-c_q)c_q^2\right), \quad r=2,\ldots,s,
\end{align} with $\tilde{b}_{rq}$ denoting the Shu-Osher coefficients defined in \eqref{eq:ShuOsherCoefficients}. Using the symbolic Python library SymPy, we eliminate $b_2$ and
$b_3$ using the two moment conditions and then $a_{32}$ using $\mathbf{b}^\top A\mathbf{c}=1/6$, reducing the additional AA condition to
\begin{align}
54h^4+36h^3-20h^2-2h+1=0.
\end{align}
Exactly two roots satisfy $0<h<1/3$ and the nonsingularity conditions, yielding the schemes in Tables~\ref{tab:dirk4Equidistant1} and~\ref{tab:dirk4Equidistant2}. The HLL-type evolution operator in Figure~\ref{fig:1DFourthOrderHLL} uses the second scheme, given in Table~\ref{tab:dirk4Equidistant2}, which we denote by DIRK4 LC. The resulting evolution operator requires only eight evaluations of the reconstruction whereas the evolution using the DQS4-B4 scheme requires sixteen, see Figure \ref{fig:1DDQS4}. The new four-stage, third-order asymptotically accurate DIRK schemes therefore yield evolution operators requiring fewer reconstruction evaluations. In the numerical experiments, we use the scheme in Table~\ref{tab:dirk4Equidistant2} instead of the scheme in Table~\ref{tab:dirk4Equidistant1} because it has smaller Shu-Osher coefficients. 

\begin{table}[htbp]
    \centering
    \begin{subtable}{\linewidth}
        \centering
        \begingroup
        \small
        \setlength{\arraycolsep}{3pt}
        \renewcommand{\arraystretch}{1.3}
        \begin{align*}
            \begin{array}{c|cccc}
                \gamma & \gamma & 0 & 0 & 0 \\
                \gamma+h & h & \gamma & 0 & 0 \\
                \gamma+2h & 2h-a_{32} & a_{32} & \gamma & 0 \\
                1 & 3h-b_2-b_3 & b_2 & b_3 & \gamma \\
                \hline
                & 3h-b_2-b_3 & b_2 & b_3 & \gamma
            \end{array}
        \end{align*}
        \endgroup
        \caption{Parametrized family, with $\gamma=1-3h$.}
        \label{tab:dirk4EquidistantParametric}
    \end{subtable}
    \par\medskip
    \begin{subtable}{\linewidth}
        \centering
        \begingroup
        \small
        \setlength{\arraycolsep}{3pt}
        \renewcommand{\arraystretch}{1.3}
        \begin{align*}
            \begin{array}{c|cccc}
                0.19939686020755047 & 0.19939686020755047 & 0 & 0 & 0 \\
                0.46626457347170032 & 0.26686771326414984 & 0.19939686020755047 & 0 & 0 \\
                0.73313228673585016 & 1.8941592958693528 & -1.3604238693410531 & 0.19939686020755047 & 0 \\
                1.0 & 0.33044192604263245 & 0.41210046418555303 & 0.058060749564264046 & 0.19939686020755047 \\
                \hline
                & 0.33044192604263245 & 0.41210046418555303 & 0.058060749564264046 & 0.19939686020755047
            \end{array}
        \end{align*}
        \endgroup
        \caption{Scheme 1.}
        \label{tab:dirk4Equidistant1}
    \end{subtable}
    \par\medskip
    \begin{subtable}{\linewidth}
        \centering
        \begingroup
        \small
        \setlength{\arraycolsep}{3pt}
        \renewcommand{\arraystretch}{1.3}
        \begin{align*}
            \begin{array}{c|cccc}
                0.12267619352350315 & 0.12267619352350315 & 0 & 0 & 0 \\
                0.4151174623490021 & 0.29244126882549895 & 0.12267619352350315 & 0 & 0 \\
                0.70755873117450105 & 0.29525063588618669 & 0.28963190176481121 & 0.12267619352350315 & 0 \\
                1.0 & 0.26152495737658052 & 0.30937128845415763 & 0.3064275606457587 & 0.12267619352350315 \\
                \hline
                & 0.26152495737658052 & 0.30937128845415763 & 0.3064275606457587 & 0.12267619352350315
            \end{array}
        \end{align*}
        \endgroup
        \caption{Scheme 2 (DIRK4 LC).}
        \label{tab:dirk4Equidistant2}
    \end{subtable}
    \caption{Butcher tableaux of the stiffly accurate four-stage SDIRK family with equally spaced stage times and its two third-order asymptotically accurate solutions.
    The numerical tableaux retain all digits reported in the symbolic derivation.}
    \label{tab:dirk4Equidistant}
\end{table}

\begin{remark}
    The evolution operators for fourth-order Active Flux derived here rely on the additional AA order condition established in \cite{ding2023}. Extending this construction to higher-order Active Flux methods requires generalising that analysis to higher-order DIRK schemes. Such an extension is beyond the scope of the present manuscript.
\end{remark}

\section{A numerical linear stability analysis}
\label{section:stabilityAnalysis}
We perform a linear stability analysis of the Active Flux schemes as described in Section \ref{section:AF} endowed with the evolution operators from Section \ref{section:dKAF}. In Section \ref{section:stabilityGeneral}, we discuss the general procedure. Then, in Section \ref{section:stability1D}, we perform a linear stability analysis of the third and fourth-order Active Flux schemes for the linear advection equation in one space dimension. In Section \ref{section:stability2D}, we perform a linear stability analysis for the schemes in two space dimensions for the linear advection equation, linear acoustics equations and the linearized Euler equations. 

\subsection{Analysis framework}
\label{section:stabilityGeneral}
For linear hyperbolic equations and in the absence of limiting, the Active Flux method is linear. Then, on an equidistant periodic grid in one space dimension, consider a continuous Fourier
mode \(\hat{\mathbf{u}} \exp \left( \mathrm{i} \mathcal{K} x \right)\) with \(\hat{\mathbf{u}} \in \mathbb{C}^m\), \(\mathcal{K} \in \mathbb{R}\) as data at time \(t^n\). Because
the method is linear, inserting the Fourier mode for the point values yields \begin{align}
    \mathbf{u}_{i+\frac{1}{2}}^n
    &= \hat{\mathbf{u}}\exp\left(\mathrm{i}\mathcal{K}\frac{\Delta x}{2}\right)\exp\left(\mathrm{i}\mathcal{K}i\Delta x\right)
    =: \hat{\mathbf{u}}_{\mathrm{p}}\exp\left(\mathrm{i}\mathcal{K}i\Delta x\right), \\
    \mathbf{u}_{i+\frac{3}{2}}^n &= \hat{\mathbf{u}}_{\mathrm{p}}\exp\left(\mathrm{i}\mathcal{K}\Delta x\right)\exp\left(\mathrm{i}\mathcal{K}i\Delta x\right), \\
    \mathbf{u}_{i-\frac{1}{2}}^n &= \hat{\mathbf{u}}_{\mathrm{p}}\exp\left(-\mathrm{i}\mathcal{K}\Delta x\right)\exp\left(\mathrm{i}\mathcal{K}i\Delta x\right).
\end{align} Every shift by one grid cell thus appears as an algebraic factor \(\exp\left(\pm\mathrm{i}\mathcal{K}\Delta x\right)\), with the sign determined by the shift direction. The same is true for the average values and in two space dimensions. Thus, the schemes can be written as a linear combination of just the point value and moments associated with one cell \cite{abgrall2023}. Therefore, in general, all AF methods discussed here can be written as \begin{align}
    \mathbf{U}^{n+1} &= \mathcal{A} \mathbf{U}^n, &
    \mathbf{U}^n &= \left(\hat{u}_1^n,\ldots,\hat{u}_{m n_{\mathrm{dof}}}^n\right)^\top,
\end{align} with the amplification matrix \(\mathcal{A} \in \mathbb{C}^{m n_{\mathrm{dof}}\times m n_{\mathrm{dof}}} \) where \(\mathbf{U}^n\) collects the Fourier amplitudes of all variables and degrees of freedom, and \(n_{\mathrm{dof}}\) is the number of degrees of freedom per variable and cell. For example, in one space dimension, the fourth-order Active Flux method from Section \ref{section:AF1DFourthOrder} has three degrees of freedom: point values, average values and one higher-order moment. In two space dimensions, the third-order AF method from Section \ref{section:AF2D} has four degrees of freedom: corner point values, point values at the center of a horizontal face, point values at the center of a vertical face, and average values. In the following sections, we compute the amplification matrices numerically. We excite each variable and degree of freedom separately with a unit-amplitude Fourier mode and perform one time step. In one space dimension, we obtain column \(\ell\) of the amplification matrix from
\begin{align}
    u_{i,r}^{n,(\ell)} &= \delta_{r\ell}\exp\left(\mathrm{i}\mathcal{K}i\Delta x\right), \\
    \hat{u}_r^{n+1,(\ell)} &= \frac{1}{N_x}\sum_{i=1}^{N_x}u_{i,r}^{n+1,(\ell)}\exp\left(-\mathrm{i}\mathcal{K}i\Delta x\right), \\
    \mathcal{A}_{r\ell} &= \hat{u}_r^{n+1,(\ell)}, \qquad r,\ell=1,\ldots,m n_{\mathrm{dof}}.
\end{align}
Here, \(r\) indexes the variable and degree of freedom, \(\ell\) indexes the excited component, and \(\delta_{r\ell}\) is the Kronecker delta.
The quantity \(u_{i,r}^{n+1,(\ell)}\) is the updated value of component \(r\) in cell \(i\) for this excitation, and \(N_x\) is the number of cells.
The same construction applies in two space dimensions on square grids \(\Delta x = \Delta y\). Then, the eigenvalues of the amplification matrix \(\mathcal{A}\) are computed and their moduli are compared against \(1+\tau\), where \(\tau=10^{-10}\) is a numerical tolerance. If any modulus exceeds this threshold, we mark the Fourier mode as unstable. For simplicity, we do not check whether eigenvalues on the unit circle have matching algebraic and geometric multiplicities as in \cite{chudzikCartesianGridActive2021}. We repeat this process for all Fourier modes the grid can represent. In one space dimension, these have wavenumbers
\begin{align}
    \mathcal{K}_k &= \frac{2\pi k}{N_x\Delta x}, \qquad k=-\frac{N_x}{2},\ldots,\frac{N_x}{2}-1,
\end{align}
for even \(N_x\). As soon as the method is unstable for one Fourier mode, we report the method as unstable. In the following sections, we perform this analysis for several equations, and vary the parameters that influence \(\mathcal{A}\). Such parameters include the directional advective and acoustic CFL numbers, \begin{align}
    \mathrm{CFL}_x &= \frac{a_x\Delta t}{\Delta x}, &
    \mathrm{CFL}_y &= \frac{a_y\Delta t}{\Delta y}, &
    \mathrm{CFL}_{\mathrm{ac}} &= \frac{c\Delta t}{\Delta x}. \label{eq:CFLDefinitions}
\end{align}
Here, \((a_x,a_y)\) is the advective velocity and \(c\) is the sound speed. For the linearized Euler equations, the advective velocity is the background fluid velocity, with $a_x=v_{x,0}$ and $a_y=v_{y,0}$. The acoustic CFL number uses \(\Delta x\) as the reference grid spacing, as in the stability plots. In addition to the three physical CFL numbers above we define the kinetic CFL \begin{align}
    \mathrm{CFL}_k = \max_k\max \left( \frac{|\lambda_{k,x}| \Delta t}{\Delta x}, \frac{|\lambda_{k,y}| \Delta t}{\Delta y} \right), \label{eq:kineticFL}
\end{align} which describes the characteristic `footprint' of the method. In one space dimension, the monotonically increasing DIRK stage times ensure that, for a kinetic CFL number $\mathrm{CFL}_k<1$ all recursively traced characteristics remain within the two cells adjacent to the target interface. Similarly in 2D, a $\mathrm{CFL}_k<0.5$ ensure that the evolution operator applied to an edge midpoint fall within the neighbouring cells of the edge.

All stability results are obtained without the limiting discussed in Section \ref{section:limiting}. 

\begin{remark}
    The construction of the amplification matrices above requires performing one time step for each Fourier mode, variable and degree of freedom. This approach becomes computationally prohibitive for fine grids and large parameter search spaces. ChatGPT 6.1 Sol pointed us to a significantly more efficient approach to assemble the amplification matrices. For a linear, translation-invariant update on a uniform periodic grid, they can be obtained from discrete impulse responses. For each variable and degree of freedom, we initialize the grid with a unit discrete impulse at one location, set all other data to zero, and perform a time step. The discrete Fourier transform of the numerical solution then provides the corresponding column in the amplification matrix for all Fourier modes simultaneously. Repeating this procedure for all variables and degrees of freedom therefore assembles all amplification matrices without evolving each Fourier mode separately. This speedup thus requires only \(m n_{\mathrm{dof}}\) time-step evaluations to assemble the amplification matrices for all Fourier modes, instead of \(m n_{\mathrm{dof}} N_x N_y\) separate Fourier-mode evolutions. 
\end{remark}

\subsection{One-dimensional linear stability analysis}
\label{section:stability1D}
We perform the linear stability analysis described in the previous section for the linear advection equation \(f(u) = a_x u\) with unit velocity \(a_x = 1\). The results are
obtained on a periodic domain \( \left[0, 1\right]\), discretized using \(N_x = 128\) equidistant cells. Recall that in the one-dimensional case we consider only two discrete kinetic models. Due to the choice of wave speeds, both reduce to the exact evolution operator for linear advection. We illustrate this using the LLF-type symmetric velocity model by writing out the
backward-Euler-based evolution operator from Equation \eqref{eq:LLFIntermediateState} with the wave speed \(s_c=a_x=1\) \begin{align}
        \widetilde{u}(t^{n+1}, x_{i+\frac{1}{2}}) &= \frac{1}{2} \left[ \widetilde{u}(t^n, x_{i+\frac{1}{2}} - \Delta t) + f(\widetilde{u}(t^n, x_{i+\frac{1}{2}} - \Delta t))
    \right] + \frac{1}{2} \left[ \widetilde{u}(t^n, x_{i+\frac{1}{2}} + \Delta t) - f(\widetilde{u}(t^n, x_{i+\frac{1}{2}} + \Delta t)) \right] \\
    &= \widetilde{u}(t^n, x_{i+\frac{1}{2}} - \Delta t).
\end{align} The contribution associated with the characteristic $\lambda_2=-1$, whose departure point lies to the right, therefore vanishes. This cancellation occurs at every node
of the recursive construction such that the resulting evolution operator reduces to the exact characteristic tracing. The same reasoning applies to the evolution operators based on
the HLL-type asymmetric velocity model where \(s_R=1\) and \(s_L=0\).

\begin{figure}[htbp]
	\centering
	\begin{subfigure}{0.32\textwidth}
		\centering
		 \includegraphics[width=\linewidth]{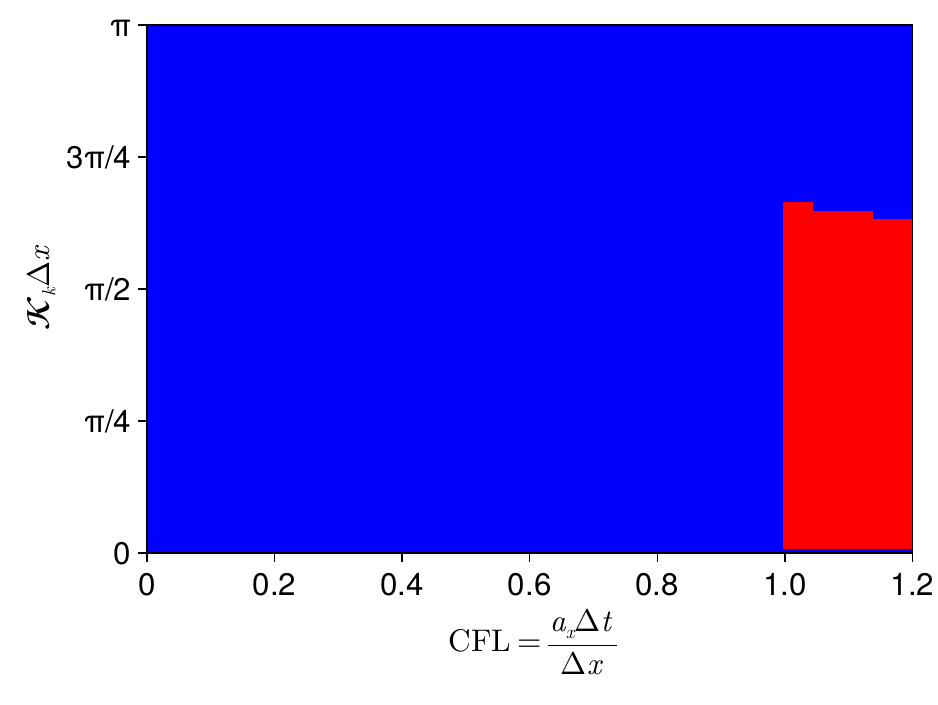}
		\caption{Third-order AF. }
		\label{fig:stability1DThirdOrder}
	\end{subfigure}
	\begin{subfigure}{0.32\textwidth}
		\centering
		 \includegraphics[width=\linewidth]{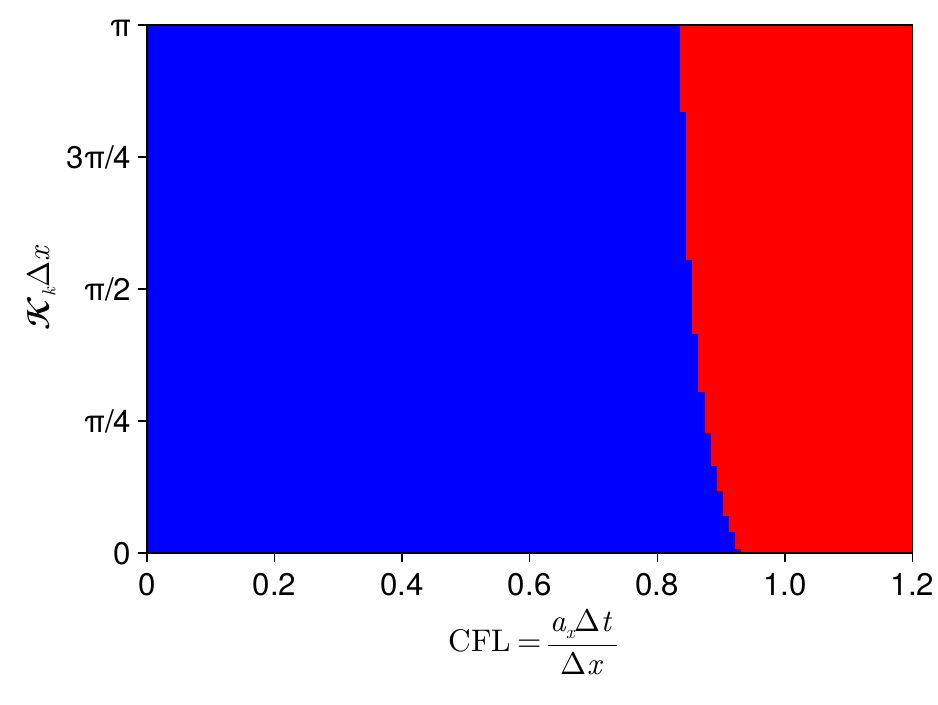}
		\caption{Fourth-order AF. }
		\label{fig:stability1DFourthOrder}
	\end{subfigure}
	\caption{Stability domains of the third and fourth-order Active Flux methods in one space dimension. Stable modes are marked in blue, unstable modes are marked in red. The results hold for the evolution operators based on both the LLF-type symmetric and HLL-type asymmetric discrete kinetic models, because both reduce to the exact evolution operator.}
	\label{fig:stability1D}
\end{figure}

We vary the advective \(\mathrm{CFL} = a_x \Delta t/ \Delta x\) and plot the results of the linear stability analysis in Figure \ref{fig:stability1D}. Due to symmetry, positive and negative wavenumbers have identical amplification-factor magnitudes. Therefore, only nonnegative wavenumbers are plotted. The third-order scheme is stable up to \(\mathrm{CFL} = 1\), as is also mentioned in \cite{eymann2011}. The fourth-order scheme is stable up to \(\mathrm{CFL}\approx 0.84\), instabilities occur for high frequency Fourier modes. For comparison, Abgrall and Barsukow report a maximal CFL number of 0.88 for a fourth-order Active Flux method with a different quadrature approximation of the volume integral \cite[Table 1]{abgrall22proceeding}. 

\subsection{Two-dimensional linear stability analysis}
\label{section:stability2D}
We proceed with a linear stability analysis in two space dimensions for the linear scalar advection equation, the linear acoustics equations, and the linearized Euler equations. We observe significant differences that justify studying all three problems. All results are obtained on a square periodic domain \(\left[0, 1\right]^2\) that is discretized using \(N_x = N_y = 20\) cells in each direction. 

\subsubsection{Scalar advection equation}
\label{section:stability2DScalarAdvection}
\begin{figure}[htbp]
	\centering
	\begin{subfigure}{0.49\textwidth}
		\centering
		 \includegraphics[width=\linewidth]{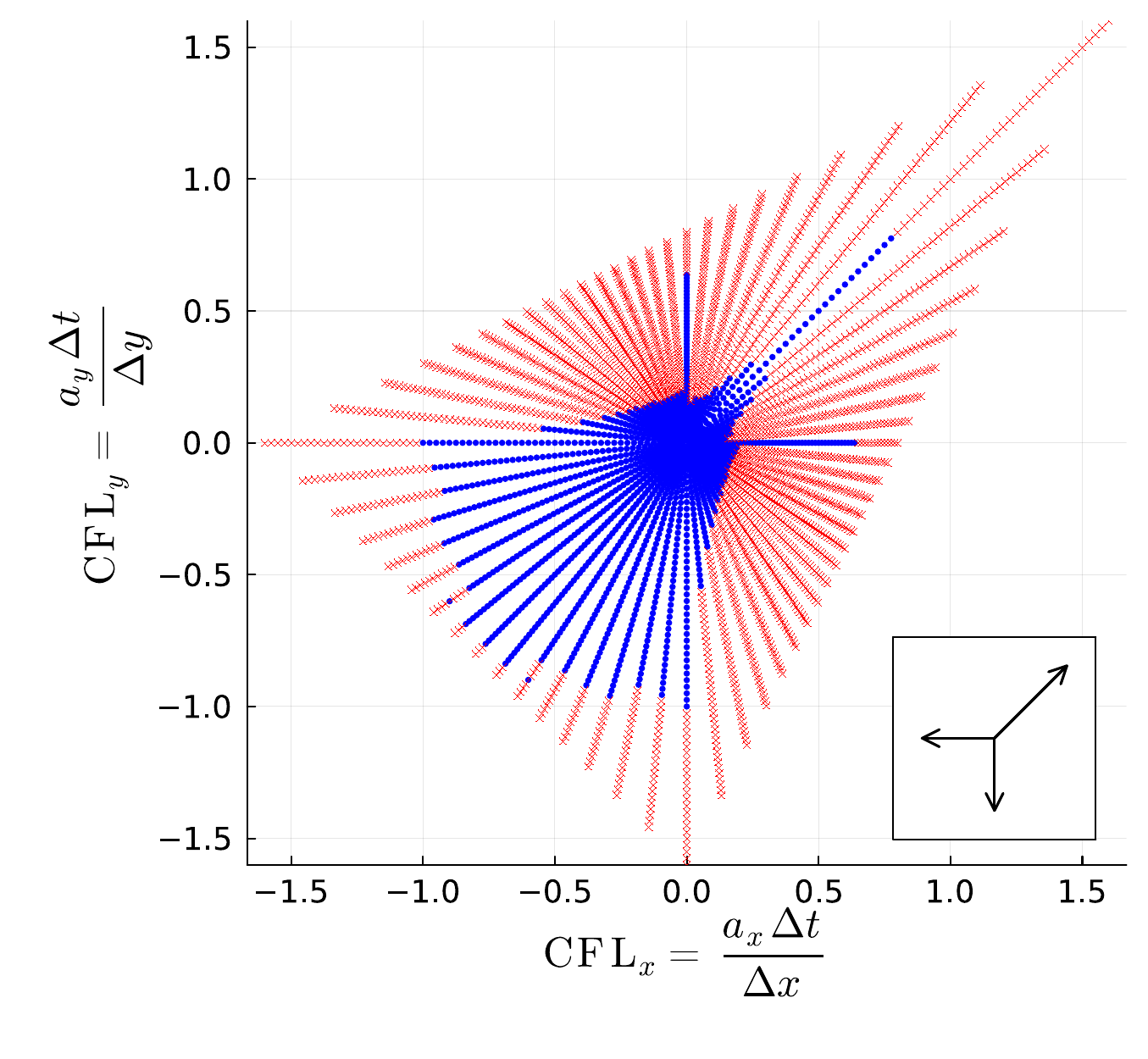}
		\caption{\DRM{}. }
		\label{fig:stability2DDRM}
	\end{subfigure}
	\begin{subfigure}{0.49\textwidth}
		\centering
		 \includegraphics[width=\linewidth]{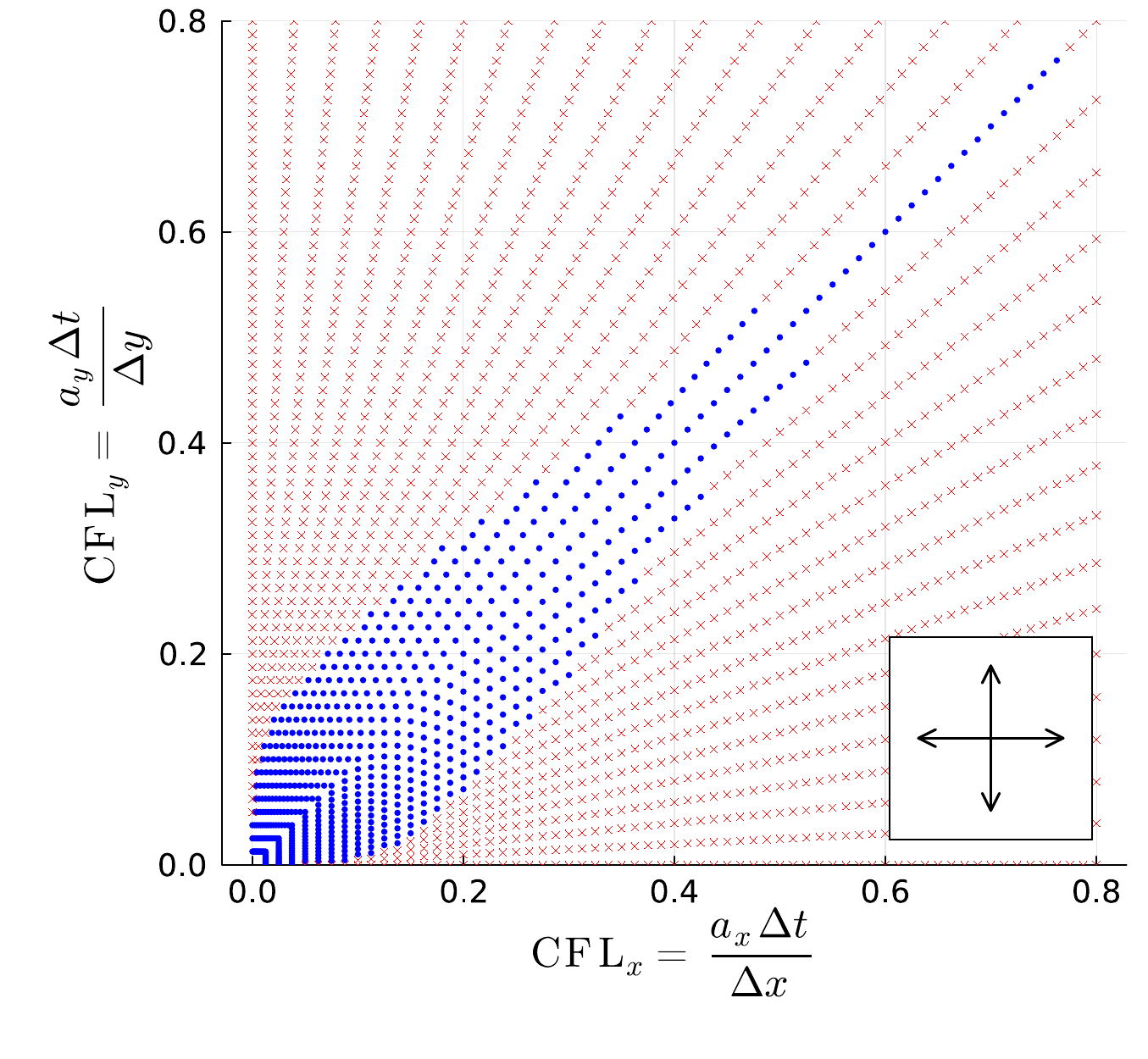}
		\caption{\OVM{}. }
		\label{fig:stability2DOVM}
	\end{subfigure}
	\begin{subfigure}{0.49\textwidth}
		\centering
		 \includegraphics[width=\linewidth]{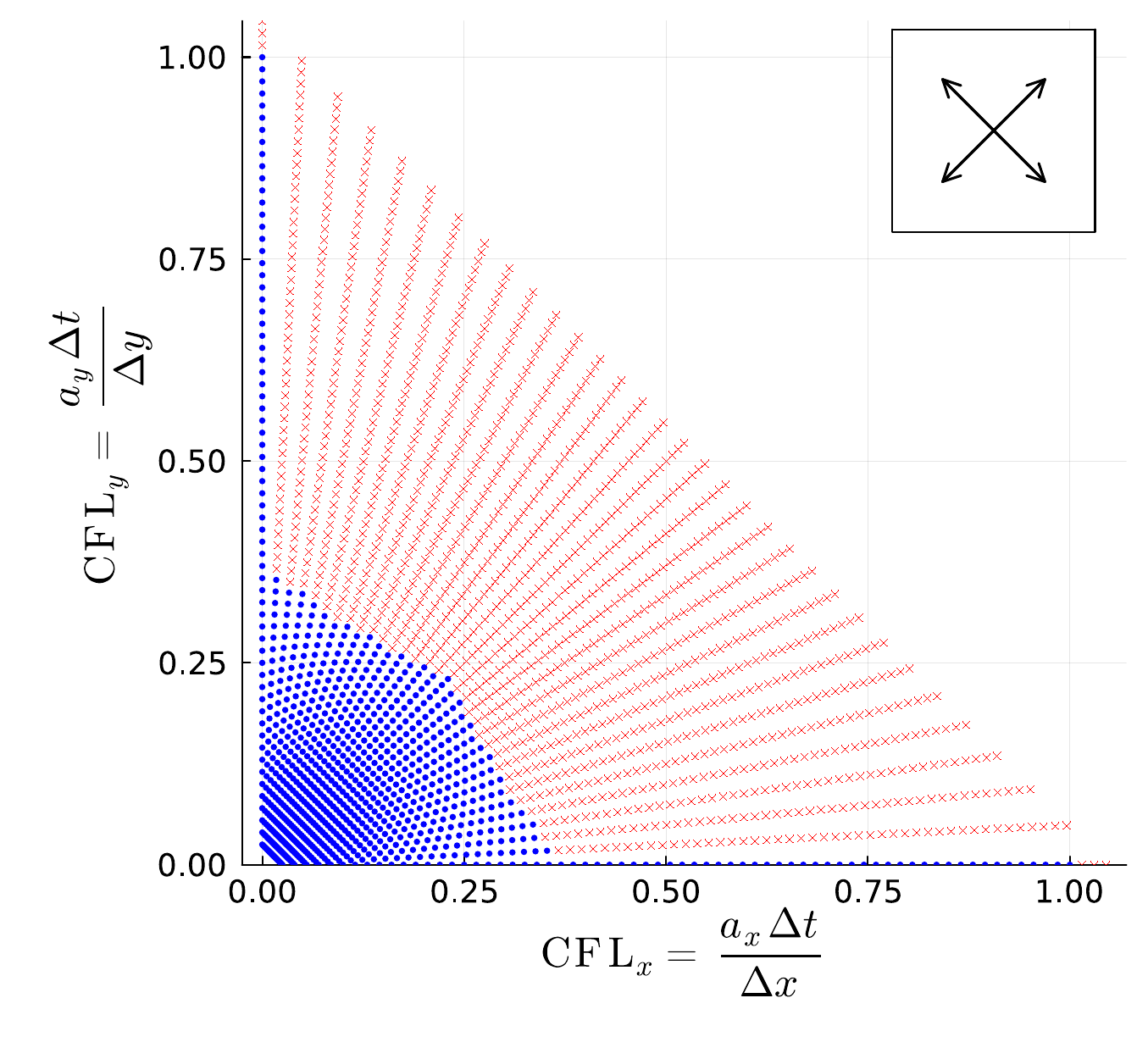}
		\caption{\ROVM{}. }
		\label{fig:stability2DROVM}
	\end{subfigure}
	\begin{subfigure}{0.49\textwidth}
		\centering
		 \includegraphics[width=\linewidth]{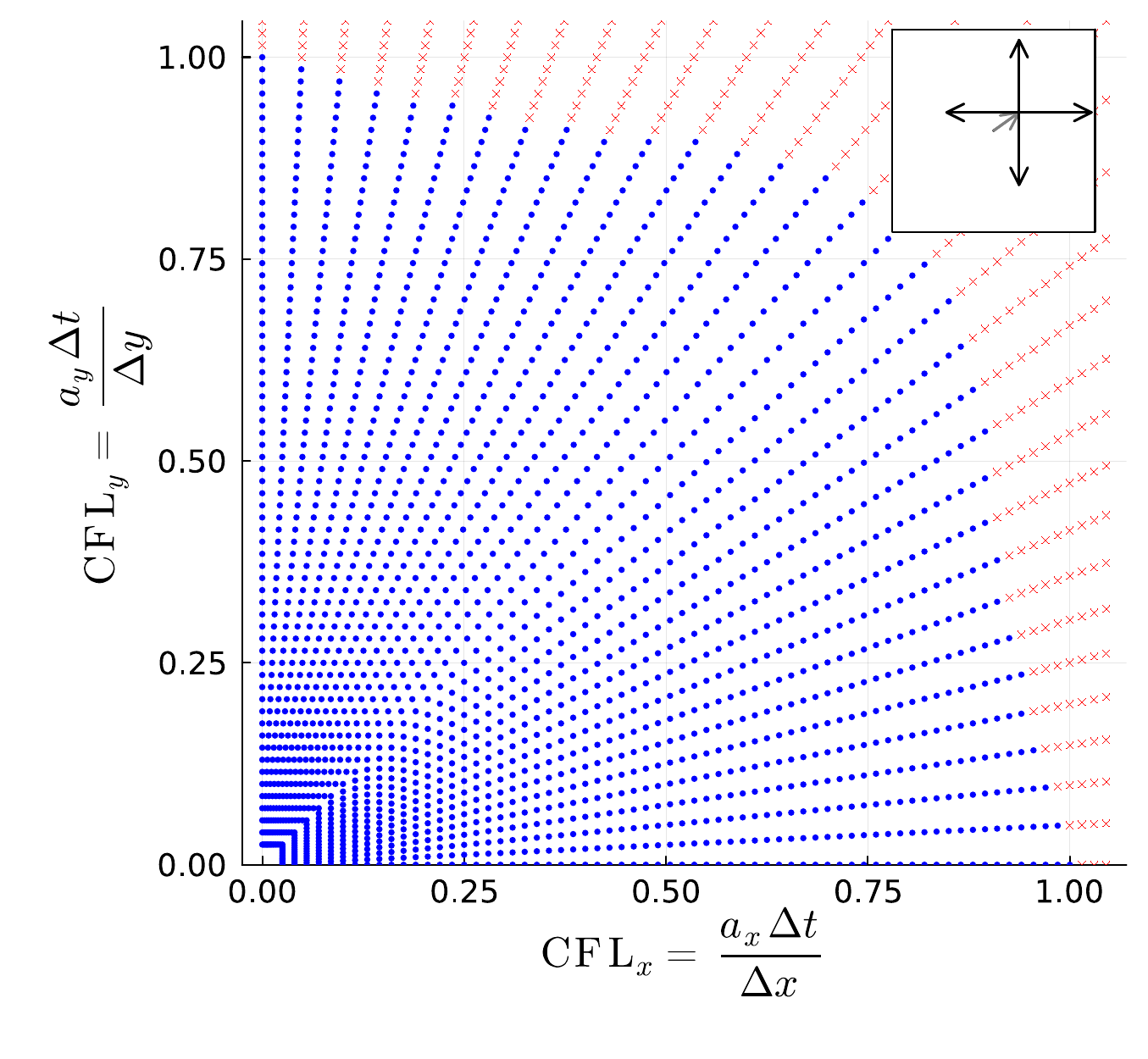}
		\caption{Mach cone models.}
		\label{fig:stability2DMachCones}
	\end{subfigure}
	\caption{Stability domains for the linear advection equation of third-order AF methods using evolution operators based on several two-dimensional discrete velocity methods. All evolution operators use the same DIRK2 method. Stable points are marked with blue dots, unstable points are marked with red crosses. Due to symmetry of the velocity choices in the \OVM{} and \ROVM{}, only the first quadrant is shown. To facilitate the interpretation of the plots, we include diagrams of the discrete velocities underlying each evolution operator.}
	\label{fig:stability2D}
\end{figure}

We first perform the linear stability analysis for the linear scalar advection equation, \(f_x(u) = a_x u\) and \(f_y(u) = a_y u\). We vary the advective CFL numbers in the \(x\) and \(y\) direction \eqref{eq:CFLDefinitions} and mark a combination unstable if there is at least one Fourier mode that is unstable. The results are plotted in Figure \ref{fig:stability2D} for the third-order Active Flux method with evolution operators based on several two-dimensional discrete velocity methods. Recall that all evolution operators considered here used the same DIRK2 method but differ in their underlying discrete velocity model. 

For the diagonal relaxation method (\DRM) in Figure \ref{fig:stability2DDRM}, we observe strong dependence of the stability of the method on the advection direction. The method is most stable in the third quadrant, where the velocities \(\mathbf{\bm{\lambda}}_1 = (-\lambda, 0)^\top\) and \(\mathbf{\bm{\lambda}}_2 = (0, -\lambda)^\top\) are close. In addition, the stability along the positive axes and the diagonal direction are large. In Figures \ref{fig:stability2DOVM} and \ref{fig:stability2DROVM} the stability domains of the \OVM{} and \ROVM{} are plotted. Both models use four velocities equally spaced around a circle. Due to the symmetry of the velocities, we only show the first quadrant. For the \OVM{}, we observe that the stability region is peaked in the diagonal direction. Along the axes, which are also the velocity directions, the method quickly becomes unstable. In contrast, the \ROVM{}, which uses velocities in the diagonal directions, yields good stability along the axes, and improved stability along directions in between.

The \DRM{} method suggests that alignment of the discrete velocities with the transport directions improves stability, whereas the \OVM{} shows poor stability along its velocity directions. Similarly, the results for the \OVM{} suggest that equal spacing of the velocities does not ensure uniform stability in all directions. We conclude that the stability of the resulting Active Flux method depends strongly on the angular distribution of the discrete velocities.

In the Mach cone models, velocities are chosen evenly spaced on a circle centered at \(\mathbf{a}\) with radius \(R\). The center is chosen as the local velocity, which in the case
of the linear advection equations is \(a_x, a_y\) everywhere. The radius is meant to mimic isotropic information propagation such as sound waves. The linear advection equations do not carry this mode of transport, and therefore the radius is set to zero. In this case, the characteristics for all Mach cone models collapse to
the central velocity \(\mathbf{a} = \left[a_x, a_y\right]^\top\). As in the one-dimensional case, the recursive construction of the evolution operator reduces to the exact
evolution for the linear advection equation. As a result, the stability region for the Mach cone models in Figure \ref{fig:stability2DMachCones} coincides with the stability of
the exact evolution operator studied in \cite{chudzikCartesianGridActive2021}. We summarize the results of the stability analysis in Table \ref{tab:stability2D}, which shows
the last stable sampled CFL in all directions for all methods.

\begin{table}[htbp]
    \centering
    \begin{tabular}{lcc}
        \hline
        Method & Physical CFL & Kinetic CFL \\
        \hline
        \DRM{} & 
        0.141
        & 0.275 \\
        Mach cone models & 0.79 & 0.79 \\
        \OVM{} & 0.0375 & 0.075 \\
        \ROVM{} & 0.23 & 0.37 \\
        \hline
    \end{tabular}
    \caption{Last stable sampled CFL limits over all sampled advection directions, before the first instability.
    The physical CFL is $\max(|\mathrm{CFL}_x|,|\mathrm{CFL}_y|)$; its reported limit is the minimum of the directional limits. }
    \label{tab:stability2D}
\end{table}

\subsubsection{Linear acoustics equation}
\label{section:stability2DLinearAcoustics}
We repeat the stability analysis for the linear acoustics equations in the symmetric form
\begin{align}
    \mathbf{u} &= \begin{pmatrix}v_x\\v_y\\\widetilde{p}\end{pmatrix}, &
    \mathbf{f}_x(\mathbf{u}) &= \begin{pmatrix}
        0 & 0 & c \\
        0 & 0 & 0 \\
        c & 0 & 0
    \end{pmatrix}\mathbf{u}, &
    \mathbf{f}_y(\mathbf{u}) &= \begin{pmatrix}
        0 & 0 & 0 \\
        0 & 0 & c \\
        0 & c & 0
    \end{pmatrix}\mathbf{u}.
\end{align}
Here, \(v_x,v_y\) are the velocity perturbations, \(c\) is the constant sound speed, and \(\widetilde{p}=p'/(\rho_0 c)\) is the scaled pressure perturbation, with \(p'\) the
pressure perturbation and \(\rho_0\) the constant background density. For linear acoustics, all Mach cone models have a zero center velocity \(\mathbf{a} = [0, 0]^\top\). The central population of the central Mach cone models is set to zero. The central Mach cone models are thus equivalent to the Mach cone models without a central population. The central Mach cone models have a four-velocity models coincide with \OVM{} or \ROVM{}: \MachCone{4}, \CMachCone{4} recover \OVM{}, while \MachConeR{4} and \CMachConeR{4} recover \ROVM{}. In each case, the velocity magnitude is \(2 c\), as required by the stability condition \eqref{eq:Bouchut}. The approximate Mach cones generated by the discrete velocity models thus have twice the radius of the exact evolution operator for the linear acoustics equations \cite{barsukow2019}.

\begin{figure}[htbp]
	\centering
	\includegraphics[width=0.8\linewidth]{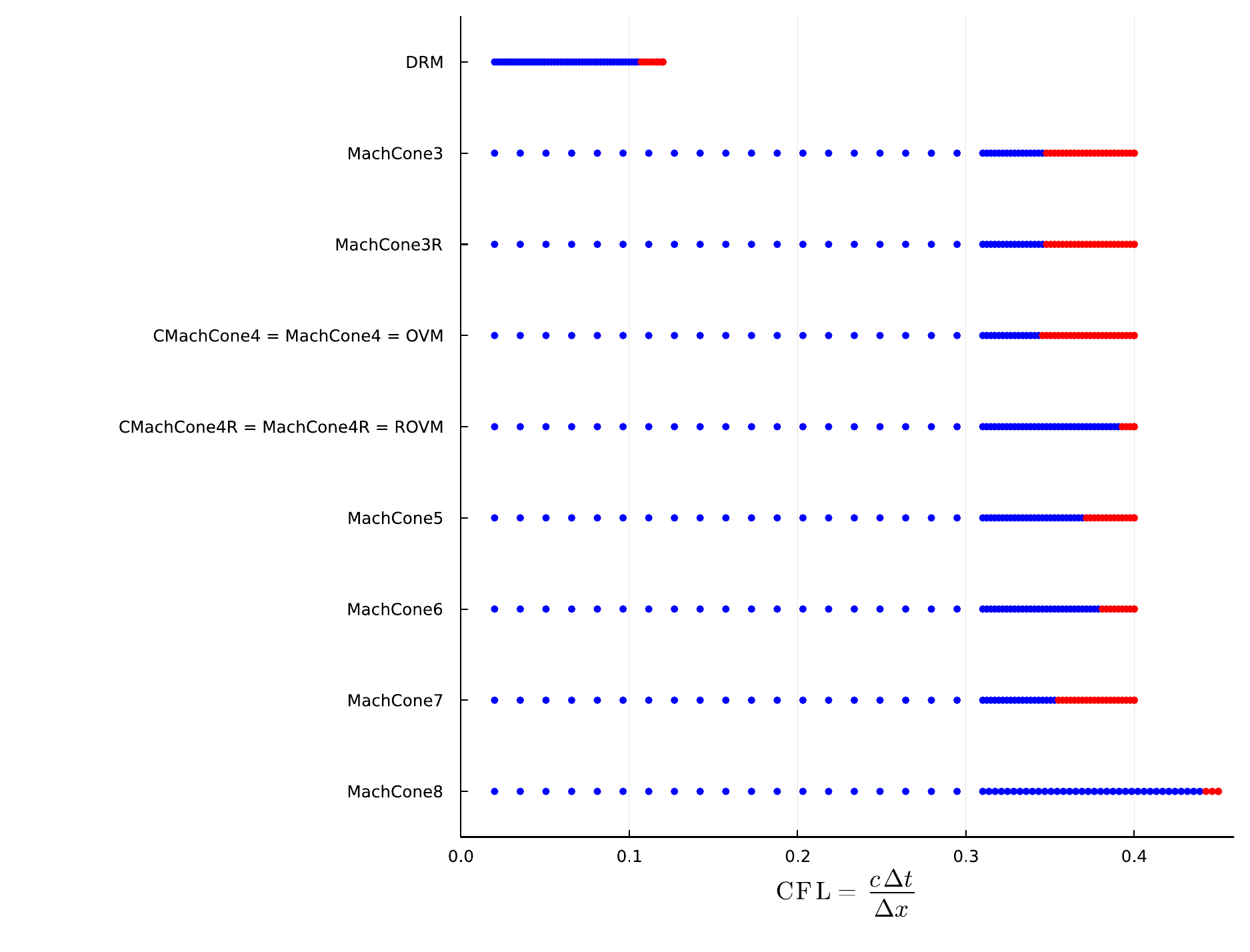}
	\caption{Stability domains for the linear acoustics equations of third-order AF methods using evolution operators based on several two-dimensional discrete velocity methods. Stable points are marked in blue, unstable modes are marked in red. We use a finer CFL spacing near the stability boundary to obtain a better estimate of the largest stable CFL number. }
	\label{fig:stability2DAcoustics}
\end{figure}

We vary the acoustic CFL \eqref{eq:CFLDefinitions} to determine the stability domain of the methods. The results are plotted in Figure \ref{fig:stability2DAcoustics} and the maximal acoustic CFL is given in Table \ref{tab:stabilityAcoustics}. The diagonal relaxation method obtains the smallest stability domain, with an acoustic CFL of \( \leq 0.105\), which is slightly smaller than its advective CFL \(\leq 0.14\) where stability is required for every sampled transport direction. To illustrate the dependence of the stability domain on the number of velocities in the discrete Mach cone, we provide the stability results for the Mach cone models up to eight velocities. The best results are obtained with the eight-velocity Mach cone model and the ROVM method which obtain maximal stable CFL numbers of \(0.43\) and \(0.39\), respectively. Clearly, increasing the number of velocities does not necessarily increase the stability region of the method. For comparison, we note that the `EG2' approximate evolution operator for acoustics is stable up to CFL \(0.279\) \cite{chudzik2024}. More recent and improved evolution operators of the same type are stable up to CFL \(0.44\) \cite{helzelFullyDiscreteActive2026}. 

\begin{table}[htbp]
    \centering
    \begin{tabular}{lcc}
        \hline
        Method & Physical CFL & Kinetic CFL \\
        \hline
        \DRM{} & 0.10526316 & 0.31578947 \\
        \MachCone{3} & 0.34552632 & 0.69105263 \\
        \MachConeR{3} & 0.34552632 & 0.69105263 \\
        \OVM{} & 0.34315789 & 0.68631579 \\
        \ROVM{} & 0.39052632 & 0.55228761 \\
        \MachCone{5} & 0.36921053 & 0.73842105 \\
        \MachCone{6} & 0.37868421 & 0.75736842 \\
        \MachCone{7} & 0.35263158 & 0.70526316 \\
        \MachCone{8} & 0.43894737 & 0.87789474 \\
        \hline
    \end{tabular}
    \caption{Last stable sampled CFL values for linear acoustics, before the first instability.}
    \label{tab:stabilityAcoustics}
\end{table}

\subsubsection{Linearized Euler equation}
\label{section:stability2DLinearizedEuler}
\begin{figure}[htbp]
    \centering
    \begin{subfigure}{0.49\textwidth}
        \centering
        \includegraphics[width=\linewidth]{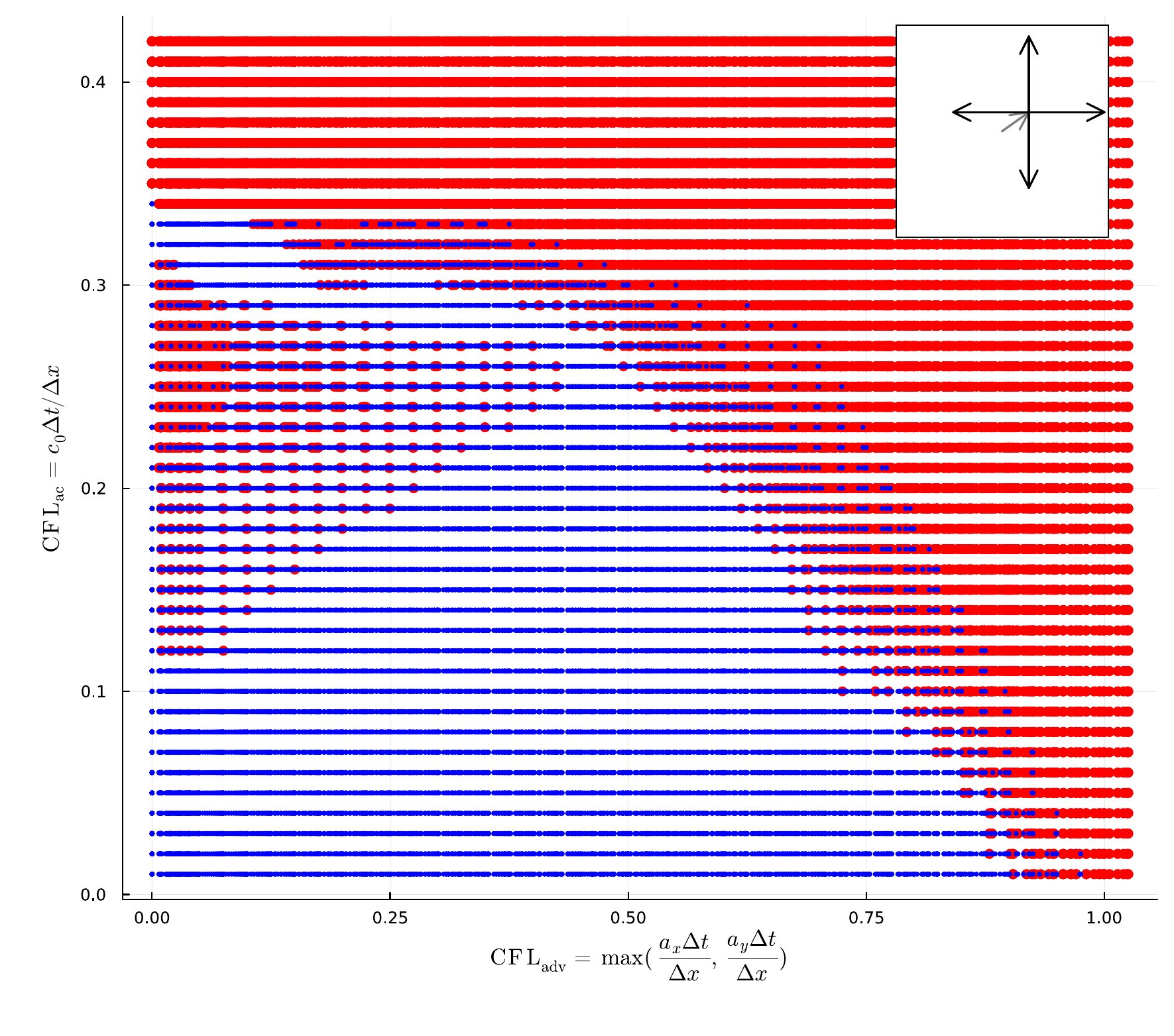}
        \caption{\GAMachCone{4}. }
        \label{fig:stability2DLEuler_GAMachCone4}
    \end{subfigure}
    \begin{subfigure}{0.49\textwidth}
        \centering
        \includegraphics[width=\linewidth]{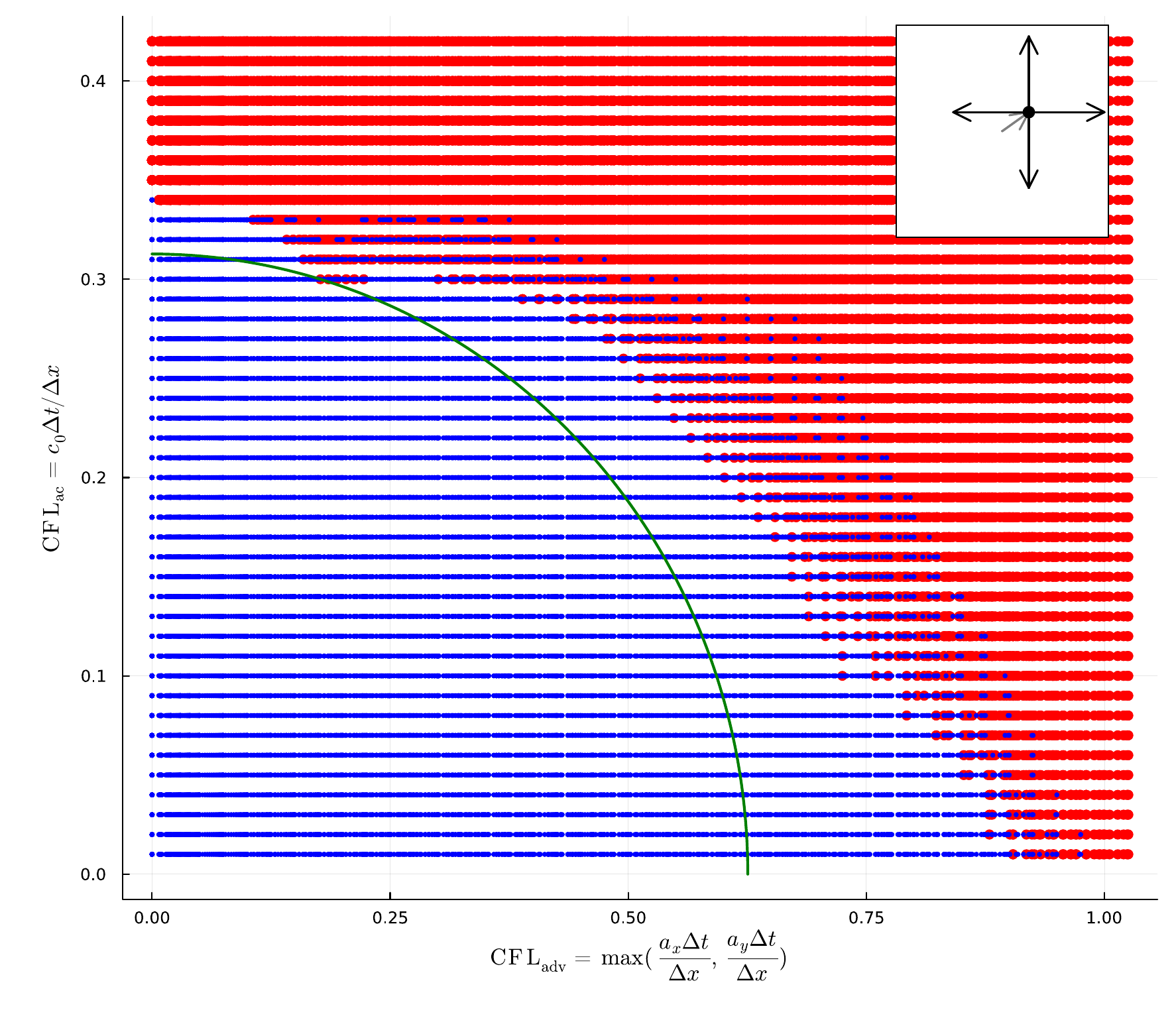}
        \caption{\GACMachCone{4}. }
        \label{fig:stability2DLEuler_GACMachCone4}
    \end{subfigure}
    \begin{subfigure}{0.49\textwidth}
        \centering
        \includegraphics[width=\linewidth]{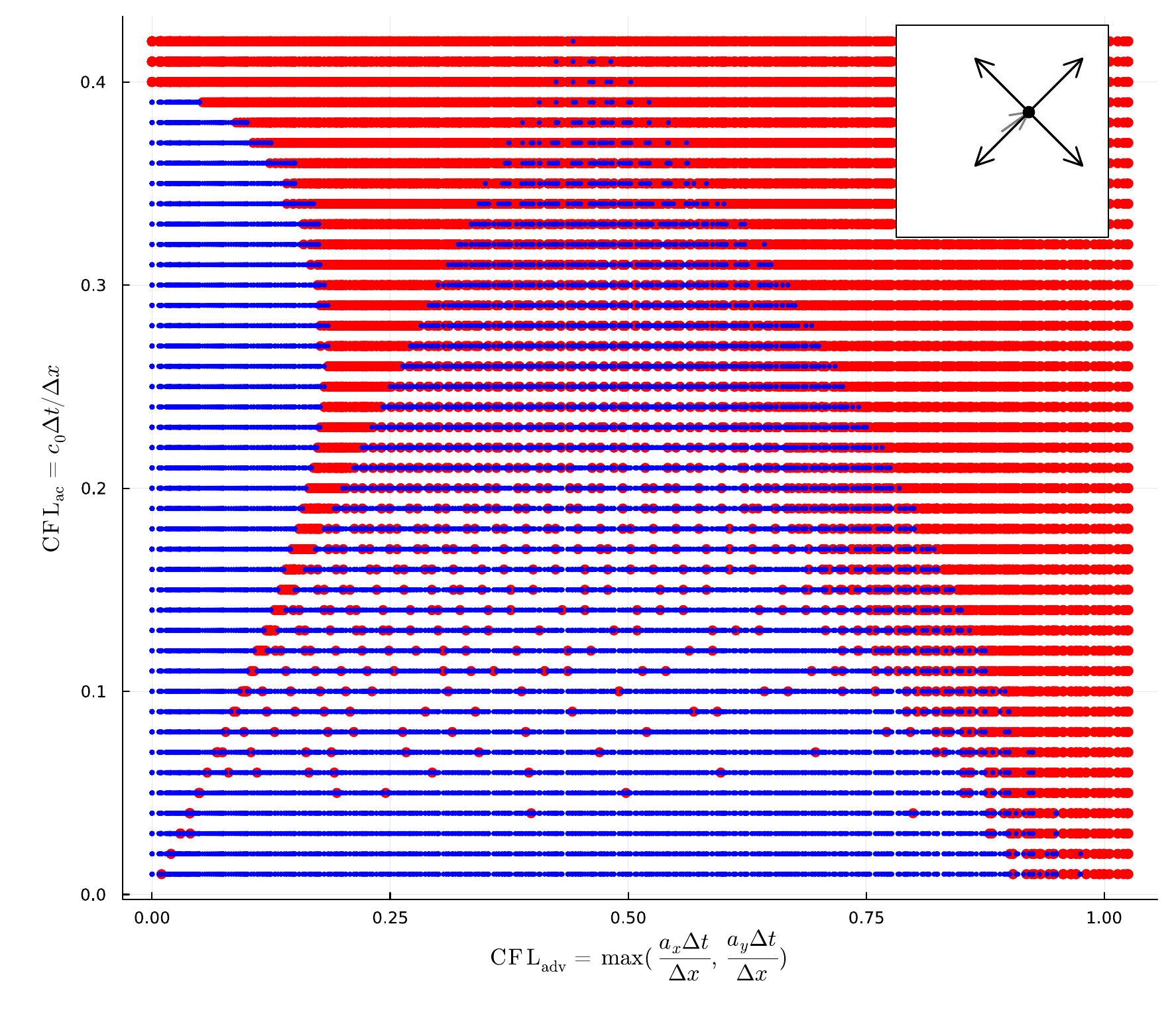}
        \caption{\GACMachConeR{4}. }
        \label{fig:stability2DLEuler_GACMachCone4R}
    \end{subfigure}
    \begin{subfigure}{0.49\textwidth}
        \centering
        \includegraphics[width=\linewidth]{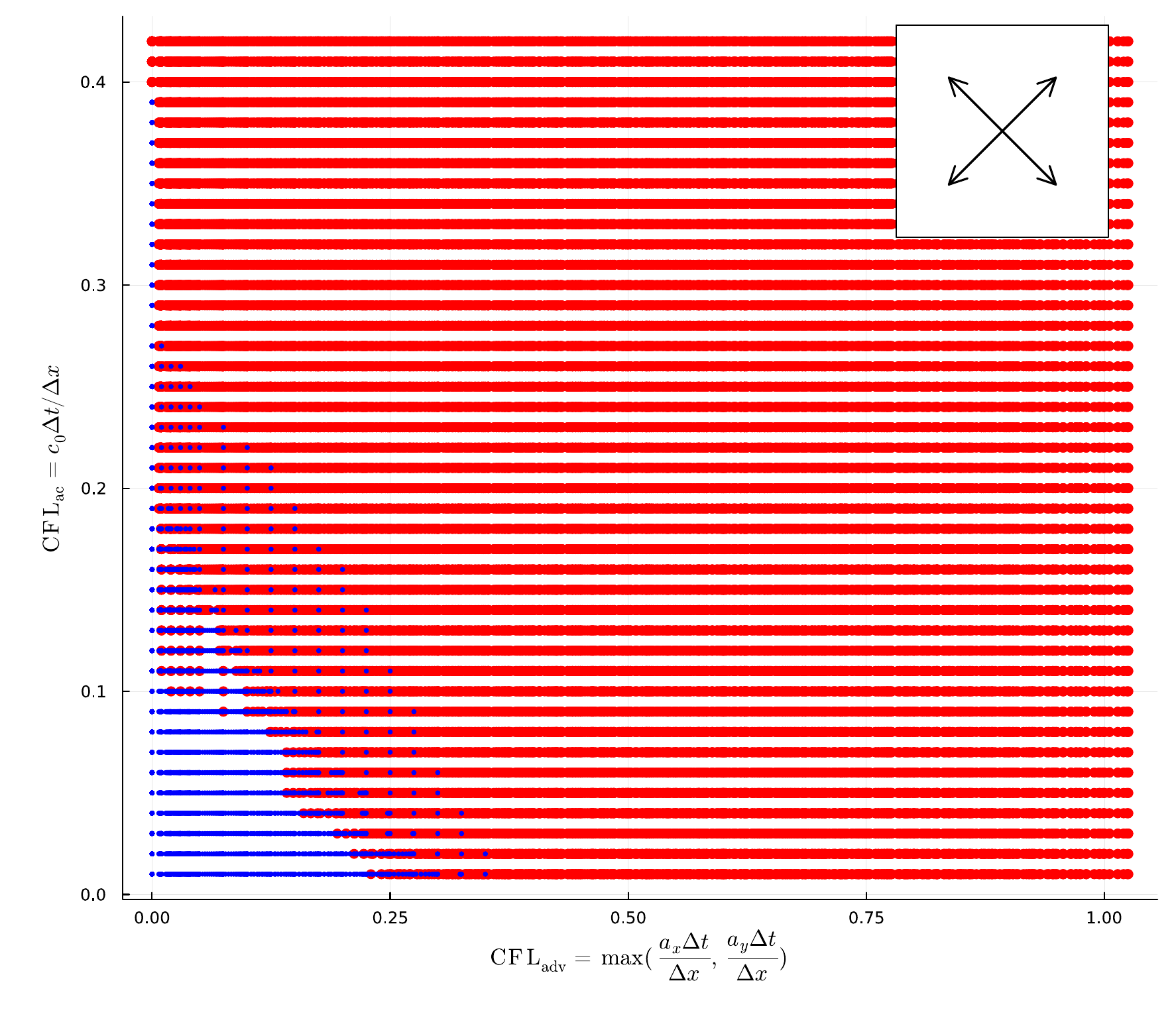}
        \caption{\ROVM{}. }
        \label{fig:stability2DLEuler_ROVM}
	\end{subfigure}
	\caption{Stability domains for the linearized Euler equations of third-order AF methods using evolution operators based on several two-dimensional discrete velocity methods. Stable and unstable parameter combinations are marked in blue and red respectively. The horizontal axis \(\mathrm{CFL}_{\mathrm{adv}}\) projects flow directions onto the same plane. Consequently, stable and unstable samples can occupy the same $(\mathrm{CFL}_{\mathrm{adv}},\mathrm{CFL}_{\mathrm{ac}})$ coordinates which causes points to overlap. Due to symmetry of the velocity choices, only the first quadrant is shown. To facilitate the interpretation of the plots, we include diagrams of the discrete velocities underlying each evolution operator. }
	\label{fig:stability2DLEuler}
\end{figure}

We study the stability properties of the schemes for the linearized Euler equations \eqref{eq:linearizedEulerFluxes}. The CFL numbers in \eqref{eq:CFLDefinitions} use the advective velocities $a_x=v_{x,0}$ and $a_y=v_{y,0}$. We repeat the analysis from before, varying the advective CFL number in the \(x\) and \(y\) directions and the acoustic CFL number \eqref{eq:CFLDefinitions}. For visualisation purposes, we define the advective CFL as \begin{align}
    \mathrm{CFL}_{\mathrm{adv}} = \max \left( |\mathrm{CFL}_x|, |\mathrm{CFL}_y| \right), \label{eq:advectiveCFLDef}
\end{align} and plot the acoustic CFL against the advective CFL. The results for the rotated orthogonal velocity method (\ROVM{}) are plotted in Figure \ref{fig:stability2DLEuler_ROVM}. We observe a small stability region. The results for the grid-aligned four-velocity Mach cone model \GAMachCone{4} are plotted in Figure \ref{fig:stability2DLEuler_GAMachCone4}. The results for the same model with an additional central velocity (\GACMachCone{4}) are shown in Figure \ref{fig:stability2DLEuler_GACMachCone4}. For the model without a central velocity, we observe a region of unstable modes inside a large region of stable modes. These unstable modes are not present in the model where entropy is transported along the central velocity. Additionally, the central Mach cone model has a significantly larger stability region than the \ROVM{}. In Figure \ref{fig:stability2DLEuler_GACMachCone4R}, we show the stability region of the Mach cone model \CMachConeR{4} with central velocity, where the radial velocities are rotated \(45\) degrees with respect to the grid axes. We observe an instability along the diagonal line \(\mathrm{CFL}_{\mathrm{ac}} = \mathrm{CFL}_{\mathrm{adv}}\) and a significant number of isolated instabilities. For flow aligned with a grid axis, the line $\mathrm{CFL}_{\mathrm{ac}}=\mathrm{CFL}_{\mathrm{adv}}$ corresponds to Mach number one. This instability was also observed for Mach cones aligned with the flow (\MachCone{4} and \CMachCone{4}), and Mach cones with more than four velocities. We intend to further investigate these instabilities in future research. 

The stability region of the grid-aligned, four-velocity central Mach cone model \GACMachCone{4} suggests a total CFL of the following form \begin{align}
    \mathrm{CFL} = \sqrt{ \left(2\mathrm{CFL}_{\mathrm{ac}}\right)^2 + \mathrm{CFL}_{\mathrm{adv}}^2}. \label{eq:OwnCFLDefinition}
\end{align} Figure \ref{fig:stability2DLEuler_GACMachCone4} shows the boundary of the stability region using the CFL definition \eqref{eq:OwnCFLDefinition}. The largest sampled CFL before an instability under \eqref{eq:OwnCFLDefinition}, as well as several other CFL definitions are given in Table \ref{tab:stabilityLEuler}. 

\begin{table}[htbp]
    \centering
    \small
    \begin{tabular}{lcccc}
        \hline
        CFL definition & \GACMachCone{4} & \GAMachCone{4} & \ROVM{} & \GACMachConeR{4} \\
        \hline
        $\mathrm{CFL}_{\mathrm{ac}}+\mathrm{CFL}_{\mathrm{adv}}$ & 0.347047556 & 0.129975909 & 0.119963864 & 0.019951847 \\
        $\mathrm{CFL}_{\mathrm{ac}}+|\mathrm{CFL}_x|+|\mathrm{CFL}_y|$ & 0.349946332 & 0.130370187 & 0.120370187 & 0.020000000 \\
        $\sqrt{\mathrm{CFL}_{\mathrm{adv}}^2+(2\mathrm{CFL}_{\mathrm{ac}})^2}$ & 0.625494273 & 0.240206243 & 0.173168648 & 0.022339187 \\
        $\mathrm{CFL}_k = \max_k\max \left( \frac{|\lambda_{k,x}| \Delta t}{\Delta x}, \frac{|\lambda_{k,y}| \Delta t}{\Delta y} \right)$ & 0.686870072 & 0.249963864 & 0.162123823 & 0.024093983 \\
        \hline
    \end{tabular}
    \caption{Last stable sampled CFL values for the linearized Euler equations, before the first instability.}
    \label{tab:stabilityLEuler}
\end{table}

\subsection{Discussion and time step choices}
\label{section:stabilityDiscussion}
In this section, we briefly summarize the stability results. For the one-dimensional scalar advection equation, the HLL and LLF-type evolution operators yield the same results. The third-order Active Flux method is stable up to CFL \(\leq 1.0\). The fourth-order method is stable up to CFL \(\leq 0.84\). 

In two space dimensions, the stability for the scalar advection equation depends on the velocities of the underlying discrete kinetic model. The stability analysis in Section \ref{section:stability2DScalarAdvection} shows that \DRM{} and \OVM{} require a small CFL number to ensure stability uniformly over all advection directions. We therefore do not investigate these methods further. \ROVM{} provides uniform stability for all advective transport directions and in combination with acoustic transport. In addition, the method is immediately applicable to all hyperbolic equations. For the linearized Euler equations, we observe a kinetic CFL of \(\leq 0.1621\). 

The Mach cone models are specifically designed to mimic the behaviour of the evolution operator for the linearized Euler equations. We do not require, however, the knowledge of the individual exact or approximate operators for the linearized problem. For the scalar advection equation, these models algebraically reduce to the exact evolution operator. We thus obtain the same stability region as in \cite{chudzikCartesianGridActive2021}. The methods show good stability results for the linear acoustics equations. For the linearized Euler equations, the addition of a central characteristic along which the entropy is transported yields a method that has a significantly larger stability region. 

Based on all stability results, we continue with \ROVM{} and \GACMachCone{4}. In the numerical tests, we use the kinetic CFL definition and determine the time step from \begin{align}
    \Delta t &= \mathrm{CFL} \min\left\{\Delta t_{\mathrm{HO}},\Delta t_{\mathrm{FB}}\right\}, \quad \Delta t_{\mathrm{HO}} = \left(\max_{\bm z,k}
      \left\{
        \frac{|\lambda_{k,x}(\bm z)|}{\Delta x},
        \frac{|\lambda_{k,y}(\bm z)|}{\Delta y}
      \right\}\right)^{-1}, 
\end{align} with \(\Delta t_{\mathrm{FB}}\) the time step provided by the limiting procedure from Section \ref{section:limiting}. The high-order reference timestep determines the largest coordinate displacement measured in grid cells over one time step. The nested DIRK2 feet obey the same bound because their transport velocities are convex combinations of the kinetic velocities. To facilitate the comparison with other methods, we additionally report the initial physical CFL number \(\mathrm{CFL}_{\mathrm{ac}} + \mathrm{CFL}_{\mathrm{adv}}\), see Equations \eqref{eq:CFLDefinitions} and \eqref{eq:advectiveCFLDef}. We keep the CFL factor in the time-step prescription fixed throughout each simulation; the corresponding physical CFL number generally varies over time. 

\section{A posteriori limiting with MOOD}
\label{section:limiting}
The purpose of limiting is to preserve admissible states for both the point values and the cell averages. Following \cite{duan2025}, we consider two convex admissible sets. For scalar conservation laws, the maximum principle motivates
\begin{align}
    \mathcal{G} &= \left\{u\in\mathbb{R}\mid m_0\leq u\leq M_0\right\}, \notag\\
    m_0 &= \min_{\mathbf{x}\in\Omega}u_0(\mathbf{x}), \qquad M_0=\max_{\mathbf{x}\in\Omega}u_0(\mathbf{x}), \label{eq:admissibleSetScalar}
\end{align} 
which describes global bounds on the solution. For the Euler equations, admissible states have positive density and pressure:
\begin{align}
    \mathcal{G} &= \left\{\mathbf{u}=(\rho,\rho v_x,\rho v_y,E)^\top\in\mathbb{R}^4\mid\rho>0,\ p(\mathbf{u})>0\right\}, \notag\\
    p(\mathbf{u}) &= (\gamma_{\mathrm{gas}}-1)\left(E-\frac{\rho}{2}\|\mathbf{v}\|^2\right). \label{eq:admissibleSetEuler}
\end{align}
Here, \(\mathbf{v}=(v_x,v_y)^\top\) is the fluid velocity, \(E\) the total energy density, and \(\gamma_{\mathrm{gas}}>1\) the ratio of specific heats. 
In addition, limiting strategies suppress unphysical oscillations and are used as `entropy fixes', which ensure the numerical methods produce the correct type of solution. Our limiting strategy makes use of the multi-dimensional optimal order detection (MOOD) algorithm \cite{clainHighorderFiniteVolume2011,diotMultidimensionalOptimalOrder2013}. In Section \ref{section:limitingGeneral}, we discuss the general strategy. In Section \ref{section:limiting1D}, we present the implementation details in one space dimension, including the parachute scheme for the point values, and the limiting strategy for the higher-order moment. In Section \ref{section:limiting2D}, we discuss the approach in two dimensions, together with bound-preserving updates for the corner points that are based on the rotated orthogonal velocity method. 

\subsection{A posteriori limiting for point values and average values }
\label{section:limitingGeneral}
We use a posteriori limiters for the point values and average values. The point value limiter acts on every state produced by the higher-order evolution operators. The average limiter acts after the complete higher-order time-averaged flux has been assembled. Both limiters are prepared using the reconstruction at time \(t^n\), and their bounds remain fixed during the time step. 

MOOD uses admissibility criteria to identify troubled cell averages and point values. Candidates that fail these checks are recomputed using a lower-order method that preserves the admissible set \(\mathcal{G}\) under an appropriate CFL restriction. Following \cite{dumbserPosterioriSubcellLimiting2014}, we consider both a physical admissibility criterion and a numerical admissibility criterion. The physical detector requires finite conservative variables, and for the Euler equations, density and pressure to satisfy \(\rho \geq \rho_{\mathrm{min}} > 0\) and \(p \geq p_{\mathrm{min}} > 0\). The numerical admissibility criteria consist of state-wise checks of a relaxed discrete maximum property. We state the precise criterion in two dimensions. To this end, we store vector bounds \(\mathbf{m}_{i,j}\) and \(\mathbf{M}_{i,j}\), obtained from all cell averages and point values in a local neighbourhood. In one space dimension, the local neighbourhood consists of a cell and its two neighbors. In two space dimensions, we use an equivalent \(3 \cross 3\) neighbourhood. A candidate conservative state \(\mathbf{u}^*\) is numerically admissible if
\begin{align}
    \mathbf{m}_{i,j}-\mathbf{\bm{\delta}}_{i,j} &\leq \mathbf{u}^* \leq \mathbf{M}_{i,j}+\mathbf{\bm{\delta}}_{i,j}, \notag\\
    \mathbf{\bm{\delta}}_{i,j} &=\max\left\{\delta_0\mathbf{1},\epsilon\left(\mathbf{M}_{i,j}-\mathbf{m}_{i,j}\right)\right\},
    \label{eq:MOODrelaxedDMP}
\end{align}
where the inequalities and the maximum are understood componentwise, and \(\mathbf{1}\in\mathbb{R}^m\) is the vector of ones. We use \(\delta_0=10^{-4}\) and \(\epsilon=10^{-3}\).
Cell-average candidates are checked against their own cell bound. A shared edge or corner point must satisfy \eqref{eq:MOODrelaxedDMP} for every adjacent cell.

First, every point value is computed using a higher-order evolution operator. The candidate is accepted if it passes both the physical and numerical criteria above. Otherwise, it is replaced by an LLF-type intermediate state, see the following sections for the details. The final point value is then used to compute the higher-order quadrature approximation of the time-averaged flux, e.g. \eqref{eq:timeAveragedFluxX2D}, after which the higher-order average candidates are obtained. Every candidate average is checked against the criteria above. Cells in which the average is inadmissible are marked, and all the time-averaged interface fluxes are recomputed using an LLF flux. For example, at a vertical face, the flux \eqref{eq:timeAveragedFluxX2D} is replaced by \begin{align}
    \mathbf{F}^{\mathrm{LLF}}_{x,i+\frac12,j}
    &= \frac12\left[\mathbf{f}_x(\bar{\mathbf{u}}_{i,j}^n)+\mathbf{f}_x(\bar{\mathbf{u}}_{i+1,j}^n)\right]
    -\frac{\alpha_{x,i+\frac12,j}}{2}\left(\bar{\mathbf{u}}_{i+1,j}^n-\bar{\mathbf{u}}_{i,j}^n\right), \notag\\
    \alpha_{x,i+\frac12,j}
    &=\max\left\{\rho\!\left(\mathbf{f}_x'(\bar{\mathbf{u}}_{i,j}^n)\right),\rho\!\left(\mathbf{f}_x'(\bar{\mathbf{u}}_{i+1,j}^n)\right)\right\},
    \label{eq:MOODLLFfluxX}
\end{align}
Since fluxes are shared between neighbouring cells, an inadmissible cell average causes a recomputation in all neighbouring cells. For a cell with all four faces replaced by LLF fluxes, the full fallback update can be written as \cite{duan2025}
\begin{align}
    \bar{\mathbf{u}}_{i,j}^{n+1}
    ={}&\theta_0\bar{\mathbf{u}}_{i,j}^n
    +\frac{\mu_x\alpha_{x,i-\frac12,j}}{2}
    \left(\bar{\mathbf{u}}_{i-1,j}^n+\frac{\mathbf{f}_x(\bar{\mathbf{u}}_{i-1,j}^n)}{\alpha_{x,i-\frac12,j}}\right)
    +\frac{\mu_x\alpha_{x,i+\frac12,j}}{2}
    \left(\bar{\mathbf{u}}_{i+1,j}^n-\frac{\mathbf{f}_x(\bar{\mathbf{u}}_{i+1,j}^n)}{\alpha_{x,i+\frac12,j}}\right)
    \notag\\
    &+\frac{\mu_y\alpha_{y,i,j-\frac12}}{2}
    \left(\bar{\mathbf{u}}_{i,j-1}^n+\frac{\mathbf{f}_y(\bar{\mathbf{u}}_{i,j-1}^n)}{\alpha_{y,i,j-\frac12}}\right)
    +\frac{\mu_y\alpha_{y,i,j+\frac12}}{2}
    \left(\bar{\mathbf{u}}_{i,j+1}^n-\frac{\mathbf{f}_y(\bar{\mathbf{u}}_{i,j+1}^n)}{\alpha_{y,i,j+\frac12}}\right),
    \label{eq:MOODfallbackConvexCombination}
\end{align}
with \(\mu_x=\Delta t/\Delta x\) and \(\mu_y=\Delta t/\Delta y\) and 
\begin{align}
    \theta_0
    =1
    -\frac{\mu_x}{2}\left(\alpha_{x,i-\frac12,j}+\alpha_{x,i+\frac12,j}\right)
    -\frac{\mu_y}{2}\left(\alpha_{y,i,j-\frac12}+\alpha_{y,i,j+\frac12}\right).
\end{align}
For the Euler equations, the Lax--Friedrichs splitting property gives
\begin{align}
    \mathbf{u}\pm\frac{\mathbf{f}_x(\mathbf{u})}{\alpha_x}\in\mathcal{G},
    \qquad
    \mathbf{u}\pm\frac{\mathbf{f}_y(\mathbf{u})}{\alpha_y}\in\mathcal{G},
\end{align}
provided \(\alpha_x\geq\rho(\mathbf{f}_x'(\mathbf{u}))\) and \(\alpha_y\geq\rho(\mathbf{f}_y'(\mathbf{u}))\), respectively, for each state entering the splitting.
Since the coefficients in \eqref{eq:MOODfallbackConvexCombination} sum to one and \(\mathcal{G}\) is convex, the Euler fallback update preserves admissibility when
\(\theta_0\geq0\). For scalar conservation laws, the same admissibility result holds under the same CFL restriction, provided the spectral-radius bounds hold for every state $u\in[m_0,M_0]$. Thus, for either admissible set, the condition \(\theta_0\geq0\) gives the sufficient time-step restriction \(\Delta t\leq\Delta t_{\mathrm{FB}}\), where
\begin{align}
    \Delta t_{\mathrm{FB}}
    =\min_{i,j}
    \frac{2}{
        \dfrac{\alpha_{x,i-\frac12,j}+\alpha_{x,i+\frac12,j}}{\Delta x}
        +\dfrac{\alpha_{y,i,j-\frac12}+\alpha_{y,i,j+\frac12}}{\Delta y}}.
    \label{eq:MOODfallbackTimeStep}
\end{align}

\subsection{Limiting details in one dimension}
\label{section:limiting1D}
\paragraph{Point-value fallback.} Point values that do not satisfy the admissibility criteria are replaced with the LLF intermediate state \begin{align}
    \mathbf{u}_{\mathrm{LLF}}^*(\bar{\mathbf{u}}_L^n,\bar{\mathbf{u}}_R^n)
    &=\frac{\bar{\mathbf{u}}_L^n+\bar{\mathbf{u}}_R^n}{2}-\frac{\mathbf{f}(\bar{\mathbf{u}}_R^n)-\mathbf{f}(\bar{\mathbf{u}}_L^n)}{2s_c}, \notag\\
    s_c&=\max\left\{\rho\!\left(\mathbf{f}'(\bar{\mathbf{u}}_L^n)\right),\rho\!\left(\mathbf{f}'(\bar{\mathbf{u}}_R^n)\right)\right\}.
    \label{eq:LLFFallbackState1D}
\end{align} At an edge, the states \(\bar{\mathbf{u}}_L^n\) and \(\bar{\mathbf{u}}_R^n\) are the two adjacent old cell averages. At an interior target, the cells containing the two
feet $x_P-s_c\Delta t_q$ and $x_P+s_c\Delta t_q$ provide \(\bar{\mathbf{u}}_L^n\) and \(\bar{\mathbf{u}}_R^n\). If $s_c=0$, the two physical fluxes must agree and the arithmetic
mean of the states is returned. Due to the properties mentioned above, the LLF intermediate state yields admissible values. Lemma \ref{lemma:DIRK2LLFReduction} provides a way of computing the
LLF intermediate state using the associated DIRK2 evolution operator.

\begin{lemma}[LLF DIRK2 reduction for piecewise constant data]
\label{lemma:DIRK2LLFReduction}
Consider the DIRK2 evolution operator at a cell boundary, using the symmetric velocity model with a fixed local speed \(s_c>0\) and a piecewise constant reconstruction.
Suppose the outer characteristic feet sample \(\bar{\mathbf{u}}_L^n,\bar{\mathbf{u}}_R^n\in\mathcal{G}\), and the two middle feet sample these states in either order.
Then the operator equals the LLF intermediate state \eqref{eq:LLFFallbackState1D} and is bounds-preserving under the corresponding LLF wave-speed condition.
\end{lemma}
\begin{proof}
Set \(\mathbf{H}=\mathbf{M}_1(\bar{\mathbf{u}}_L^n)+\mathbf{M}_2(\bar{\mathbf{u}}_R^n)=\mathbf{u}_{\mathrm{LLF}}^*(\bar{\mathbf{u}}_L^n,\bar{\mathbf{u}}_R^n)\), using the same
local speed \(s_c\) throughout.
If the middle feet sample \((\bar{\mathbf{u}}_L^n,\bar{\mathbf{u}}_R^n)\), the first-stage states are \(\mathbf{w}_L=\bar{\mathbf{u}}_L^n\) and
\(\mathbf{w}_R=\bar{\mathbf{u}}_R^n\).
If their sampled states are exchanged, both first-stage states equal \(\mathbf{H}\).
In either case, compatibility gives \(\mathbf{M}_1(\mathbf{w}_L)+\mathbf{M}_2(\mathbf{w}_R)=\mathbf{H}\).
Hence, \eqref{eq:DIRK2A}, with the fixed \(\alpha=1-1/\sqrt2\), yields
\begin{align*}
    \widetilde{\mathbf{u}}(t^{n+1},x_{i+\frac12})
    =\frac{2\alpha-1}{\alpha}\mathbf{H}+\frac{1-\alpha}{\alpha}\mathbf{H}=\mathbf{H}.
\end{align*}
The admissibility conclusion follows from that of the LLF intermediate state.
\end{proof}

\paragraph{First-order moment fallback for fourth-order Active Flux.} The fourth-order Active Flux method from Section \ref{section:AF1DFourthOrder} has an additional moment \(\Bar{\Bar{\mathbf{u}}}_i^n\) that requires limiting. The higher-order moment is incremented by a volume integral and the same interface fluxes used by the averages, see Equation \eqref{eq:higherOrderMomentUpdate}. After the averages have been limited, the higher-order moments in marked cells and adjacent to marked cells are replaced by the following value \begin{align}
    \Bar{\Bar{\mathbf{u}}}_i^{n+1}
    &=\frac{\mathbf{u}_{i+\frac12}^{n+1}-\mathbf{u}_{i-\frac12}^{n+1}}{3}.
    \label{eq:MOODMomentFallback}
\end{align}
For the cubic reconstruction used by the fourth-order Active Flux method, the coefficient of $\xi^3$, with $\xi=(x-x_i)/\Delta x$, can be written as
\begin{align}
    \mathbf{a}_{3,i}^{n+1}
    &=-30\left(\Bar{\Bar{\mathbf{u}}}_i^{n+1}
    -\frac{\mathbf{u}_{i+\frac12}^{n+1}-\mathbf{u}_{i-\frac12}^{n+1}}{3}\right).
\end{align} Hence, \eqref{eq:MOODMomentFallback} removes the independent cubic component
and leaves the quadratic reconstruction determined by the accepted average and
final edge values. 

\subsection{Limiting details in two dimensions}
\label{section:limiting2D}
At an edge midpoint, we use the one-dimensional LLF intermediate state from Section \ref{section:limiting1D}, with the flux in the direction normal to the edge.
At a cell corner, we use the backward-Euler-based \ROVM{} evolution operator with a piecewise constant reconstruction.
Let $\bar{\mathbf{u}}_{\mathrm{SW}}^n$, $\bar{\mathbf{u}}_{\mathrm{SE}}^n$, $\bar{\mathbf{u}}_{\mathrm{NE}}^n$, and $\bar{\mathbf{u}}_{\mathrm{NW}}^n$ denote the four adjacent cell
averages.
With a fixed velocity magnitude $\lambda>0$, the corner state is
\begin{align}
    \mathbf{u}_{\text{\ROVM{}}}
    &=\mathbf{M}_1(\bar{\mathbf{u}}_{\mathrm{SW}}^n)+\mathbf{M}_2(\bar{\mathbf{u}}_{\mathrm{SE}}^n)
    +\mathbf{M}_3(\bar{\mathbf{u}}_{\mathrm{NE}}^n)+\mathbf{M}_4(\bar{\mathbf{u}}_{\mathrm{NW}}^n).
    \label{eq:ROVMcornerState}
\end{align}
The ordering follows from the velocities \eqref{eq:ROVMVelocities}. We assume $\lambda\Delta t/\sqrt{2}\leq\min(\Delta x,\Delta y)$, so the feet lie in the four adjacent cells. For brevity, write $q\in\{\mathrm{SW},\mathrm{SE},\mathrm{NE},\mathrm{NW}\}$ for the adjacent cells. In Lemmas \ref{lemma:ROVMScalarMaximum} and \ref{lemma:ROVMEulerAdmissibility}, we prove that the \ROVM{} corner state \eqref{eq:ROVMcornerState} yields admissible solutions for scalar hyperbolic equations and the Euler equations using the same arguments as for the LLF intermediate state. For completeness, we additionally prove that the DIRK2-based \ROVM{} evolution operator for piecewise constant data reduces to the associated backward Euler evolution operator \eqref{eq:ROVMcornerState} in Lemma \ref{lemma:DIRK2ROVMReduction}. This is the \ROVM{} equivalent of Lemma \ref{lemma:DIRK2LLFReduction} for the LLF-based evolution operators. Finally, we note that the \ROVM{} `intermediate' state \eqref{eq:ROVMcornerState} can be seen as a two-dimensional generalisation of the LLF intermediate state. Indeed, if the data are constant in the \(y\)-direction, so that
\(\bar{\mathbf{u}}_{\mathrm{SW}}^n=\bar{\mathbf{u}}_{\mathrm{NW}}^n=:\bar{\mathbf{u}}_L^n\) and
\(\bar{\mathbf{u}}_{\mathrm{SE}}^n=\bar{\mathbf{u}}_{\mathrm{NE}}^n=:\bar{\mathbf{u}}_R^n\), then the \(\mathbf{f}_y\) contributions cancel pairwise in
\eqref{eq:ROVMcornerState}. Hence
\begin{align}
    \mathbf{u}_{\text{\ROVM{}}}
    &=\frac12\left(\bar{\mathbf{u}}_L^n+\bar{\mathbf{u}}_R^n\right)
    +\frac{1}{2\alpha_x}\left(\mathbf{f}_x(\bar{\mathbf{u}}_L^n)-\mathbf{f}_x(\bar{\mathbf{u}}_R^n)\right),
    \qquad \alpha_x=\frac{\lambda}{\sqrt{2}},
\end{align}
which is precisely the one-dimensional LLF intermediate state.

\begin{lemma}[Scalar maximum property]
\label{lemma:ROVMScalarMaximum}
For a scalar conservation law, let $u_{\min}=\min_q\bar u_q^n$ and $u_{\max}=\max_q\bar u_q^n$.
If the fixed velocity magnitude satisfies
\begin{align}
    \lambda\geq\sqrt{2}\max_{v\in[u_{\min},u_{\max}]}
    \max\left\{|f_x'(v)+f_y'(v)|,|f_x'(v)-f_y'(v)|\right\},
    \label{eq:ROVMScalarFallbackBound}
\end{align}
then $u_{\min}\leq u_{\text{\ROVM{}}}\leq u_{\max}$.
\end{lemma}
\begin{proof}
The bound makes each scalar Maxwellian nondecreasing on $[u_{\min},u_{\max}]$.
Compatibility therefore gives
\begin{align*}
    u_{\min}=\sum_{k=1}^4 M_k(u_{\min})\leq u_{\text{\ROVM{}}}
    \leq\sum_{k=1}^4 M_k(u_{\max})=u_{\max}.
\end{align*}
\end{proof}

\begin{lemma}[Euler admissibility]
\label{lemma:ROVMEulerAdmissibility}
For the Euler equations, suppose $\bar{\mathbf{u}}_q^n\in\mathcal{G}$ for all four adjacent cells.
If the fixed velocity magnitude satisfies
\begin{align}
    \lambda\geq2\max_q\left[c(\bar{\mathbf{u}}_q^n)
    +\frac{|v_x(\bar{\mathbf{u}}_q^n)|+|v_y(\bar{\mathbf{u}}_q^n)|}{\sqrt{2}}\right],
    \label{eq:ROVMEulerFallbackBound}
\end{align}
then $\mathbf{u}_{\text{\ROVM{}}}\in\mathcal{G}$.
\end{lemma}
\begin{proof}
For each diagonal unit direction $\mathbf{n}_k=\mathbf{\bm{\lambda}}_k/\lambda$, the scaled Maxwellian is
\begin{align*}
    4\mathbf{M}_k(\mathbf{u})
    =\mathbf{u}+\frac{\mathbf{n}_k\cdot\mathbf{f}(\mathbf{u})}{\lambda/2}.
\end{align*}
The bound ensures $\lambda/2\geq c+|\mathbf{v}\cdot\mathbf{n}_k|$ at every adjacent state.
The directional Lax--Friedrichs splitting property thus makes each scaled Maxwellian in \eqref{eq:ROVMcornerState} admissible.
Their arithmetic mean belongs to $\mathcal{G}$ by convexity.
\end{proof}

\begin{lemma}[\ROVM{} DIRK2 reduction for piecewise constant data]
\label{lemma:DIRK2ROVMReduction}
Consider the DIRK2 evolution operator with $\alpha=1-1/\sqrt{2}$, a fixed \ROVM{} velocity set, and a piecewise constant reconstruction.
At a corner $\mathbf{y}$, define, for $k,\ell=1,\ldots,4$,
\begin{align}
    \mathbf{w}_{k\ell}
    &=\mathbf{u}_{\mathrm{recon}}\!\left(\mathbf{y}-(1-\alpha)\Delta t\mathbf{\bm{\lambda}}_k-\alpha\Delta t\mathbf{\bm{\lambda}}_\ell\right), \notag\\
    \mathbf{w}_k&=\mathbf{w}_{kk}=\mathbf{u}_{\mathrm{recon}}\!\left(\mathbf{y}-\Delta t\mathbf{\bm{\lambda}}_k\right).
\end{align}
Suppose the outer feet sample the four adjacent cell averages in the ordering of \eqref{eq:ROVMcornerState}.
If either $\mathbf{w}_{k\ell}=\mathbf{w}_k$ for all $k,\ell$, or $\mathbf{w}_{k\ell}=\mathbf{w}_\ell$ for all $k,\ell$, then
$\widetilde{\mathbf{u}}(t^{n+1},\mathbf{y})=\mathbf{u}_{\text{\ROVM{}}}$.
\end{lemma}
\begin{proof}
The first-stage states are $\mathbf{s}_k=\sum_{\ell=1}^4\mathbf{M}_\ell(\mathbf{w}_{k\ell})$.
Compatibility gives $\mathbf{s}_k=\mathbf{w}_k$ in the first case and $\mathbf{s}_k=\mathbf{u}_{\text{\ROVM{}}}$ in the second.
Thus, in both cases, $\sum_{k=1}^4\mathbf{M}_k(\mathbf{s}_k)=\mathbf{u}_{\text{\ROVM{}}}$, and the final DIRK2 stage yields
\begin{align*}
    \widetilde{\mathbf{u}}(t^{n+1},\mathbf{y})
    =\frac{2\alpha-1}{\alpha}\mathbf{u}_{\text{\ROVM{}}}
    +\frac{1-\alpha}{\alpha}\mathbf{u}_{\text{\ROVM{}}}
    =\mathbf{u}_{\text{\ROVM{}}}.
\end{align*}
\end{proof}

\section{Numerical results}
\label{section:numerics}
In this section, we present several numerical examples to illustrate the performance of the new evolution operators. In one space dimension, we have implemented the third and fourth-order Active Flux methods and evolution operators. In two space dimensions, we restrict ourselves to third-order methods. All simulations are performed on Cartesian meshes. In one space dimension, we consider only periodic grids. In two space dimensions, we have implemented periodic, reflective and zero-gradient boundary conditions using ghost cells, which allow for more interesting test cases. We provide brief implementation details of the boundary conditions when they are used and refer to \cite{chudzik2025} for more details. Unless explicitly stated otherwise, all reported CFL numbers are kinetic CFL numbers given by \eqref{eq:kineticFL}, see Section \ref{section:stabilityGeneral} for more details. 

The remainder of this section is organised as follows. In Section \ref{section:numerical1D}, we provide a numerical convergence study of the LLF and HLL-type evolution operators, and illustrate the performance of the a posteriori limiting strategy on a number of Riemann problems for Burgers' equation. In Section \ref{section:numerical2D}, we provide the two-dimensional test cases, which include a convergence analysis, a 2D Riemann problem, a Kelvin-Helmholtz instability, and the Mach three wind tunnel with a forward-facing step. 

\subsection{One-dimensional test cases}
\label{section:numerical1D}

\subsubsection{Smooth Euler flow: convergence}
\label{section:convergence1D}
We illustrate proper convergence of the methods in one space dimension on the smooth test case from \cite[Section 4.2]{abgrall2023a} for the Euler equations with \(\gamma_{\mathrm{gas}} = 3\). The initial condition is given by \begin{align}
    \rho(0,x)&=\rho_0(x)=1+\frac{1}{5}\sin(2\pi x), \qquad
    v_x(0,x)=0, \qquad p(0,x)=\rho_0(x)^3, \qquad x\in[-1,1].
\end{align} The exact density and velocity profiles are \begin{align}
    \rho(t,x)&=\frac{\rho_0(x_1)+\rho_0(x_2)}{2}, \qquad
    v_x(t,x)=\sqrt{3}\left[\rho(t,x)-\rho_0(x_1)\right],
\end{align} where for each coordinate \(x\) and time \(t\), the values \(x_1\) and \(x_2\) are the solution to the nonlinear equations \begin{align}
    x+\sqrt{3}\rho_0(x_1)t-x_1&=0, \qquad
    x-\sqrt{3}\rho_0(x_2)t-x_2=0. 
\end{align} We set the final time to \(0.1\), the CFL number to \(0.2\) and perform a convergence analysis for the LLF and HLL-type AF methods of third and fourth order. To show the performance of the new evolution operators, the simulations are performed without limiting. The results are given in Table \ref{tab:convergence1D}. All methods attain their designed order of accuracy under grid refinement. No major differences are observed between the LLF and HLL-type methods. 

\begin{table}[tbp]
\centering
\small
\setlength{\tabcolsep}{3pt}
\caption{Normalized discrete $L^1$ errors in density at $T=0.1$ and CFL 0.2, without limiters. EOC denotes the observed convergence order.}
\label{tab:convergence1D}
\begin{tabular}{r*{4}{rr}}
\hline
\multicolumn{9}{c}{Point values} \\
$N$ & \multicolumn{2}{c}{AF3--Rusanov} & \multicolumn{2}{c}{AF3--HLL} & \multicolumn{2}{c}{AF4--Rusanov} & \multicolumn{2}{c}{AF4--HLL} \\
 & $L^1$ error & EOC & $L^1$ error & EOC & $L^1$ error & EOC & $L^1$ error & EOC \\
\hline
16 & $9.44\times 10^{-4}$ & -- & $9.72\times 10^{-4}$ & -- & $3.76\times 10^{-5}$ & -- & $4.13\times 10^{-5}$ & -- \\
32 & $1.30\times 10^{-4}$ & 2.86 & $1.35\times 10^{-4}$ & 2.85 & $6.63\times 10^{-6}$ & 2.50 & $7.63\times 10^{-6}$ & 2.44 \\
64 & $1.69\times 10^{-5}$ & 2.95 & $1.75\times 10^{-5}$ & 2.95 & $8.40\times 10^{-7}$ & 2.98 & $9.74\times 10^{-7}$ & 2.97 \\
128 & $2.25\times 10^{-6}$ & 2.91 & $2.29\times 10^{-6}$ & 2.93 & $4.97\times 10^{-8}$ & 4.08 & $4.95\times 10^{-8}$ & 4.30 \\
256 & $2.71\times 10^{-7}$ & 3.05 & $2.77\times 10^{-7}$ & 3.05 & $3.10\times 10^{-9}$ & 4.00 & $3.12\times 10^{-9}$ & 3.99 \\
512 & $3.45\times 10^{-8}$ & 2.98 & $3.51\times 10^{-8}$ & 2.98 & $2.01\times 10^{-10}$ & 3.95 & $2.03\times 10^{-10}$ & 3.94 \\
1024 & $4.37\times 10^{-9}$ & 2.98 & $4.44\times 10^{-9}$ & 2.98 & $1.31\times 10^{-11}$ & 3.94 & $1.32\times 10^{-11}$ & 3.95 \\
\hline
\multicolumn{9}{c}{Cell averages} \\
$N$ & \multicolumn{2}{c}{AF3--Rusanov} & \multicolumn{2}{c}{AF3--HLL} & \multicolumn{2}{c}{AF4--Rusanov} & \multicolumn{2}{c}{AF4--HLL} \\
 & $L^1$ error & EOC & $L^1$ error & EOC & $L^1$ error & EOC & $L^1$ error & EOC \\
\hline
16 & $5.77\times 10^{-4}$ & -- & $5.89\times 10^{-4}$ & -- & $2.74\times 10^{-5}$ & -- & $2.63\times 10^{-5}$ & -- \\
32 & $9.43\times 10^{-5}$ & 2.61 & $9.56\times 10^{-5}$ & 2.62 & $1.96\times 10^{-6}$ & 3.81 & $1.96\times 10^{-6}$ & 3.75 \\
64 & $1.34\times 10^{-5}$ & 2.82 & $1.35\times 10^{-5}$ & 2.83 & $1.57\times 10^{-7}$ & 3.64 & $1.66\times 10^{-7}$ & 3.56 \\
128 & $1.77\times 10^{-6}$ & 2.92 & $1.77\times 10^{-6}$ & 2.93 & $1.04\times 10^{-8}$ & 3.92 & $9.96\times 10^{-9}$ & 4.06 \\
256 & $2.27\times 10^{-7}$ & 2.96 & $2.27\times 10^{-7}$ & 2.97 & $6.02\times 10^{-10}$ & 4.11 & $5.89\times 10^{-10}$ & 4.08 \\
512 & $2.88\times 10^{-8}$ & 2.98 & $2.86\times 10^{-8}$ & 2.99 & $3.57\times 10^{-11}$ & 4.08 & $3.52\times 10^{-11}$ & 4.07 \\
1024 & $3.61\times 10^{-9}$ & 2.99 & $3.60\times 10^{-9}$ & 2.99 & $2.18\times 10^{-12}$ & 4.03 & $2.16\times 10^{-12}$ & 4.02 \\
\hline
\end{tabular}
\end{table}

\subsubsection{Burgers' equation: Riemann problems}
\label{section:burgersRiemann1D}
\begin{figure}[htbp]
	\centering
	\includegraphics[width=\linewidth]{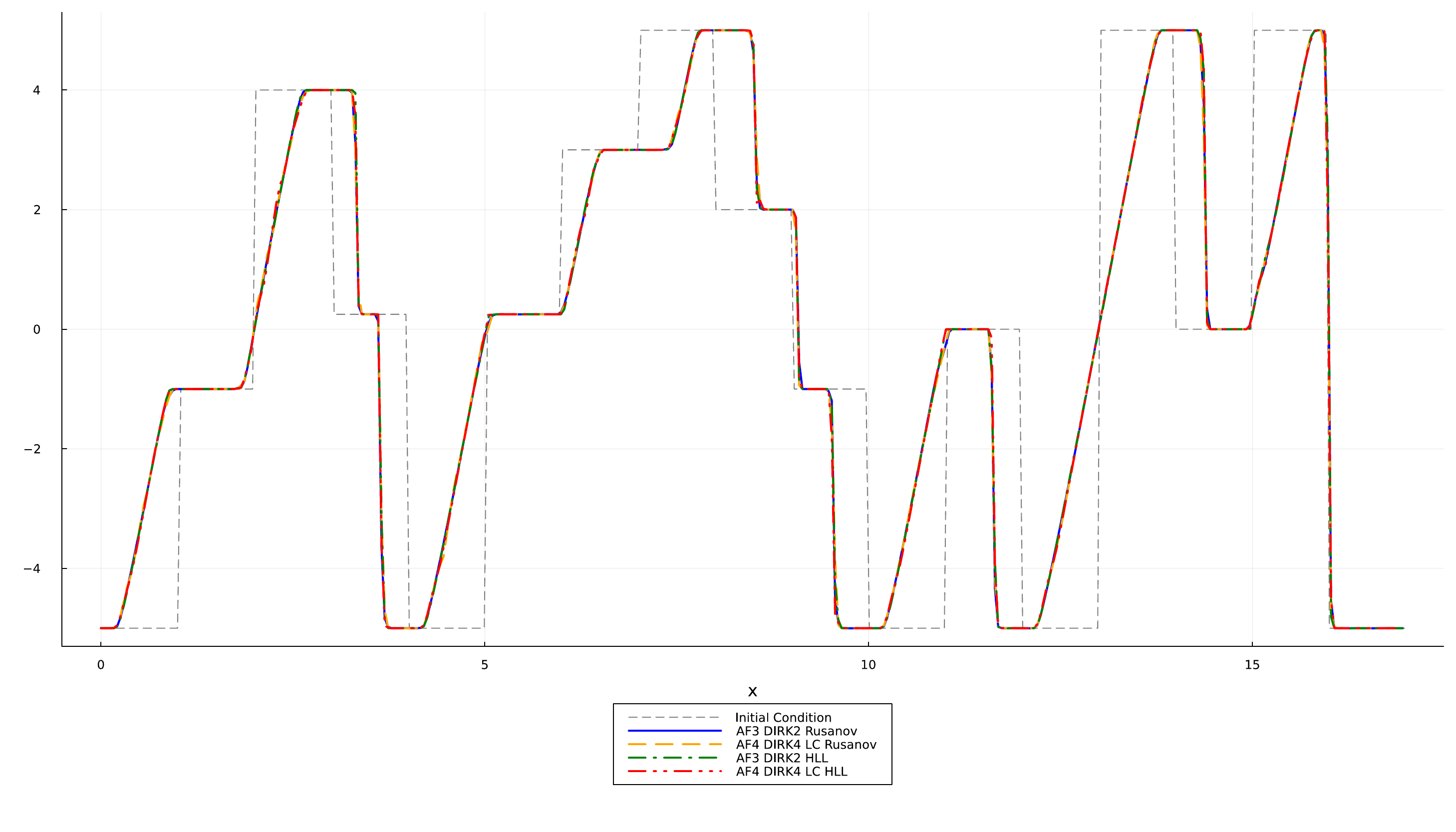}
    \caption{Solution to Burgers' equation at $t=0.15$ with \(400\) grid cells and CFL \(0.8\).
    A posteriori limiting of the averages and the point values is used.
    The point values are plotted.}
	\label{fig:BurgersRiemann}
\end{figure}

We demonstrate the limiting strategy on several Riemann problems for Burgers' equation, $\partial_t u+\partial_x\left(\frac{u^2}{2}\right)=0$. The initial condition (from \cite{barsukow2021}) is plotted as a dashed line in Figure \ref{fig:BurgersRiemann} and contains discontinuities that generate shocks and rarefactions. The domain is \(\left[0, 17\right]\), which we discretize using \(400\) grid cells. We set the final time to \(0.15\) and the CFL number to \(0.8\). The results are plotted in Figure \ref{fig:BurgersRiemann}. At the plotted scale, the four methods produce nearly identical profiles, resolving both shocks and rarefaction waves without visible oscillations. As reported in \cite{barsukow2021,duan2025} for other Active Flux methods, without limiting our new Active Flux methods may produce wrong solutions in transonic situations. We observed this behaviour in particular for the fourth-order method using the HLL-type evolution operator. MOOD thus acts as a classical limiter by detecting oscillations and suppressing them with the parachute scheme, and also as an entropy fix on transonic rarefactions. 

\subsection{Two-dimensional test cases}
\label{section:numerical2D}
In this section, we present several numerical examples to illustrate the performance of the new \ROVM{} and \GACMachCone{4} evolution operators. All simulations are performed with a constant kinetic CFL, see Section \ref{section:stabilityDiscussion}. For reference, we also provide the corresponding initial physical CFL value \(\mathrm{CFL}_{\mathrm{ac}} + \mathrm{CFL}_{\mathrm{adv}}\), see Equations \ref{eq:CFLDefinitions} and \eqref{eq:advectiveCFLDef}.

\subsubsection{Convergence study}
\label{section:convergence2D}

\begin{figure}[htbp]
	\centering
	\begin{subfigure}{0.49\textwidth}
        \centering
        \includegraphics[width=\linewidth]{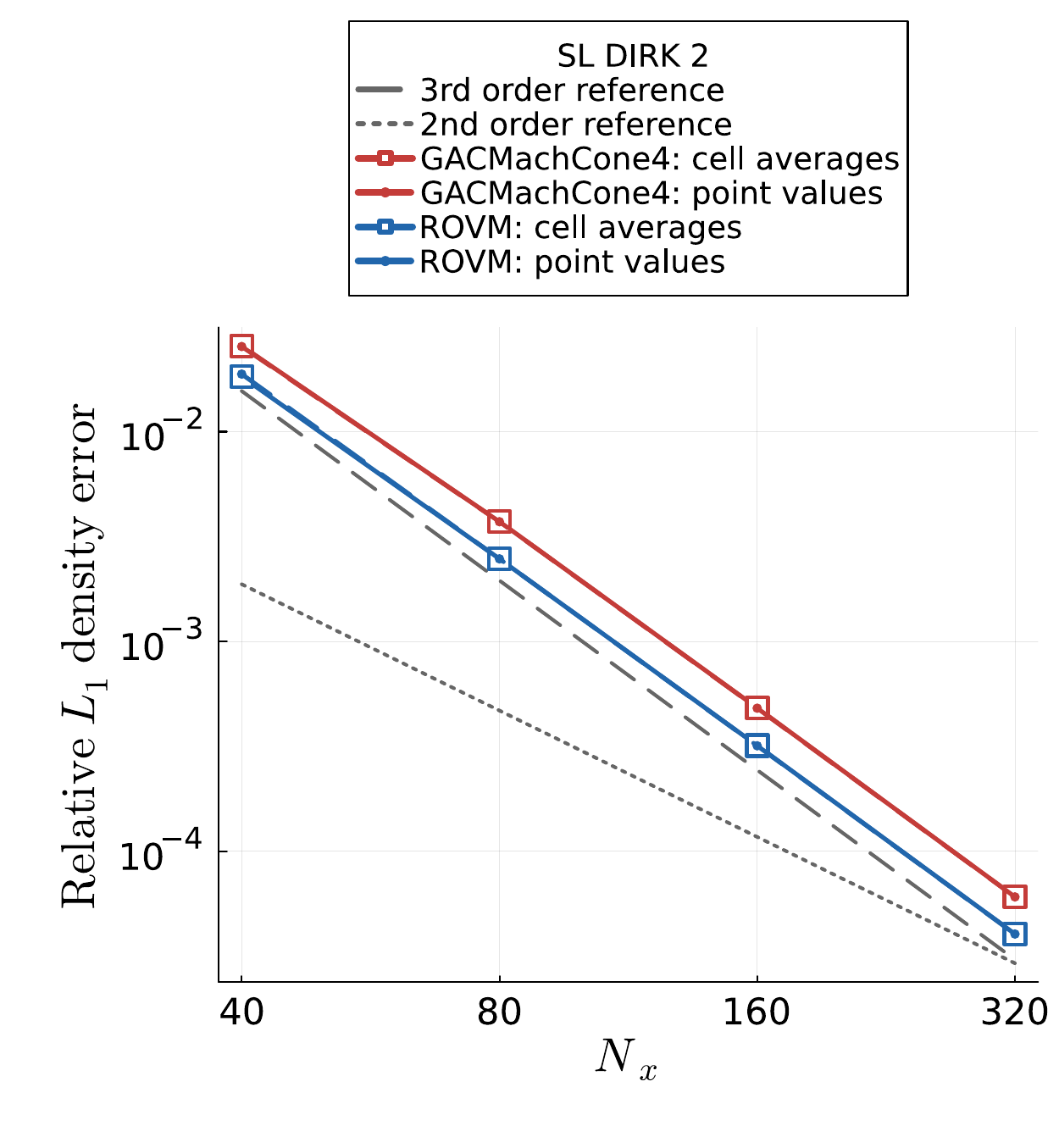}
        \caption{Contact wave. }
        \label{fig:convergence2dA}
	\end{subfigure}
	\begin{subfigure}{0.49\textwidth}
		\centering
		\includegraphics[width=\linewidth]{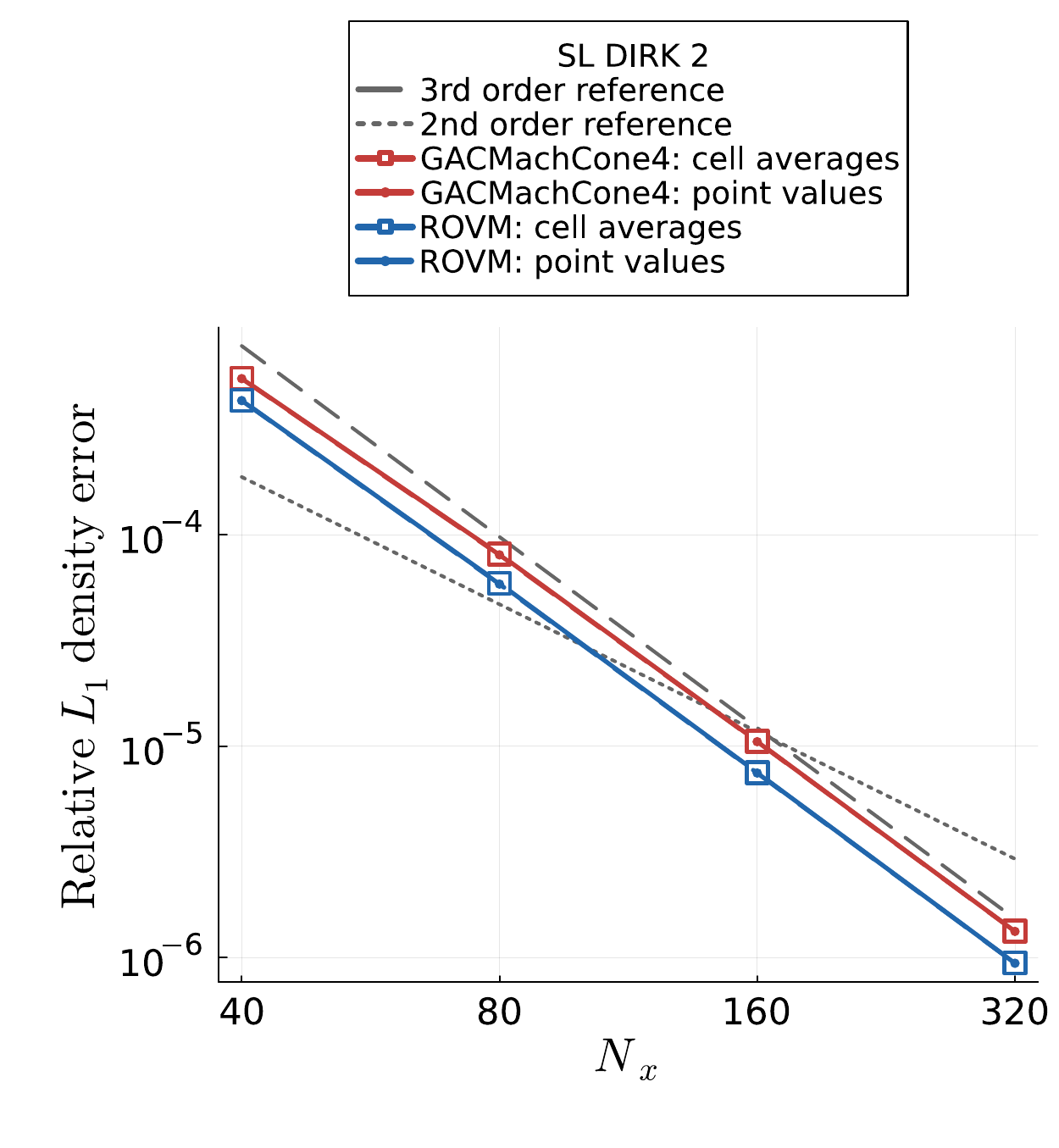}
		\caption{Moving vortex. }
		\label{fig:convergence2dB}
	\end{subfigure}
    \caption{The relative \(L_1\) error of the density for the two test cases described in Section \ref{section:convergence2D}. In both cases, the kinetic CFL number is fixed to \(0.1\) and we use a grid of \(N_x^2\) grid points. }
    \label{fig:convergence2D}
\end{figure}

\underline{Contact wave}: \\
We consider a convergence test case for the Euler equations from \cite[Example 6.2]{chudzik2024}. The initial condition is \begin{align}
    \rho(0,\mathbf{x}) &= \frac{5}{2}\exp\left(-40\left[(x-x_0)^2+(y-y_0)^2\right]\right)+\frac{1}{10}, \qquad x_0=y_0=-0.31, \\
    v_x(0,\mathbf{x}) &= 1, \\
    v_y(0,\mathbf{x}) &= 1, \\
    p(0,\mathbf{x}) &= 1.
\end{align} On the domain \( [-1, 1] \times [-1, 1] \) with double periodic boundary conditions, the Euler equations advect the initial density profile along the diagonal with velocity \((1, 1)^\top\). We perform simulations up to time \(t = 2\) such that the exact solution is given by the initial condition, and fix the kinetic CFL numbers to \(0.1\). The \(L_1\) error of the density relative to the initial density is plotted in Figure \ref{fig:convergence2dA}. We observe third-order convergence of the density.

\underline{Moving vortex}: \\
We perform a convergence test from \cite[Example 3.3]{huWeightedEssentiallyNonoscillatory1999} for the isentropic Euler equations \( p = \rho^{\gamma_{\mathrm{gas}}}\). The initial condition is
\begin{align}
    \begin{pmatrix}v_x(0,\mathbf{x})\\v_y(0,\mathbf{x})\end{pmatrix}
    &= \begin{pmatrix}1\\1\end{pmatrix}
    +\frac{\Gamma}{2\pi}\exp\left(\frac{1-r^2}{2}\right)\begin{pmatrix}-(y-5)\\x-5\end{pmatrix}, \\
    T(0,\mathbf{x}) := \frac{p(0,\mathbf{x})}{\rho(0,\mathbf{x})}
    &= 1-\frac{(\gamma_{\mathrm{gas}}-1)\Gamma^2}{8\gamma_{\mathrm{gas}}\pi^2}\exp(1-r^2), \\
    r &:= \sqrt{(x-5)^2+(y-5)^2}, \qquad \Gamma=5,
\end{align} on the domain \([0, 10] \times [0, 10]\) with double periodic boundary conditions. As before, the solution is advected along the diagonal, however, in this test the pressure is not constant. The relative \(L_1\) error of the density is plotted in Figure \ref{fig:convergence2dB}. We observe third-order convergence for both methods. 

\subsubsection{Riemann problems and shock tubes}
\label{section:riemann2D}
\begin{figure}[htbp]
    \centering
    \begin{subfigure}{0.49\textwidth}
        \centering
        \includegraphics[width=\linewidth]{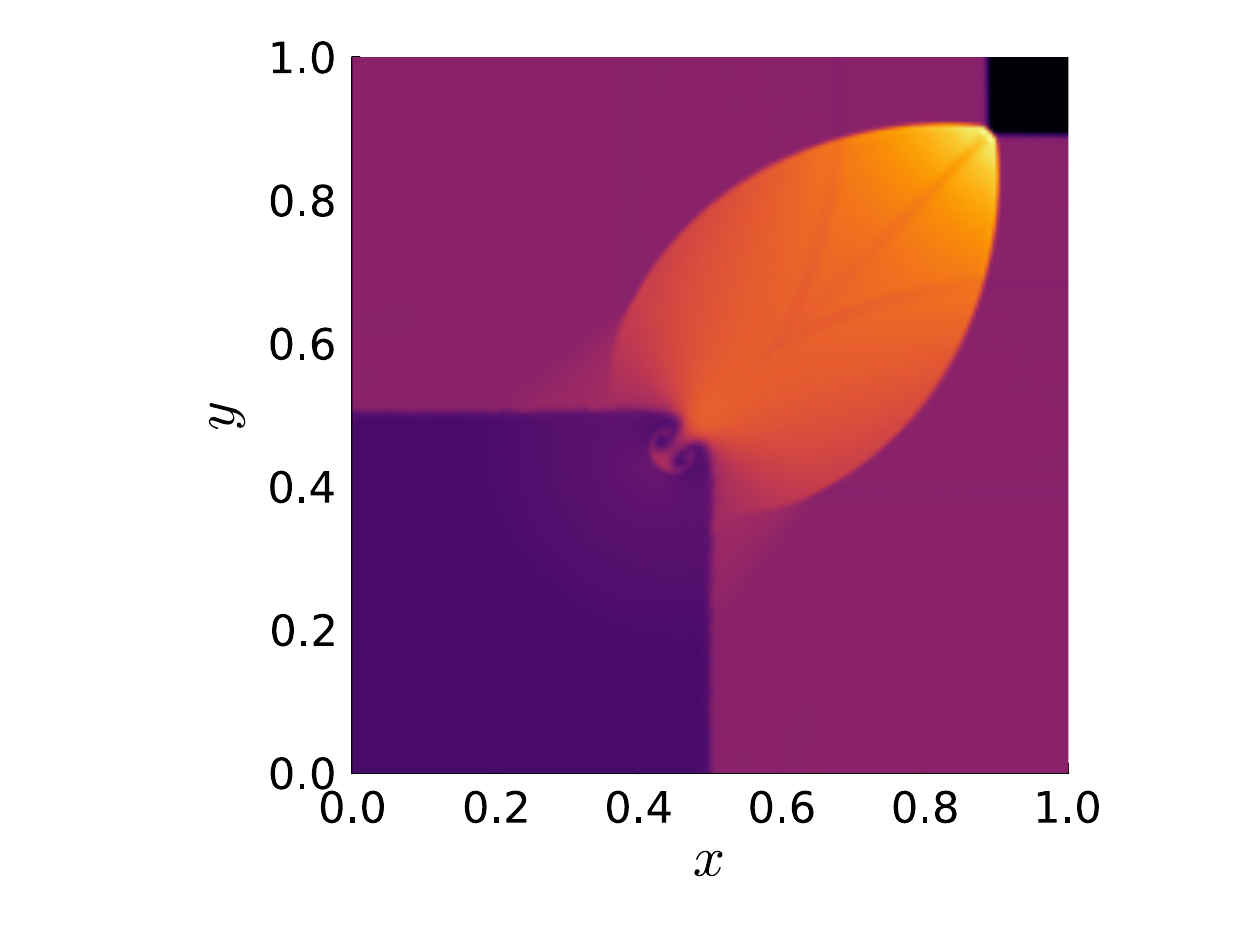}
        \caption{\ROVM{}: density.}
    \end{subfigure}
    \hfill
    \begin{subfigure}{0.49\textwidth}
        \centering
        \includegraphics[width=\linewidth]{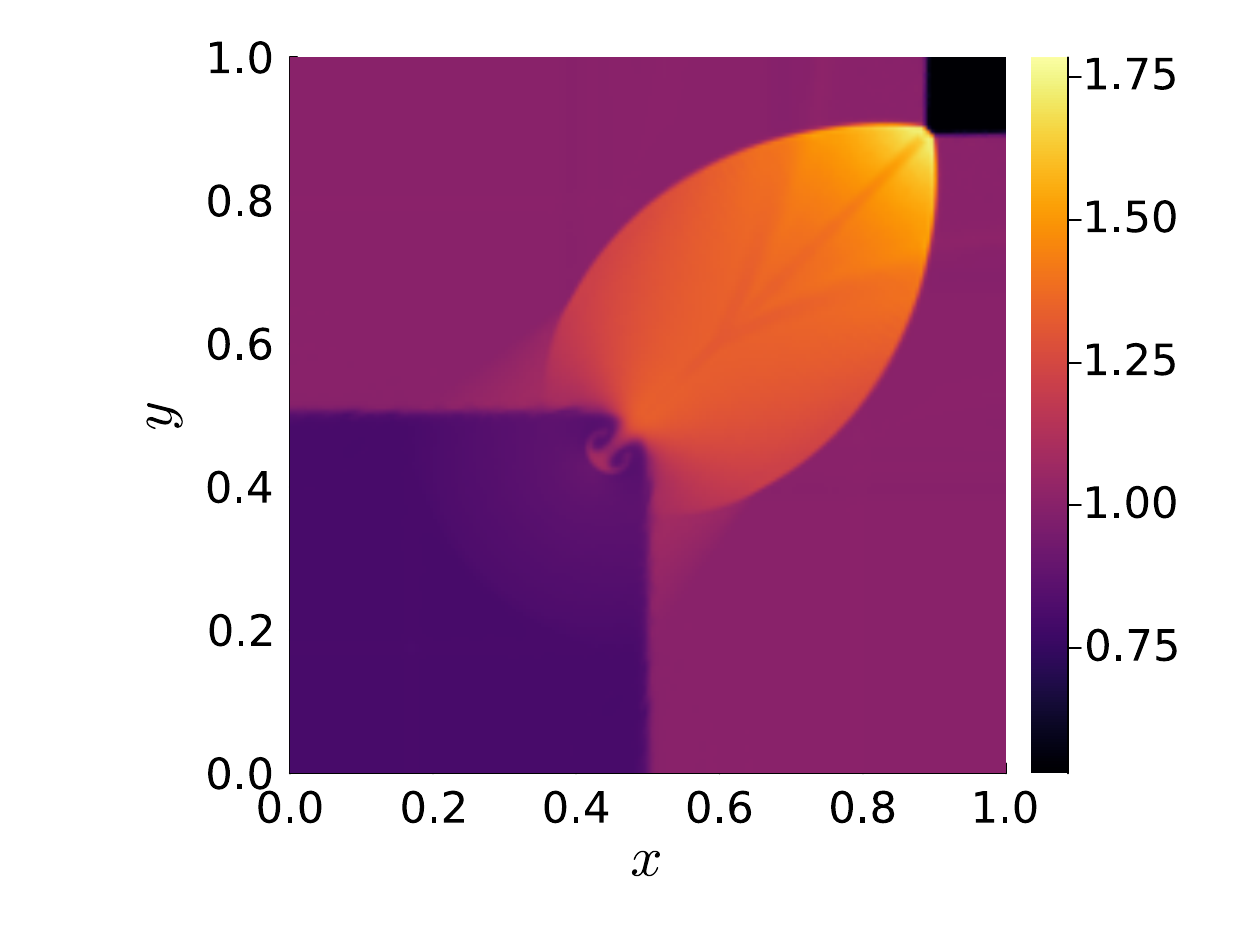}
        \caption{\GACMachCone{4}: density.}
    \end{subfigure}

    \medskip
    \begin{subfigure}{0.49\textwidth}
        \centering
        \includegraphics[width=\linewidth]{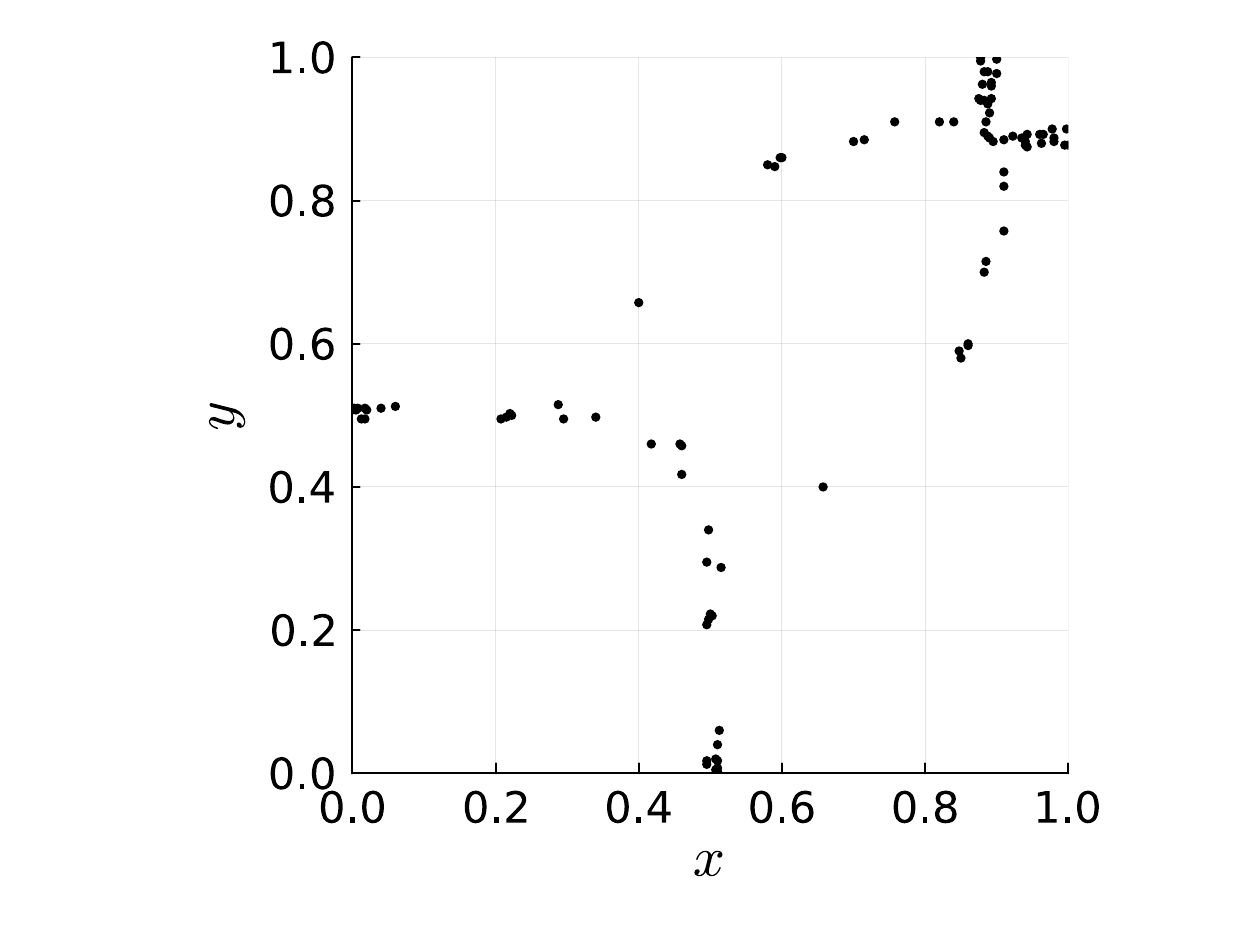}
        \caption{\ROVM{}: MOOD activation.}
    \end{subfigure}
    \hfill
    \begin{subfigure}{0.49\textwidth}
        \centering
        \includegraphics[width=\linewidth]{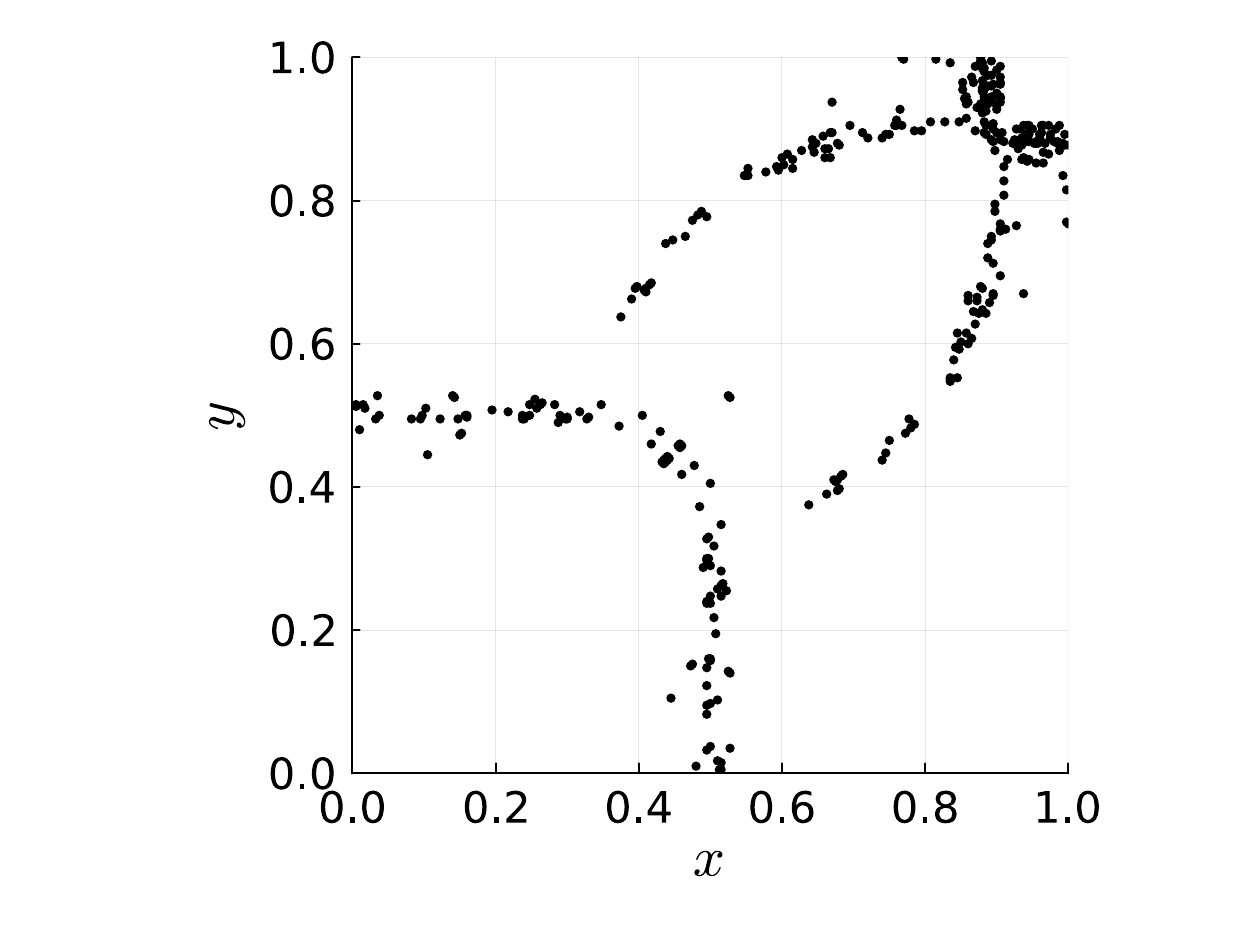}
        \caption{\GACMachCone{4}: MOOD activation.}
    \end{subfigure}
    \caption{Configuration 12 of the two-dimensional Euler Riemann problem at $t=0.25$ on a $200\times200$ grid.
    Top row: density plotted using cell-average values. Bottom row: MOOD activation in the final time step, with active locations shown in black.
    The kinetic CFL numbers are $0.12$ for \ROVM{} (left column) and $0.5$ for \GACMachCone{4} (right column).}
    \label{fig:riemannEuler}
\end{figure}

We perform a simulation of a multi-dimensional Riemann problem (\cite[Configuration 12]{laxSolutionTwoDimensionalRiemann1998}) to assess the performance of the limiting strategy in the presence complex wave structures. The initial data are \begin{align}
    (\rho,v_x,v_y,p)(0,\mathbf{x}) &= \begin{cases}
        (0.5313,0,0,0.4), & x \geq 0.5,\quad y \geq 0.5, \\
        (1,0.7276,0,1), & x < 0.5,\quad y \geq 0.5, \\
        (0.8,0,0,1), & x < 0.5,\quad y < 0.5, \\
        (1,0,0.7276,1), & x \geq 0.5,\quad y < 0.5,
    \end{cases}
\end{align}
on the domain $[0,1]^2$. We use \(N_x = N_y = 200 \) discretisation points in both space directions. Ghost cells are used to enforce a zero-gradient boundary: cell averages and point values are copied from the corresponding degrees of freedom inside the domain. The simulations are performed up to time \(t = 0.25\). The \ROVM{} and \GACMachCone{4} models use kinetic CFL values \(0.12\) and \(0.5\) respectively. At the initial time, these kinetic CFL numbers correspond to the physical CFL numbers \(0.07\) and \(0.17\). The density at final time and the locations where MOOD is active are plotted in Figure \ref{fig:riemannEuler}. Both methods produce similar results. The \GACMachCone{4} method produces more MOOD events than the \ROVM{}. In all cases, the MOOD events are limited to the region around the shock, from which we conclude the MOOD criterion works as intended. 

\subsubsection{Kelvin--Helmholtz instability}
\label{section:kelvinHelmholtz}
\begin{figure}[htbp]
    \centering
    \begin{subfigure}{0.49\textwidth}
        \centering
        \includegraphics[width=\linewidth]{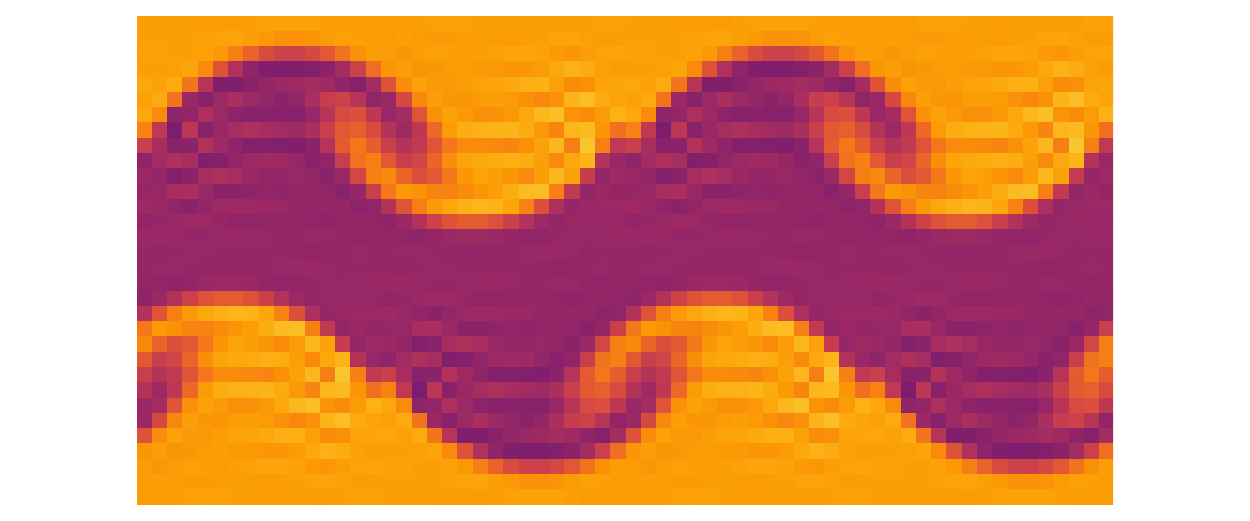}
        \caption{\ROVM{}, $N_y=32$.}
    \end{subfigure}
    \hfill
    \begin{subfigure}{0.49\textwidth}
        \centering
        \includegraphics[width=\linewidth]{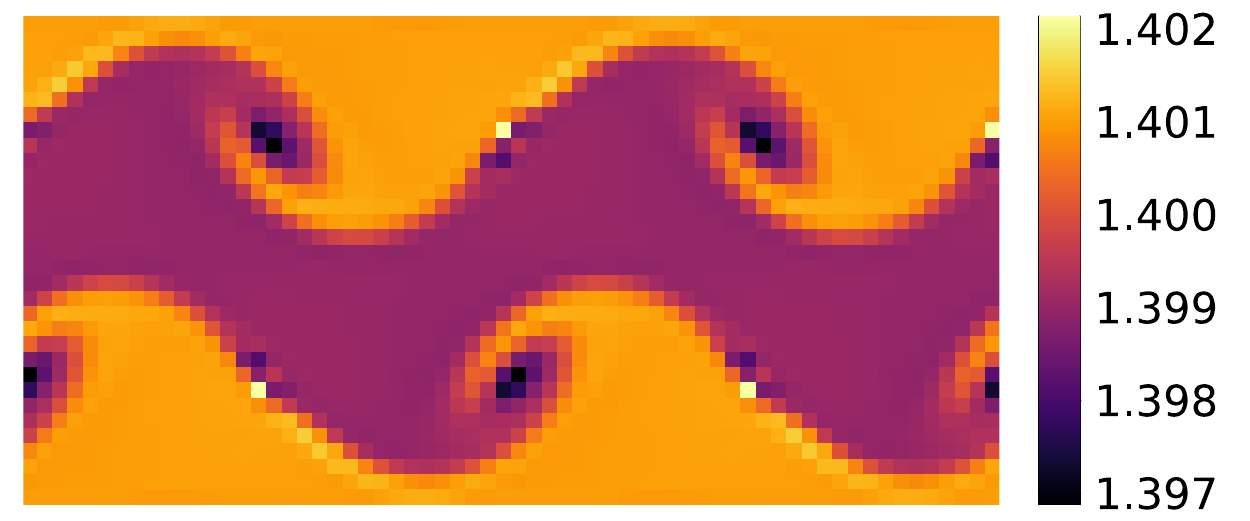}
        \caption{\GACMachCone{4}, $N_y=32$.}
    \end{subfigure}

    \medskip
    \begin{subfigure}{0.49\textwidth}
        \centering
        \includegraphics[width=\linewidth]{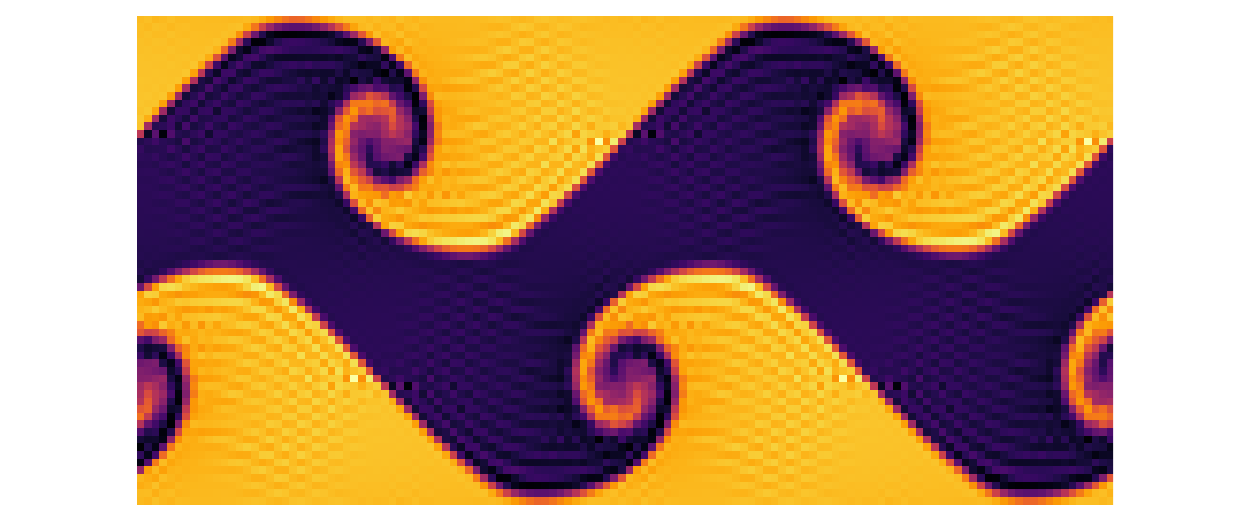}
        \caption{\ROVM{}, $N_y=64$.}
    \end{subfigure}
    \hfill
    \begin{subfigure}{0.49\textwidth}
        \centering
        \includegraphics[width=\linewidth]{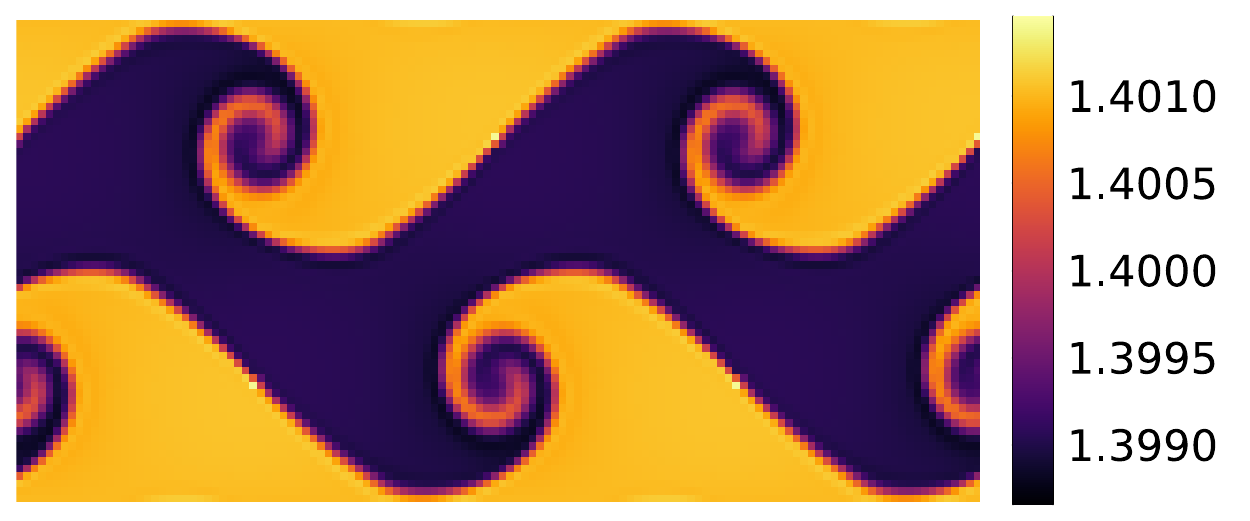}
        \caption{\GACMachCone{4}, $N_y=64$.}
    \end{subfigure}

    \medskip
    \begin{subfigure}{0.49\textwidth}
        \centering
        \includegraphics[width=\linewidth]{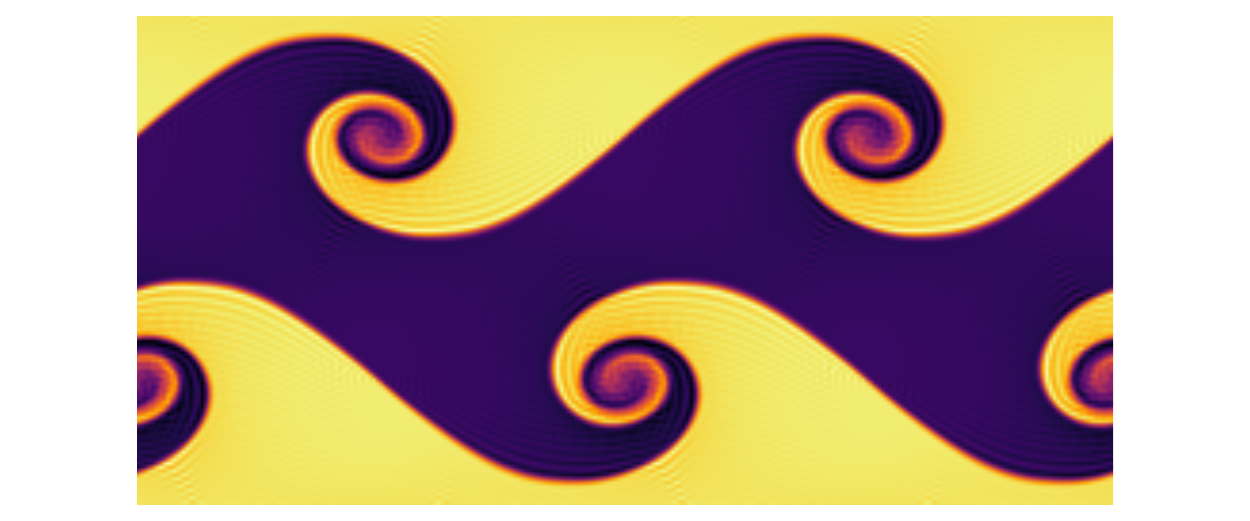}
        \caption{\ROVM{}, $N_y=128$.}
    \end{subfigure}
    \hfill
    \begin{subfigure}{0.49\textwidth}
        \centering
        \includegraphics[width=\linewidth]{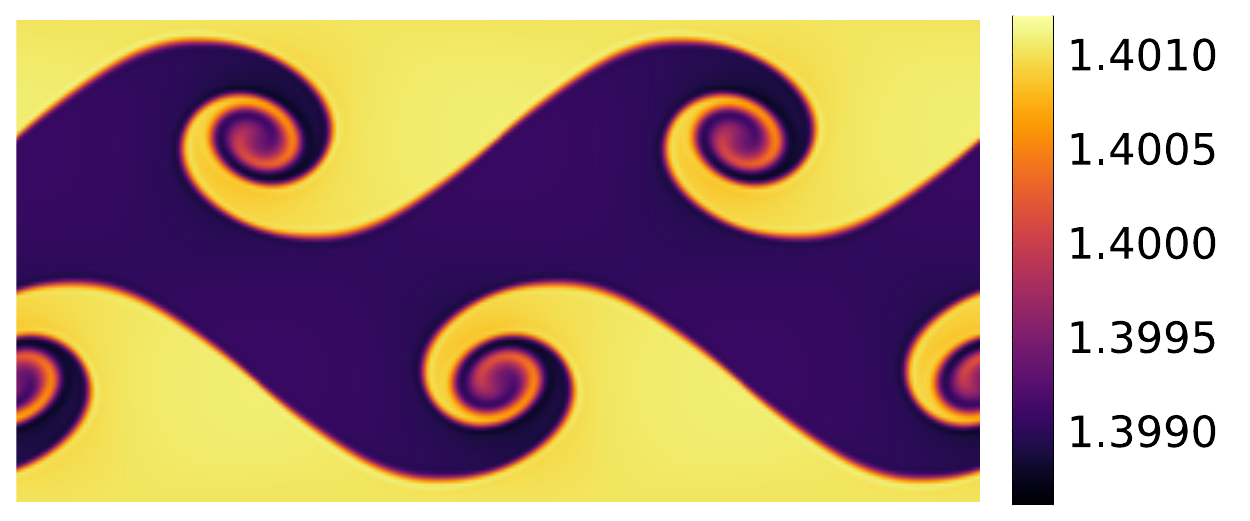}
        \caption{\GACMachCone{4}, $N_y=128$.}
    \end{subfigure}
    \caption{Density plotted using cell-average values for the Kelvin--Helmholtz instability at $t=0.8/M=80$.
    \ROVM{} (left column) and \GACMachCone{4} (right column) use kinetic CFL numbers $0.12$ and $0.5$, respectively.
    From top to bottom, $N_y=32,64,128$, with $N_x=2N_y$. Each row shares the color scale shown on the right.}
    \label{fig:kelvinHelmholtz}
\end{figure}

We consider the two-dimensional Euler equations with initial data \begin{align}
    \rho(0,\mathbf{x}) &= \gamma_{\mathrm{gas}}+R\bigl(1-2\eta(y)\bigr), \\
    v_x(0,\mathbf{x}) &= M\bigl(1-2\eta(y)\bigr), \\
    v_y(0,\mathbf{x}) &= \delta M\sin(2\pi x), \\
    p(0,\mathbf{x}) &= 1, \\
    \eta(y) &= \begin{cases}
        \frac{1}{2}\left[1+\sin\left(16\pi\left(y+\frac{1}{4}\right)\right)\right], & -\frac{9}{32} \leq y < -\frac{7}{32}, \\
        1, & -\frac{7}{32} \leq y \leq \frac{7}{32}, \\
        \frac{1}{2}\left[1-\sin\left(16\pi\left(y-\frac{1}{4}\right)\right)\right], & \frac{7}{32} < y < \frac{9}{32}, \\
        0, & \text{otherwise},
    \end{cases}
\end{align}
with the adiabatic index $\gamma_{\mathrm{gas}}=1.4$, the perturbation parameter $R=10^{-3}$, a parameter governing the Mach number $M=0.01$, and the perturbation parameter $\delta=0.1$. The domain is $[0,2]\times[-1/2,1/2]$, with periodic boundary conditions. The initially smooth shear layer becomes unstable and rolls up into vortices. We perform the simulation with CFL numbers 0.12 and 0.5 for the \ROVM{} and \GACMachCone{4} methods, respectively, up to time \(0.8/M\). At the initial time, these kinetic CFL numbers correspond to the physical CFL numbers \(0.06\) and \(0.25\). The results for three different grid resolutions are  plotted in Figure \ref{fig:kelvinHelmholtz}. Even for coarse grids, the method is able to capture the vortices. On the coarsest grids, we observe small numerical artifacts on the interface away from the vortex. These artifacts disappear upon mesh refinement. We note that the vortex does not have the same `bulge' as in \cite{barsukow2025}. For a comparison with other methods, see \cite{leidiPerformanceHighorderGodunovtype2024}. 

\subsubsection{Mach 3 forward-facing step}
\label{section:mach3Step}
\begin{figure}[htbp]
    \centering
    \begin{subfigure}{0.49\textwidth}
        \centering
        \includegraphics[width=\linewidth]{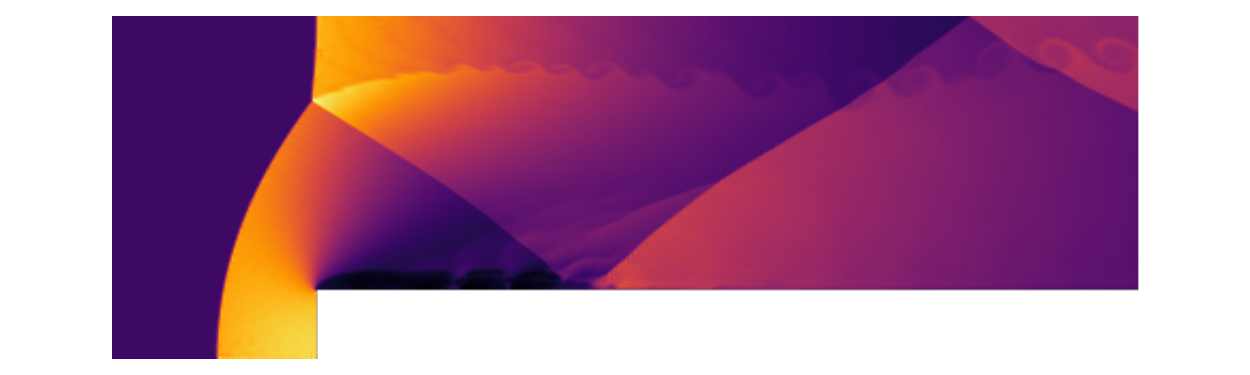}
        \caption{\ROVM{}.}
    \end{subfigure}
    \hfill
    \begin{subfigure}{0.49\textwidth}
        \centering
        \includegraphics[width=\linewidth]{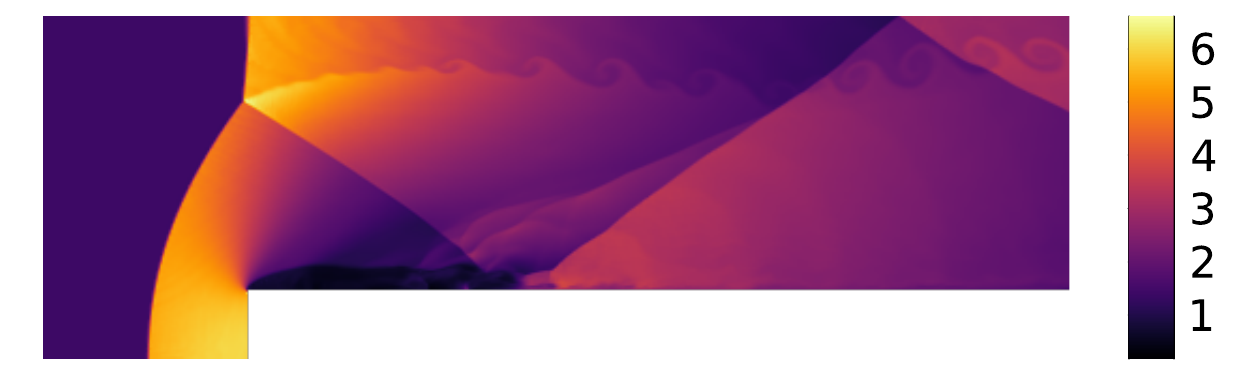}
        \caption{\GACMachCone{4}.}
    \end{subfigure}
    \caption{Cell-average density for the Mach 3 forward-facing step at $t=4$ on a $480\times160$ grid.
    \ROVM{} (left) and \GACMachCone{4} (right) use kinetic CFL numbers $0.12$ and $0.5$, respectively. The shared color scale is shown on the right.}
    \label{fig:mach3Step}
\end{figure}

As a final test case, we consider the Mach 3 forward-facing step \cite{woodwardNumericalSimulationTwodimensional1984,duan2025}. The computational domain is \( [0, 3] \times [0, 1] \). We place a forward-facing step of height 0.2 from \(x = 0.6\) to \(x = 3\). Initially, the domain is filled with a horizontal Mach 3 flow moving to the right, \( \left(\rho, v_x, v_y, p\right) = \left(1.4, 3, 0, 1\right)\). Inflow and zero-gradient extrapolation boundary conditions are imposed at the left and right boundaries of the domain, respectively. At the other boundaries, reflective boundaries are imposed. The reflective boundaries are implemented by filling the ghost cell with the associated value inside the domain, and negating the normal component of the velocity, see \cite[Section 4.3]{chudzik2025} for more details. We do not need to use any special treatment of the corner at the step. We perform the simulation up to time \(t = 4.0\) using the \ROVM{} and \GACMachCone{4} methods (with limiting) with kinetic CFL numbers \(0.12\) and \(0.5\), respectively. The corresponding initial physical CFL numbers are \(0.095\) and \(0.1\). The average value of the density in each cell is plotted in Figure \ref{fig:mach3Step}. Our scheme is able to capture the bow shock in front of the step, the Kelvin–Helmholtz roll-ups originating from the triple point, and the other main features of the flow. However, immediately above the step surface, both methods exhibit a low-density region consistent with the numerical entropy layer generated by unphysical entropy production near the sharp corner, as discussed in \cite{greenshields_implementation_2010}.

\section{Conclusion and outlook}
\label{section:conclusion}
We developed a framework for constructing new evolution operators for Active Flux methods for nonlinear hyperbolic systems of PDEs in multiple space dimensions. The construction combines two ingredients: a discrete kinetic relaxation model and a DIRK time discretisation in Shu--Osher form. Applying the DIRK scheme to the semi-Lagrangian relaxation model and taking the relaxation time to zero yields an explicit recursion for macroscopic point values. The resulting evolution operator thus consists of several evaluations of the data at the previous time step. It can be visualized as a tree structure that propagates information along discrete kinetic velocities through nonlinear state maps. As for traditional iterative evolution operators, the recursive nature does not generally imply a stencil larger than the adjacent cells.

The first ingredient, the discrete kinetic model, determines the propagation velocities and nonlinear state maps. In one space dimension, we present symmetric and asymmetric two-velocity models. The resulting nonlinear state maps are the LLF and HLL intermediate states evaluated using reconstructed values at selected points in the adjacent cells. In two space dimensions, we use existing discrete kinetic schemes such as the Diagonal Relaxation Method (\DRM{}) \cite{natalini1998}, Orthogonal Velocity Method (\OVM{}) \cite{natalini1998} and a Rotated Orthogonal Velocity Method (\ROVM{}) \cite{arun2013}. We additionally propose new discrete kinetic schemes for the Euler equations, which we refer to as Mach cone models. These discrete kinetic schemes choose velocities that lie on a circle centered at the local fluid velocity with radius twice the sound speed. In the central Mach cone model, we use an additional central velocity along which we transport the entropy-mode variable of the linearized Euler equations. The radial characteristics then transport the remaining acoustic and vortical modes. We thereby obtain a splitting approach reminiscent of advective-acoustic subsystem splitting that was first proposed in \cite{eymannMultidimensionalActiveFlux2013} and is widely used in existing Active Flux methods \cite{chudzik2025,barsukowActiveFluxMethod2025,helzelFullyDiscreteActive2026}.

The second ingredient, the DIRK scheme, determines the stage times and the recursive combination of these state maps. The classical two-stage, second-order DIRK method provides an evolution operator for a third-order Active Flux method. For fourth-order Active Flux in one dimension, the DIRK method must satisfy an additional order condition to retain its order as the relaxation time tends to zero \cite{ding2023}. In addition, we highlight the importance of increasing stage times, which prevents the recursive characteristic tracing from enlarging the characteristic footprint. To this end, we propose a new four-stage, third-order asymptotically accurate DIRK method with increasing, equidistant stage times. The resulting evolution operator requires fewer evaluations of the reconstruction than evolution operators based on existing DIRK schemes of the same order. 

To study the stability of the fully discrete Active Flux schemes, we perform a linear stability analysis. In one space dimension, all our evolution operators for the linear advection equation reduce to the exact evolution operator. The stability analysis thus recovers the known stability limit CFL \(\leq 1\) for the third-order Active Flux scheme. We find a stability limit of approximately $0.84$ for the fourth-order method. In two space dimensions, we perform a stability analysis for the scalar advection equation, linear acoustics equations, and the linearized Euler equations. For the linearized Euler equations, we observe that the Active Flux method based on the grid-aligned Mach cone model with central velocity has a larger stability region than the same method without central velocity. We thus find that including physically relevant information in the discrete kinetic scheme yields an Active Flux method with a larger stability region.

For discontinuous solutions, we apply a posteriori MOOD limiting to point values and cell averages, replacing inadmissible candidates with lower-order, bounds-preserving alternatives. Smooth Euler tests recover third- and fourth-order accuracy in one space dimension and third-order accuracy in two space dimensions. The Burgers and multidimensional Euler experiments illustrate the ability of the limited schemes to capture shocks, rarefactions, and vortical structures.

Similarly to the proposed evolution operators, existing evolution operators based on advective-acoustic subsystem splitting \cite{chudzik2025,barsukowActiveFluxMethod2025,helzelFullyDiscreteActive2026} are physically interpretable and have compact stencils. Their Mach cones have radius $c$, compared with the radius $2c$ required by the stability condition for the discrete kinetic model considered here. However, whereas existing methods based on advective-acoustic subsystem splitting are specific to the Euler equations and currently achieve at most third order, our approach is applicable to general hyperbolic equations. Importantly, extensions to higher orders can be achieved in a systematic way using higher-order, asymptotically accurate DIRK schemes as building blocks in the evolution operator.

The proposed evolution operators share some traits with semi-discrete Active Flux schemes \cite{abgrallSemidiscreteActiveFlux2025,duan2025}. Both approaches are applicable to general hyperbolic equations, extendable to higher orders, and based on Runge-Kutta schemes. The use of Runge-Kutta schemes is very different though. In semi-discrete Active Flux methods, the Runge-Kutta method is used to update the entire scheme and increases the effective stencil size. In our case, the DIRK scheme is a building block of the evolution operator. As long as its stage times are increasing and in $[0,1]$, the recursive construction does not enlarge the stencil beyond the kinetic characteristic footprint. The stencil of the resulting Active Flux method only involves the adjacent cells, and the method is fully explicit.

In future work, we intend to improve the Mach cone models for their use as evolution operators in Active Flux. In particular, we aim to investigate the Bouchut condition for the central Mach cone models, as well as the remaining orientation-dependent instabilities.

\textbf{Acknowledgments: } This work was supported by the European Union’s Framework Program for Research and Innovation Horizon Europe under the Marie~Skłodowska-Curie Doctoral Networks action (HORIZON-MSCA-2021-DN-01), Grant Agreement No.~101072546 (DATAHYKING). The authors would like to thank Tommaso Tenna, Axel Klar and Giovanni Samaey for the helpful discussions on discrete kinetic schemes.

\textbf{Data availability statement: } The code used to generate the results presented in this study is available upon request from the corresponding author.

\newpage
\printbibliography

@article{pareschiImplicitExplicitRunge2005,
	title = {Implicit–{Explicit} {Runge}–{Kutta} {Schemes} and {Applications} to {Hyperbolic} {Systems} with {Relaxation}},
	volume = {25},
	issn = {0885-7474, 1573-7691},
	url = {https://link.springer.com/10.1007/s10915-004-4636-4},
	doi = {10.1007/s10915-004-4636-4},
	language = {en},
	number = {1},
	urldate = {2023-10-19},
	journal = {Journal of Scientific Computing},
	author = {Pareschi, Lorenzo and Russo, Giovanni},
	month = oct,
	year = {2005},
	pages = {129--155},
}

@book{cercignaniBoltzmannEquationIts1988,
	address = {New York, NY},
	series = {Applied {Mathematical} {Sciences}},
	title = {The {Boltzmann} {Equation} and {Its} {Applications}},
	volume = {67},
	isbn = {978-1-4612-6995-3 978-1-4612-1039-9},
	url = {https://link.springer.com/10.1007/978-1-4612-1039-9},
	doi = {10.1007/978-1-4612-1039-9},
	language = {en},
	urldate = {2023-10-13},
	publisher = {Springer New York},
	author = {Cercignani, Carlo},
	editor = {John, F. and Marsden, J. E. and Sirovich, L.},
	year = {1988},
}

@article{ascherImplicitexplicitRungeKuttaMethods1997,
	title = {Implicit-explicit {Runge}-{Kutta} methods for time-dependent partial differential equations},
	volume = {25},
	issn = {01689274},
	url = {https://linkinghub.elsevier.com/retrieve/pii/S0168927497000561},
	doi = {10.1016/S0168-9274(97)00056-1},
	language = {en},
	number = {2-3},
	urldate = {2023-10-16},
	journal = {Applied Numerical Mathematics},
	author = {Ascher, Uri M. and Ruuth, Steven J. and Spiteri, Raymond J.},
	month = nov,
	year = {1997},
	pages = {151--167},
}

@article{clainHighorderFiniteVolume2011,
	title = {A high-order finite volume method for systems of conservation laws—{Multi}-dimensional {Optimal} {Order} {Detection} ({MOOD})},
	volume = {230},
	issn = {00219991},
	url = {https://linkinghub.elsevier.com/retrieve/pii/S002199911100115X},
	doi = {10.1016/j.jcp.2011.02.026},
	language = {en},
	number = {10},
	urldate = {2024-01-23},
	journal = {Journal of Computational Physics},
	author = {Clain, S. and Diot, S. and Loubère, R.},
	month = may,
	year = {2011},
	pages = {4028--4050},
}

@article{diotMultidimensionalOptimalOrder2013,
	title = {The {Multidimensional} {Optimal} {Order} {Detection} method in the three‐dimensional case: very high‐order finite volume method for hyperbolic systems},
	volume = {73},
	copyright = {http://onlinelibrary.wiley.com/termsAndConditions\#vor},
	issn = {0271-2091, 1097-0363},
	shorttitle = {The {Multidimensional} {Optimal} {Order} {Detection} method in the three‐dimensional case},
	url = {https://onlinelibrary.wiley.com/doi/10.1002/fld.3804},
	doi = {10.1002/fld.3804},
	language = {en},
	number = {4},
	urldate = {2024-10-09},
	journal = {International Journal for Numerical Methods in Fluids},
	author = {Diot, S. and Loubère, R. and Clain, S.},
	month = oct,
	year = {2013},
	pages = {362--392},
}

@article{bhatnagarModelCollisionProcesses1954,
	title = {A model for collision processes in gases. {I}. {Small} amplitude processes in charged and neutral one-component systems},
	volume = {94},
	issn = {0031-899X},
	url = {https://link.aps.org/doi/10.1103/PhysRev.94.511},
	doi = {10.1103/PhysRev.94.511},
	language = {en},
	number = {3},
	urldate = {2022-08-02},
	journal = {Physical Review},
	author = {Bhatnagar, P. L. and Gross, E. P. and Krook, M.},
	month = may,
	year = {1954},
	pages = {511--525},
}

@misc{santagati2011,
	title = {A {New} {Class} of {Conservative} {Large} {Time} {Step} {Methods} for the {BGK} {Models} of the {Boltzmann} {Equation}},
	url = {http://arxiv.org/abs/1103.5247},
	doi = {10.48550/arXiv.1103.5247},
	language = {en},
	urldate = {2025-04-30},
	publisher = {arXiv},
	author = {Santagati, Pietro and Russo, Giovanni},
	month = mar,
	year = {2011},
	note = {arXiv:1103.5247 [math]},
}

@inproceedings{eymannMultidimensionalActiveFlux2013,
	address = {San Diego, CA},
	title = {Multidimensional {Active} {Flux} {Schemes}},
	url = {https://arc.aiaa.org/doi/10.2514/6.2013-2940},
	doi = {10.2514/6.2013-2940},
	language = {en},
	urldate = {2026-05-07},
	booktitle = {21st {AIAA} {Computational} {Fluid} {Dynamics} {Conference}},
	publisher = {American Institute of Aeronautics and Astronautics},
	author = {Eymann, Timothy A. and Roe, Philip L.},
	month = jun,
	year = {2013},
}

@article{barsukow2021,
	title = {The {Active} {Flux} {Scheme} for {Nonlinear} {Problems}},
	volume = {86},
	issn = {0885-7474, 1573-7691},
	url = {http://link.springer.com/10.1007/s10915-020-01381-z},
	doi = {10.1007/s10915-020-01381-z},
	language = {en},
	number = {1},
	urldate = {2026-05-08},
	journal = {Journal of Scientific Computing},
	author = {Barsukow, Wasilij},
	month = jan,
	year = {2021},
	pages = {3},
}

@article{chudzik2024,
	title = {Active {Flux} {Methods} for {Hyperbolic} {Systems} {Using} the {Method} of {Bicharacteristics}},
	volume = {99},
	issn = {0885-7474, 1573-7691},
	url = {https://link.springer.com/10.1007/s10915-024-02462-z},
	doi = {10.1007/s10915-024-02462-z},
	language = {en},
	number = {1},
	urldate = {2026-05-08},
	journal = {Journal of Scientific Computing},
	author = {Chudzik, Erik and Helzel, Christiane and Lukáčová-Medvid’ová, Mária},
	month = apr,
	year = {2024},
	pages = {16},
}

@misc{barsukowActiveFluxMethod2025,
	title = {An {Active} {Flux} method for the {Euler} equations based on the exact acoustic evolution operator},
	copyright = {Creative Commons Attribution Non Commercial Share Alike 4.0 International},
	url = {https://arxiv.org/abs/2506.03291},
	doi = {10.48550/ARXIV.2506.03291},
	language = {en},
	urldate = {2026-05-08},
	publisher = {arXiv},
	author = {Barsukow, Wasilij},
	year = {2025},
	note = {Version Number: 1},
}

@article{jinRelaxationSchemesSystems1995a,
	title = {The relaxation schemes for systems of conservation laws in arbitrary space dimensions},
	volume = {48},
	issn = {0010-3640, 1097-0312},
	url = {https://onlinelibrary.wiley.com/doi/10.1002/cpa.3160480303},
	doi = {10.1002/cpa.3160480303},
	language = {en},
	number = {3},
	urldate = {2026-05-11},
	journal = {Communications on Pure and Applied Mathematics},
	author = {Jin, Shi and Xin, Zhouping},
	month = jan,
	year = {1995},
	pages = {235--276},
}

@article{abgrallSemidiscreteActiveFlux2025,
	title = {A {Semi}-discrete {Active} {Flux} {Method} for the {Euler} {Equations} on {Cartesian} {Grids}},
	volume = {102},
	issn = {0885-7474, 1573-7691},
	url = {https://link.springer.com/10.1007/s10915-024-02749-1},
	doi = {10.1007/s10915-024-02749-1},
	language = {en},
	number = {2},
	urldate = {2026-05-12},
	journal = {Journal of Scientific Computing},
	author = {Abgrall, Rémi and Barsukow, Wasilij and Klingenberg, Christian},
	month = feb,
	year = {2025},
	pages = {36},
}

@article{vanleerUltimateConservativeDifference1977,
	title = {Towards the ultimate conservative difference scheme. {IV}. {A} new approach to numerical convection},
	volume = {23},
	copyright = {https://www.elsevier.com/tdm/userlicense/1.0/},
	issn = {00219991},
	url = {https://linkinghub.elsevier.com/retrieve/pii/002199917790095X},
	doi = {10.1016/0021-9991(77)90095-X},
	language = {en},
	number = {3},
	urldate = {2026-05-12},
	journal = {Journal of Computational Physics},
	author = {Van Leer, Bram},
	month = mar,
	year = {1977},
	pages = {276--299},
}

@article{aregba-driolletDiscreteKineticSchemes2000,
	title = {Discrete {Kinetic} {Schemes} for {Multidimensional} {Systems} of {Conservation} {Laws}},
	volume = {37},
	issn = {0036-1429, 1095-7170},
	url = {http://epubs.siam.org/doi/10.1137/S0036142998343075},
	doi = {10.1137/S0036142998343075},
	language = {en},
	number = {6},
	urldate = {2026-06-05},
	journal = {SIAM Journal on Numerical Analysis},
	author = {Aregba-Driollet, Denise and Natalini, Roberto},
	month = jan,
	year = {2000},
	pages = {1973--2004},
}

@article{ding2023,
	title = {Accuracy and {Stability} {Analysis} of the {Semi}-{Lagrangian} {Method} for {Stiff} {Hyperbolic} {Relaxation} {Systems} and {Kinetic} {BGK} {Model}},
	volume = {21},
	issn = {1540-3459, 1540-3467},
	url = {https://epubs.siam.org/doi/10.1137/21M141871X},
	doi = {10.1137/21M141871X},
	language = {en},
	number = {1},
	urldate = {2026-06-11},
	journal = {Multiscale Modeling \& Simulation},
	author = {Ding, Mingchang and Qiu, Jing-Mei and Shu, Ruiwen},
	month = mar,
	year = {2023},
	pages = {143--167},
}

@article{dimarco2013,
	title = {Asymptotic {Preserving} {Implicit}-{Explicit} {Runge}--{Kutta} {Methods} for {Nonlinear} {Kinetic} {Equations}},
	volume = {51},
	issn = {0036-1429, 1095-7170},
	url = {http://epubs.siam.org/doi/10.1137/12087606X},
	doi = {10.1137/12087606X},
	language = {en},
	number = {2},
	urldate = {2026-06-12},
	journal = {SIAM Journal on Numerical Analysis},
	author = {Dimarco, Giacomo and Pareschi, Lorenzo},
	month = jan,
	year = {2013},
	pages = {1064--1087},
}

@article{abgrall2023,
	title = {Extensions of {Active} {Flux} to arbitrary order of accuracy},
	volume = {57},
	copyright = {https://creativecommons.org/licenses/by/4.0},
	issn = {2822-7840, 2804-7214},
	url = {https://www.esaim-m2an.org/10.1051/m2an/2023004},
	doi = {10.1051/m2an/2023004},
	language = {en},
	number = {2},
	urldate = {2026-06-29},
	journal = {ESAIM: Mathematical Modelling and Numerical Analysis},
	author = {Abgrall, Remi and Barsukow, Wasilij},
	month = mar,
	year = {2023},
	pages = {991--1027},
}

@book{bouchut2004,
	address = {Basel},
	series = {Frontiers in {Mathematics}},
	title = {Nonlinear {Stability} of {Finite} {Volume} {Methods} for {Hyperbolic} {Conservation} {Laws}},
	isbn = {978-3-7643-6665-0 978-3-7643-7792-2},
	doi = {10.1007/b93802},
	language = {en},
	publisher = {Birkhäuser},
	author = {Bouchut, François},
	year = {2004},
}

@article{arun2013,
	title = {A {Characteristics} {Based} {Genuinely} {Multidimensional} {Discrete} {Kinetic} {Scheme} for the {Euler} {Equations}},
	volume = {55},
	copyright = {http://www.springer.com/tdm},
	issn = {0885-7474, 1573-7691},
	url = {http://link.springer.com/10.1007/s10915-012-9623-6},
	doi = {10.1007/s10915-012-9623-6},
	language = {en},
	number = {1},
	urldate = {2026-07-29},
	journal = {Journal of Scientific Computing},
	author = {Arun, K. R. and Lukáčová-Medviďová, M.},
	month = apr,
	year = {2013},
	pages = {40--64},
}

@article{bouchut1999,
	title = {Construction of {BGK} {Models} with a {Family} of {Kinetic} {Entropies} for a {Given} {System} of {Conservation} {Laws}},
	volume = {95},
	copyright = {https://www.springernature.com/gp/researchers/text-and-data-mining},
	issn = {0022-4715, 1572-9613},
	url = {https://link.springer.com/10.1023/A:1004525427365},
	doi = {10.1023/A:1004525427365},
	language = {en},
	number = {1-2},
	urldate = {2026-07-29},
	journal = {Journal of Statistical Physics},
	author = {Bouchut, F.},
	month = apr,
	year = {1999},
	pages = {113--170},
}

@article{deshpande1986,
	address = {Langley},
	title = {A {Second}-{Order} {Accurate} {Kinetic}-{Theory}-{Based} {Method} for {Inviscid} {Compressible} {Flows}},
	language = {en},
	journal = {Technical Report 2613},
	publisher = {NASA},
	author = {Deshpande, Suresh M},
	year = {1986},
}

@article{perthameBoltzmannTypeSchemes1990,
	title = {Boltzmann {Type} {Schemes} for {Gas} {Dynamics} and the {Entropy} {Property}},
	volume = {27},
	issn = {0036-1429, 1095-7170},
	url = {http://epubs.siam.org/doi/10.1137/0727081},
	doi = {10.1137/0727081},
	language = {en},
	number = {6},
	urldate = {2026-07-30},
	journal = {SIAM Journal on Numerical Analysis},
	author = {Perthame, B.},
	month = dec,
	year = {1990},
	pages = {1405--1421},
}

@article{duan2025,
	title = {Active {Flux} {Methods} for {Hyperbolic} {Conservation} {Laws}—{Flux} {Vector} {Splitting} and {Bound}-{Preservation}},
	volume = {47},
	issn = {1064-8275, 1095-7197},
	url = {https://epubs.siam.org/doi/10.1137/24M1658887},
	doi = {10.1137/24M1658887},
	language = {en},
	number = {2},
	urldate = {2026-08-05},
	journal = {SIAM Journal on Scientific Computing},
	author = {Duan, Junming and Barsukow, Wasilij and Klingenberg, Christian},
	month = apr,
	year = {2025},
	pages = {A811--A837},
}

@misc{chudzik2025,
	title = {A {Fully} {Discrete} {Truly} {Multidimensional} {Active} {Flux} {Method} {For} {The} {Two}-{Dimensional} {Euler} {Equations}},
	copyright = {arXiv.org perpetual, non-exclusive license},
	url = {https://arxiv.org/abs/2508.06273},
	doi = {10.48550/ARXIV.2508.06273},
	urldate = {2026-08-06},
	publisher = {arXiv},
	author = {Chudzik, Erik and Helzel, Christiane and Porfetye, Amelie},
	year = {2025},
	note = {Version Number: 2},
}

@article{barsukow2019,
	title = {The {Active} {Flux} {Scheme} on {Cartesian} {Grids} and {Its} {Low} {Mach} {Number} {Limit}},
	volume = {81},
	issn = {0885-7474, 1573-7691},
	url = {http://link.springer.com/10.1007/s10915-019-01031-z},
	doi = {10.1007/s10915-019-01031-z},
	language = {en},
	number = {1},
	urldate = {2026-09-03},
	journal = {Journal of Scientific Computing},
	author = {Barsukow, Wasilij and Hohm, Jonathan and Klingenberg, Christian and Roe, Philip L.},
	month = oct,
	year = {2019},
	pages = {594--622},
}

@inproceedings{eymann2011,
	address = {Orlando, Florida},
	title = {Active {Flux} {Schemes}},
	isbn = {978-1-60086-950-1},
	url = {https://arc.aiaa.org/doi/10.2514/6.2011-382},
	doi = {10.2514/6.2011-382},
	language = {en},
	urldate = {2026-09-09},
	booktitle = {49th {AIAA} {Aerospace} {Sciences} {Meeting} including the {New} {Horizons} {Forum} and {Aerospace} {Exposition}},
	publisher = {American Institute of Aeronautics and Astronautics},
	author = {Eymann, Timothy and Roe, Philip},
	month = jan,
	year = {2011},
}

@misc{helzelFullyDiscreteActive2026,
	title = {Fully {Discrete} {Active} {Flux} {Methods} for the {Euler} {Equations}: {Exploring} {Different} {Reconstructions} and {New} {Multi}-{Dimensional} {Evolution} {Operators}},
	shorttitle = {Fully {Discrete} {Active} {Flux} {Methods} for the {Euler} {Equations}},
	url = {http://arxiv.org/abs/2609.34669},
	doi = {10.48550/arXiv.2609.34669},
	urldate = {2026-10-02},
	publisher = {arXiv},
	author = {Helzel, Christiane and Lukáčová-Medvid'ová, Mária and Porfetye, Amelie and Tang, Zhuyan},
	month = sep,
	year = {2026},
	note = {arXiv:2609.34669 [math.NA]},
}

@article{dumbserPosterioriSubcellLimiting2014,
	title = {A posteriori subcell limiting of the discontinuous {Galerkin} finite element method for hyperbolic conservation laws},
	volume = {278},
	issn = {00219991},
	url = {https://linkinghub.elsevier.com/retrieve/pii/S0021999114005555},
	doi = {10.1016/j.jcp.2014.08.009},
	language = {en},
	urldate = {2026-10-08},
	journal = {Journal of Computational Physics},
	author = {Dumbser, Michael and Zanotti, Olindo and Loubère, Raphaël and Diot, Steven},
	month = dec,
	year = {2014},
	pages = {47--75},
}

@article{laxSolutionTwoDimensionalRiemann1998,
	title = {Solution of {Two}-{Dimensional} {Riemann} {Problems} of {Gas} {Dynamics} by {Positive} {Schemes}},
	volume = {19},
	issn = {1064-8275, 1095-7197},
	url = {https://epubs.siam.org/doi/10.1137/S1064827595291819},
	doi = {10.1137/S1064827595291819},
	language = {en},
	number = {2},
	urldate = {2026-10-12},
	journal = {SIAM Journal on Scientific Computing},
	author = {Lax, Peter D. and Liu, Xu-Dong},
	month = jan,
	year = {1998},
	pages = {319--340},
}

@article{woodwardNumericalSimulationTwodimensional1984,
	title = {The numerical simulation of two-dimensional fluid flow with strong shocks},
	volume = {54},
	copyright = {https://www.elsevier.com/tdm/userlicense/1.0/},
	issn = {00219991},
	url = {https://linkinghub.elsevier.com/retrieve/pii/0021999184901426},
	doi = {10.1016/0021-9991(84)90142-6},
	language = {en},
	number = {1},
	urldate = {2026-10-23},
	journal = {Journal of Computational Physics},
	author = {Woodward, Paul and Colella, Phillip},
	month = apr,
	year = {1984},
	pages = {115--173},
}

@misc{barsukow2025,
	title = {A generalized {Active} {Flux} method of arbitrarily high order in two dimensions},
	copyright = {Creative Commons Attribution Non Commercial No Derivatives 4.0 International},
	url = {https://arxiv.org/abs/2502.05101},
	doi = {10.48550/ARXIV.2502.05101},
	urldate = {2026-11-03},
	publisher = {arXiv},
	author = {Barsukow, Wasilij and Chandrashekar, Praveen and Klingenberg, Christian and Lechner, Lisa},
	year = {2025},
	note = {Version Number: 2},
}

@article{barsukow2022,
	title = {Exact solution and the multidimensional {Godunov} scheme for the acoustic equations},
	volume = {56},
	copyright = {https://creativecommons.org/licenses/by/4.0},
	issn = {2822-7840, 2804-7214},
	url = {https://www.esaim-m2an.org/10.1051/m2an/2021087},
	doi = {10.1051/m2an/2021087},
	number = {1},
	urldate = {2026-11-16},
	journal = {ESAIM: Mathematical Modelling and Numerical Analysis},
	author = {Barsukow, Wasilij and Klingenberg, Christian},
	month = jan,
	year = {2022},
	pages = {317--347},
}

@article{natalini1998,
	title = {A {Discrete} {Kinetic} {Approximation} of {Entropy} {Solutions} to {Multidimensional} {Scalar} {Conservation} {Laws}},
	volume = {148},
	copyright = {https://www.elsevier.com/tdm/userlicense/1.0/},
	issn = {00220396},
	url = {https://linkinghub.elsevier.com/retrieve/pii/S002203969893460X},
	doi = {10.1006/jdeq.1998.3460},
	language = {en},
	number = {2},
	urldate = {2026-11-17},
	journal = {Journal of Differential Equations},
	author = {Natalini, Roberto},
	month = sep,
	year = {1998},
	pages = {292--317},
}

@article{coulette2020,
	title = {Vectorial {Kinetic} {Relaxation} {Model} with {Central} {Velocity}. {Application} to {Implicit} {Relaxations} {Schemes}},
	volume = {27},
	issn = {1815-2406, 1991-7120},
	url = {https://www.global-sci.com/cicp/article/view/6806},
	doi = {10.4208/cicp.OA-2019-0013},
	number = {4},
	urldate = {2026-11-17},
	journal = {Communications in Computational Physics},
	author = {Coulette, David and Courtès, Clémentine and Franck, Emmanuel and Navoret, Laurent},
	month = feb,
	year = {2020},
	pages = {976--1013},
}

@article{kuzminMonolithicConvexLimiting2020,
	title = {Monolithic convex limiting for continuous finite element discretizations of hyperbolic conservation laws},
	volume = {361},
	issn = {00457825},
	url = {https://linkinghub.elsevier.com/retrieve/pii/S0045782519306966},
	doi = {10.1016/j.cma.2019.112804},
	language = {en},
	urldate = {2026-11-23},
	journal = {Computer Methods in Applied Mechanics and Engineering},
	author = {Kuzmin, Dmitri},
	month = apr,
	year = {2020},
	pages = {112804},
}

@article{guermondSecondOrderInvariantDomain2018,
	title = {Second-{Order} {Invariant} {Domain} {Preserving} {Approximation} of the {Euler} {Equations} {Using} {Convex} {Limiting}},
	volume = {40},
	issn = {1064-8275, 1095-7197},
	url = {https://epubs.siam.org/doi/10.1137/17M1149961},
	doi = {10.1137/17M1149961},
	language = {en},
	number = {5},
	urldate = {2026-11-23},
	journal = {SIAM Journal on Scientific Computing},
	author = {Guermond, Jean-Luc and Nazarov, Murtazo and Popov, Bojan and Tomas, Ignacio},
	month = jan,
	year = {2018},
	pages = {A3211--A3239},
}

@article{chudzikCartesianGridActive2021,
	title = {The {Cartesian} {Grid} {Active} {Flux} {Method}: {Linear} stability and bound preserving limiting},
	volume = {393},
	issn = {00963003},
	shorttitle = {The {Cartesian} {Grid} {Active} {Flux} {Method}},
	url = {https://linkinghub.elsevier.com/retrieve/pii/S0096300320304598},
	doi = {10.1016/j.amc.2020.125501},
	language = {en},
	urldate = {2026-11-24},
	journal = {Applied Mathematics and Computation},
	author = {Chudzik, Erik and Helzel, Christiane and Kerkmann, David},
	month = mar,
	year = {2021},
	pages = {125501},
}

@article{abgrall2023a,
	title = {A {Combination} of {Residual} {Distribution} and the {Active} {Flux} {Formulations} or a {New} {Class} of {Schemes} {That} {Can} {Combine} {Several} {Writings} of the {Same} {Hyperbolic} {Problem}: {Application} to the {1D} {Euler} {Equations}},
	volume = {5},
	issn = {2096-6385, 2661-8893},
	shorttitle = {A {Combination} of {Residual} {Distribution} and the {Active} {Flux} {Formulations} or a {New} {Class} of {Schemes} {That} {Can} {Combine} {Several} {Writings} of the {Same} {Hyperbolic} {Problem}},
	url = {https://link.springer.com/10.1007/s42967-021-00175-w},
	doi = {10.1007/s42967-021-00175-w},
	language = {en},
	number = {1},
	urldate = {2026-11-29},
	journal = {Communications on Applied Mathematics and Computation},
	author = {Abgrall, R.},
	month = mar,
	year = {2023},
	pages = {370--402},
}

@article{huWeightedEssentiallyNonoscillatory1999,
	title = {Weighted {Essentially} {Non}-oscillatory {Schemes} on {Triangular} {Meshes}},
	volume = {150},
	copyright = {https://www.elsevier.com/tdm/userlicense/1.0/},
	issn = {00219991},
	url = {https://linkinghub.elsevier.com/retrieve/pii/S0021999198961654},
	doi = {10.1006/jcph.1998.6165},
	language = {en},
	number = {1},
	urldate = {2026-12-10},
	journal = {Journal of Computational Physics},
	author = {Hu, Changqing and Shu, Chi-Wang},
	month = mar,
	year = {1999},
	pages = {97--127},
}

@article{leidiPerformanceHighorderGodunovtype2024,
	title = {Performance of high-order {Godunov}-type methods in simulations of astrophysical low {Mach} number flows},
	volume = {686},
	copyright = {https://creativecommons.org/licenses/by/4.0},
	issn = {0004-6361, 1432-0746},
	url = {https://www.aanda.org/10.1051/0004-6361/202348882},
	doi = {10.1051/0004-6361/202348882},
	urldate = {2026-12-10},
	journal = {Astronomy \& Astrophysics},
	author = {Leidi, G. and Andrassy, R. and Barsukow, W. and Higl, J. and Edelmann, P. V. F. and Röpke, F. K.},
	month = jun,
	year = {2024},
	pages = {A34},
}

@article{greenshields_implementation_2010,
	title = {Implementation of semi‐discrete, non‐staggered central schemes in a colocated, polyhedral, finite volume framework, for high‐speed viscous flows},
	volume = {63},
	copyright = {http://onlinelibrary.wiley.com/termsAndConditions\#vor},
	issn = {0271-2091, 1097-0363},
	url = {https://onlinelibrary.wiley.com/doi/10.1002/fld.2069},
	doi = {10.1002/fld.2069},
	language = {en},
	number = {1},
	urldate = {2026-12-11},
	journal = {International Journal for Numerical Methods in Fluids},
	author = {Greenshields, Christopher J. and Weller, Henry G. and Gasparini, Luca and Reese, Jason M.},
	month = may,
	year = {2010},
	pages = {1--21},
}

@article{barsukow19activefluxsource,
  title={On the {A}ctive {F}lux scheme for hyperbolic {PDE}s with source terms},
  author={Barsukow, Wasilij and Berberich, Jonas P and Klingenberg, Christian},
  journal={SIAM Journal on Scientific Computing},
  volume={43},
  number={6},
  pages={A4015--A4042},
  year={2021},
  publisher={SIAM}
}

@article{abgrall22proceeding,
  title={A hybrid finite element--finite volume method for conservation laws},
  author={Abgrall, R{\'e}mi and Barsukow, Wasilij},
  journal={Applied Mathematics and Computation},
  volume={447},
  pages={127846},
  year={2023},
  publisher={Elsevier}
}

@inproceedings{fan15,
  title={Investigations of a new scheme for wave propagation},
  author={Fan, Doreen and Roe, Philip L},
  booktitle={22nd AIAA Computational Fluid Dynamics Conference},
  pages={2449},
  year={2015}
}

@article{kerkmann18,
  title={A New {ADER} Method Inspired by the {A}ctive {F}lux Method},
  author={Helzel, Christiane and Kerkmann, David and Scandurra, Leonardo},
  journal={Journal of Scientific Computing},
  volume={80},
  number={3},
  pages={1463--1497},
  year={2019},
  publisher={Springer}
}

\end{document}